\documentclass[reqno]{amsart}
\usepackage{amsmath,amsthm,amssymb,enumitem,times,xcolor,bm,esint,mathtools,dsfont}
\usepackage{leftidx}
\usepackage[mathscr]{eucal}
\usepackage{harpoon}
\usepackage{todonotes}
\usepackage{tikz}
\usepackage[titletoc]{appendix} 
\usepackage[
linktocpage=true,colorlinks,citecolor=magenta,linkcolor=blue,urlcolor=magenta]{hyperref}
\allowdisplaybreaks[4]
\providecommand{\U}[1]{\protect \rule{.1in}{.1in}}

\usepackage{geometry}
\newtheorem{theorem}{Theorem}[section]
\newtheorem{corollary}[theorem]{Corollary}

\newtheorem{lemma}[theorem]{Lemma}

\theoremstyle{remark}

\newtheorem*{remark*}{Remark}
\numberwithin{equation}{section}

\def\be{\begin{equation}}
\def\ee{\end{equation}}

\def\ER{{\mathcal E}}

\def\PR{{\mathcal P}}

\def\SR{{\mathcal S}}

\def\C{\mathbb C} 
\def\R{\mathbb R}
\def\N{\mathbb N}
\def\Z{\mathbb Z}

\def\al{\alpha}
\def\ga{\gamma}
\def\Ga{\Gamma}
\newcommand{\ve}{\varepsilon}
\newcommand{\vs}{\varsigma}

\def\iy{\infty}
\def\la{\lambda}
\def\La{\Lambda}
\def\vp{\varphi}
\def\pa{\partial}

\def\nm#1{\left\|#1\right\|} 
\def\vs{\vskip .2in} 
\def\rd{\mathrm d}   
\def\loc{{\operatorname{\rm loc}}} 
\def\dist{\operatorname{dist}} 
\def\osc{\mathop{{\operatorname{osc}}}} 

\begin{document}
\theoremstyle{plain}

\title{Blow-up analysis and topological degree for Moser-Trudinger equations on singular closed surfaces}

\author{Zhijie Chen}\address{Department of Mathematical Sciences, Yau Mathematical Sciences Center, Tsinghua University, Beijing, China}\email{zjchen2016@tsinghua.edu.cn}
\author{Houwang Li}\address{School of Mathematics and Statistics, Beijing Institute of Technology, Beijing 100081, P.R. China}\email{houwangli@bit.edu.cn}


\begin{abstract}
We study the blow-up behavior of positive solutions to  Moser--Trudinger equations on singular closed surfaces, allowing the exponent $p$ to vary in $[1,2]$. We first consider the local model
    \[-\Delta u+|x|^{2\al}hu=p\la |x|^{2\al}fu^{p-1}e^{u^p}\quad\text{in }B_{2\kappa},\]
where $\al>-1$ and $h,f$ are positive functions.
We prove that blow-up at the origin is simple whenever $\al$ is not a positive integer. 
If $\al$ is a positive integer, the blow-up configuration consists of either exactly $\al+1$ regular bubbles or a single singular bubble. 
In all cases, the local energy converges to $4\pi(1+\al)$.
Combining these local results, we show that along any blow-up sequence $u_n$ with bounded energy, up to a subsequence, the multipliers $\la_n$ tend to zero and the global energies $\beta_n$ converge to a value
    \[\beta\in\left\{4\pi\left(N+\sum_{a\in J}(1+\al_a)\right):N\in\N\cup\{0\},\ J\subseteq D,\ N+|J|>0\right\},\]
where $D$ denotes the set of conical points and $\al_a$ the order of the conical point $a$.
Moreover, if the exponents $p_n$ stay bounded away from $1$, then $\beta_n$ converges to $\beta$ from above.
This yields compactness at every fixed positive energy level for each $p\in(1,2]$.
Finally, on orientable closed surfaces, we compute the topological degree $d_{p,\beta}$ by reducing the problem to the singular mean field equation.
\end{abstract}

\maketitle

\section{Introduction}\label{sec:introduction}
Let $\Sigma$ be a compact connected surface without boundary. Let $g_0$ be a smooth Riemannian metric on $\Sigma$ and $g_1$ be a conical metric representing the divisor
\be\label{eq:orders} 
    \bm{\al}=\sum_{a\in D}\al_a a,\qquad \al_a\in(-1,0)\cup(0,+\iy) \quad\text{for each }a\in D, \ee
where $D$ is a finite set of points of $\Sigma$. See \cite{Troyanov91} for the basic properties of conical metrics. 
Thus the conical angle at $a$ is $2\pi(1+\al_a)$ and we allow angles both smaller and larger than $2\pi$ on the same surface. 
We formulate the conical metric on $(\Sigma,g_0)$ using the weight $h$, which is smooth and positive on $\Sigma\setminus D$ and satisfies $g_1=hg_0$. For each $a\in D$, we assume that in an isothermal coordinate $\vp_a$ centered at $a$,
\be\label{eq:weight} 
    h\circ\vp_a^{-1}(x)=|x|^{2\al_a}\widehat h_a(x),\qquad \widehat h_a\in C^1,\quad \widehat h_a>0 \ee
in a neighborhood of $0$. 
The existence of such conical metrics has been given in \cite{CarlottoMalchiodi12,ChenLi95}.
By conformal invariance of the Dirichlet integral and $\rd v_{g_1}=h\,\rd v_{g_0}$, we get
    \[\nm{u}_h^2:=\int_\Sigma\bigl(|\nabla_{g_0}u|^2+hu^2\bigr)\,\rd v_{g_0}=\nm{u}_{H^1(\Sigma,g_1)}^2. \]
By \cite{Troyanov91}, we have $H^1(\Sigma,g_1)=H^1(\Sigma,g_0)$ with equivalent norms. Then we denote this common space by $H^1(\Sigma)$ and endow it with the norm $\nm{\cdot}_h$. For given $D$ and $\beta>0$, we set 
    \[ \ER_\beta=\bigl\{u\in H^1(\Sigma):\nm{u}_h^2=\beta\bigr\},\]
and 
    \[\al_D=\min\bigl(\{0\}\cup\{\al_a:a\in D\}\bigr)\]
By \cite{Chen90,Li01,Troyanov91}, the following sharp singular Moser--Trudinger inequality holds
\be\label{eq:intro-mt-threshold} \sup_{u\in\ER_\beta}\int_\Sigma e^{u^2}\,\rd v_{g_1}<+\iy \quad\Longleftrightarrow\quad \beta\le 4\pi(1+\al_D). \ee
When $D=\emptyset$, this inequality reduces to the well known Moser--Trudinger inequality and the sharp constant becomes $4\pi$. 
For the classical inequality and its extensions to compact manifolds we refer to \cite{Trudinger67,Moser71,Fontana93,Li01}. 
Extremal functions for singular Moser--Trudinger inequality were studied in \cite{IulaMancini17}.

Given a smooth positive function $f$ on $\Sigma$, we consider the singular Moser--Trudinger functional
\be\label{eq:intro-functional} 
    F(u):=\int_\Sigma f(e^{u^2}-1)\,\rd v_{g_1}=\int_\Sigma hf(e^{u^2}-1)\,\rd v_{g_0},\qquad u\in\ER_\beta. \ee
The critical points of $F$ constrained to $\ER_\beta$ satisfy
\be\label{eq:intro-critical-pde} 
    -\Delta_{g_0}u+hu=2\la hfue^{u^2}\quad\text{in }\Sigma, \ee
where $\Delta_{g_0}$ is the Laplace--Beltrami operator and the Lagrange multiplier $\la>0$ is determined by
    \[ 2\la\int_\Sigma hfu^2e^{u^2}\,\rd v_{g_0}=\nm{u}_h^2=\beta. \]
Our aim is to study the compactness and topological degree of positive critical points of $F|_{\ER_\beta}$ for an arbitrary prescribed energy $\beta>0$. 
By \eqref{eq:intro-mt-threshold}, $F$ is unbounded from above on $\ER_\beta$ as soon as $\beta>4\pi(1+\al_D)$. 
A conical point of positive order $\al_a$ does not lower this threshold. 
As we shall see, it can nevertheless affect the topological degree of the equation.

For the Dirichlet problem on a bounded domain in $\R^2$, the existence of critical points with energy slightly above $4\pi$ was studied by Struwe \cite{Struwe88} and Lamm, Robert and Struwe \cite{LammRobertStruwe09}. The geometry of the domain plays an important role at higher energies. On a disk, the energies of positive critical points are bounded from above \cite{MalchiodiMartinazzi14}, whereas on a smooth bounded noncontractible domain there exists a positive critical point at every positive energy \cite{MalchiodiMartinazziThizy24}. On a smooth closed surface, De Marchis, Malchiodi, Martinazzi and Thizy \cite{DMMT22} proved existence and compactness of positive critical points for every $\beta>0$. In \cite{ChenLiPartII} we proved compactness on conical surfaces under the assumption that $-1<\al_a<0$ for every $a\in D$. 
In the present paper we remove this restriction on the conical angles. We also determine how many bubbles can concentrate at any given point of $\Sigma$. Even when all the conical angles are smaller than $2\pi$, the energy quantization in \cite{ChenLiPartII} leaves open whether several ordinary bubbles can concentrate at a conical point, or whether an ordinary bubble can concentrate at the same point as a singular bubble. We answer both questions and compute the Leray--Schauder degree of the equation \eqref{eq:intro-critical-pde}.

\subsection{Energy quantization and compactness}\label{sec:intro-compactness}
Following De Marchis, Malchiodi, Martinazzi and Thizy \cite{DMMT22}, we interpolate between a singular Liouville-type equation and the singular Moser--Trudinger equation. More precisely, for $p\in[1,2]$, we consider
\be\label{eq:intro-interpolation} 
    -\Delta_{g_0}u+hu=p\la hf u^{p-1}e^{u^p},\qquad u>0\quad\text{in }\Sigma,\qquad u\in H^1(\Sigma). \ee
The parameter $\la>0$ is related to the prescribed energy $\beta>0$ by
\be\label{eq:intro-prescribed-energy} 
    \frac{\la p^2}{2}\left(\int_\Sigma hf(e^{u^p}-1)\,\rd v_{g_0}\right)^{\frac{2-p}{p}}\left(\int_\Sigma hf u^pe^{u^p}\,\rd v_{g_0}\right)^{\frac{2(p-1)}p}=\beta. \ee
At $p=2$, \eqref{eq:intro-interpolation} and \eqref{eq:intro-prescribed-energy} give precisely the equation and the constraint for positive critical points of $F|_{\ER_\beta}$. 
For $1\le p<2$, they characterize the positive critical points of the functional $J_{p,\beta}:H^1(\Sigma)\to\R\cup\{+\iy\}$ defined by
\be\label{eq:interpolating-functional} 
    J_{p,\beta}(u):=\frac{2-p}{2}\left(\frac{p\nm{u}_h^2}{2\beta}\right)^{\frac p{2-p}}-\log\int_\Sigma hf(e^{u_+^p}-1)\,\rd v_{g_0}, \ee
where $u_+=\max\{u,0\}$ and $J_{p,\beta}(u)=+\iy$ if $u\le0$ almost everywhere. We denote by $\mathcal C_{p,\beta}$ the set of positive critical points of $J_{p,\beta}$ for $1\le p<2$ and of $F|_{\ER_\beta}$ for $p=2$.

In passing from \eqref{eq:interpolating-functional} to \eqref{eq:intro-functional}, one is led to the following question. Given $\beta>0$ and $p_n\to2$ with $p_n<2$, does every sequence $u_n\in\mathcal C_{p_n,\beta}$ admit a subsequence converging to an element of $\mathcal C_{2,\beta}$? To state our answer, we introduce the set of exceptional energy levels
\be\label{eq:global-resonance-set} 
    \mathcal Q:=\left\{4\pi\left(N+\sum_{a\in J}(1+\al_a)\right): N\in\N\cup\{0\},\ J\subseteq D,\ N+|J|>0\right\}, \ee
where $\N=\{1,2,\ldots\}$. This set is locally finite and $\min\mathcal Q=4\pi(1+\al_D)$. We shall prove that the answer is affirmative for every $\beta>0$, including $\beta\in\mathcal Q$. The key point is to determine from which side a sequence of blow-up energies can approach its limit when the exponent varies.

Let $\la_n>0$, $p_n\in[1,2]$, and let $u_n\in H^1(\Sigma)$ be a sequence of solutions of
\be\label{eq:global-pde} 
    -\Delta_{g_0}u_n+hu_n=p_n\la_n hf u_n^{p_n-1}e^{u_n^{p_n}},\qquad u_n>0\quad\text{in }\Sigma. \ee
For a measurable set $E\subseteq\Sigma$ of positive area, we write
\be\label{eq:global-energy} 
    \beta_n(E):=\frac{\la_np_n^2}{2}\left(\int_E hf(e^{u_n^{p_n}}-1)\,\rd v_{g_0}\right)^{\frac{2-p_n}{p_n}}\left(\int_E hf u_n^{p_n}e^{u_n^{p_n}}\,\rd v_{g_0}\right)^{\frac{2(p_n-1)}{p_n}} \ee
and set $\beta_n=\beta_n(\Sigma)$. Our first result is the following energy quantization theorem.

\begin{theorem}\label{thm:global-quantization}
Let $h$ satisfy \eqref{eq:weight} with orders as in \eqref{eq:orders}, and let $f$ be a smooth positive function on $\Sigma$. Let $(u_n)_n$ be a sequence of solutions of \eqref{eq:global-pde} such that
\be\label{eq:global-assumptions} \lim_{n\to\iy}\beta_n=\beta\in(0,+\iy),\qquad \lim_{n\to\iy}\max_\Sigma u_n=+\iy. \ee
Then $\la_n\to0$ and $\beta\in\mathcal Q$. Moreover, if $\liminf_{n\to\iy}p_n>1$, then
\be\label{eq:intro-strict-energy} \beta_n>\beta\qquad\text{for all sufficiently large }n. \ee
\end{theorem}

For smooth closed surfaces $D=\emptyset$, the quantization of $\beta_n$ for varying $p_n$ and the strict inequality \eqref{eq:intro-strict-energy} for fixed $p\in(1,2]$ were proved in \cite{DMMT22}. 
See also \cite{ChenLiPartII} for conical surfaces with negative orders. In Theorem~\ref{thm:global-quantization} the strict inequality holds for any sequence of exponents bounded away from $1$. In particular, it applies when $p_n\to2$ at an arbitrary rate.
If $\beta_n\to\beta$ and $\beta_n\le\beta$ for all large $n$, then \eqref{eq:intro-strict-energy} rules out blow-up whenever $\liminf_{n\to\iy}p_n>1$. Together with the estimates for bounded sequences, this yields the following compactness result.

\begin{theorem}\label{thm:compactness}
Let $(u_n)_n$ be a sequence of solutions of \eqref{eq:global-pde} such that $p_n\to p_0\in[1,2]$ and $\beta_n\to\beta\in(0,+\iy)$. Assume that
\begin{enumerate}[label=\textup{(\roman*)}]
\item either $\beta\notin\mathcal Q$,
\item or $p_0>1$ and $\beta_n\le\beta$ for all sufficiently large $n$.
\end{enumerate}
Then, after passing to a subsequence, $\la_n\to\la>0$ and $u_n\to u$ for some $u\in\mathcal C_{p_0,\beta}$ with multiplier $\la$. 
The convergence is strong in $C^0(\Sigma)$, in $H^1(\Sigma,g_0)$, in $W^{2,r}(\Sigma,g_0)$ for every $1<r<\iy$ satisfying $r\al_a>-1$ for all $a\in D$, and in $C^2_{\loc}(\Sigma\setminus D)$.
\end{theorem}

In particular, for every fixed $p\in(1,2]$ the set $\mathcal C_{p,\beta}$ is compact for all $\beta>0$. This includes the critical and supercritical ranges of \eqref{eq:intro-mt-threshold}. For $p=1$ we obtain compactness whenever $\beta\notin\mathcal Q$. The following uniform versions will be used in computing the topological degree.

\begin{corollary}\label{cor:uniform-compactness}
Write $\mathcal Q=\{\rho_1<\rho_2<\cdots\}$ and put $\rho_0=0$. 
Let $0<\epsilon<1$. The following sets are compact in the topologies of Theorem~\ref{thm:compactness}.
\begin{enumerate}[label=\textup{(\roman*)}]
\item For every $\beta>0$,
    \[ \bigcup_{p\in[1+\epsilon,2]}\mathcal C_{p,\beta}. \]
\item For every compact set $K\subset(0,+\iy)\setminus\mathcal Q$,
    \[ \bigcup_{\substack{p\in[1,2]\\ \beta\in K}}\mathcal C_{p,\beta}. \]
\item For every $j\ge0$ and $0<\delta<\rho_{j+1}-\rho_j$,
    \[ \bigcup_{\substack{p\in[1+\epsilon,2]\\ \beta\in[\rho_j+\delta,\rho_{j+1}]}}\mathcal C_{p,\beta}. \]
\end{enumerate}
\end{corollary}

\subsection{Blow-up analysis}\label{sec:intro-local}
To explain the significance of \eqref{eq:global-resonance-set}, let us consider a sequence satisfying \eqref{eq:global-pde} and \eqref{eq:global-assumptions}. By \cite{ChenLiPartI}, after passing to a subsequence, the blow-up set $S$ is finite and nonempty. 
For each $q\in S$, we take an isothermal coordinate centered at $q$ and choose $\kappa>0$ so small that $0$ is the only blow-up point in $B_{2\kappa}$. Writing $\al=\al_q$ if $q\in D$ and $\al=0$ otherwise, we have
\be\label{eq:introduction-local-problem} 
    -\Delta u_n+|x|^{2\al}h_nu_n=p_n\la_n|x|^{2\al}f_nu_n^{p_n-1}e^{u_n^{p_n}}\quad\text{in }B_{2\kappa}, \ee
where $h_n$ and $f_n$ are bounded in $C^1(\overline B_{2\kappa})$ and bounded away from zero uniformly in $n$. 
We identify $B_\kappa$ with the corresponding neighborhood of $q$ in $\Sigma$ and use the notation $\beta_n(B_\kappa)$ defined in \eqref{eq:global-energy}.
By \cite{ChenLiPartI}, there are finitely many bubbles concentrating at $q$, and each bubble has the limiting profile $V$ satisfying
    \[ -\Delta V=4s^2|x|^{2s-2}e^{2V}\quad\text{in }\R^2,\qquad \int_{\R^2}|x|^{2s-2}e^{2V}\,\rd x<+\iy. \]
We call the bubble \emph{regular} if $s=1$ and \emph{singular} if $s=1+\al\ne1$. 
The corresponding entire solutions were classified in \cite{ChenLi91,PrajapatTarantello01}. 
Moreover, we get from \cite{ChenLiPartI} that at a regular point all the selected bubbles are regular, and at a conical point, the selection process leaves the following two possibilities.
\begin{itemize}[leftmargin=4.8em,labelsep=0.6em]
\item[\textbf{Type I.}] One or more regular bubbles and no singular bubble concentrate at $q$.
\item[\textbf{Type II.}] Exactly one singular bubble, possibly accompanied by regular bubbles, concentrates at $q$.
\end{itemize}
In a regular point, the local quantization argument of \cite{DMMT22} gives a limiting energy of the form $4\pi k$, $k\ge1$. 
In a conical point of negative order, the corresponding alternatives in \cite{ChenLiPartII} give $4\pi k$ in Type~I and $4\pi(1+\al)+4\pi k'$ in Type~II, where $k\ge1$ and $k'\ge0$ are integers. 
These conclusions leave the number of regular bubbles undetermined. The next two theorems settle this question for all $\al>-1$. 
In both theorems we assume \eqref{eq:global-pde} and \eqref{eq:global-assumptions}, and pass to a subsequence as above. 

\begin{theorem}\label{thm:positive}
Suppose that $\al>-1$ and $\al\notin\Z$. Then Type~I cannot occur. In Type~II exactly one singular bubble and no regular bubble concentrate at $q$. In particular,
\[ \lim_{n\to\iy}\beta_n(B_\kappa)=4\pi(1+\al). \]
\end{theorem}
\begin{remark*}
We give the proof of Theorem~\ref{thm:positive} for $\al>0$ in Section~\ref{sec:positive-estimates}. The case $-1<\al<0$ follows by the same argument, with the regularity estimates of \cite{ChenLiPartII}. Indeed, writing $s=1+\al$, we use the $C^{0,\delta}$ estimate of \cite{ChenLiPartI} for $0<\delta<\min\{1,2s\}$ at the origin and the gradient estimate on annuli. In the potential estimates we use $\int_{B_r(z)}|x|^{2\al}\,\rd x\le Cr^2(r+|z|)^{2\al}$ and $\|hu_n\|_{L^t}\le CM_n$ for $1<t<r_0$ with $h\in L^{r_0}$, by \cite[Lemma~6.1]{ChenLiPartI}. Thus the linear term in the estimate for the mean is $O(M_nr^{2-2/t})$. The local Pohozaev identity follows by excising a small disk and using the coarea formula on the regular part of the solution. Moreover, the sign of $\al$ in \eqref{eq:multiplier-green-ordinary} gives $\log(1/d_{n,i})=O(\log(1/\la_n))$ for an ordinary center at distance $d_{n,i}$ from $0$. The same comparison of heights therefore yields $W^2=sW$ at the marked point, where $W$ counts ordinary bubbles with weight $1$ and a singular bubble with weight $s$. Since $0<s<1$, only one singular bubble can occur. The energy limit follows as in the positive case.
\end{remark*}

\begin{theorem}\label{thm:integer}
Suppose that $\al=m\in\N\cup\{0\}$. If $m=0$, exactly one regular bubble concentrates at $q$. 
If $m\ge1$, then in Type~I exactly $m+1$ regular bubbles concentrate at $q$, and in Type~II exactly one singular bubble and no regular bubble concentrate at $q$. In all cases,
    \[ \lim_{n\to\iy}\beta_n(B_\kappa)=4\pi(m+1). \]
\end{theorem}

There is an important distinction between the two alternatives in Theorem~\ref{thm:integer}. In Type~II the singular bubble of order $m\ge1$ has the form
    \[ V(z)=-\log\bigl(1+|z^{m+1}-c|^2\bigr),\qquad z\in\C,\quad c\in\C. \]
When $c\ne0$, the $m+1$ roots of $z^{m+1}=c$ are maxima of a single limiting profile. 
In Type~I each of the $m+1$ regular bubbles is obtained by a separate rescaling. Thus neither the local energy nor the number of maxima alone distinguishes the two alternatives. Theorem~\ref{thm:integer} classifies the possible configurations without asserting that both occur.

It follows from Theorems~\ref{thm:positive} and \ref{thm:integer} and the global estimates in Section~\ref{sec:compactness} that, with $\al_q=0$ for $q\notin D$,
    \[ \beta=4\pi\sum_{q\in S}(1+\al_q). \]
In particular, each conical point is counted at most once in this sum. 
If $\al\in(-1,+\iy)\setminus\N$, or if $\al\in\N$ and the blow-up is of Type~II, exactly one bubble concentrates at the blow-up point. We refer to such a configuration as {\it simple blow-up}. For examples of clustered blow-up in the sign-changing case, we refer to Martinazzi, Thizy and V\'etois \cite{MartinazziThizyVetois22}.

\subsection{Topological degree.}\label{sec:intro-degree}
We rewrite \eqref{eq:intro-interpolation}--\eqref{eq:intro-prescribed-energy} as a fixed point equation.
On the open set $\{u\in C^0(\Sigma):\min_\Sigma u>0\}$, let $\la(p,\beta,u)$ be the multiplier obtained by solving \eqref{eq:global-energy} for $\la_n$ with parameters $(p,\beta,u)$. Let
    \[T_{p,\beta}(u) =L^{-1}\!\left(\la(p,\beta,u)p hf\,u^{p-1}e^{u^p}\right), \]
where $L=-\Delta_{g_0}+h$.
Then \eqref{eq:intro-interpolation}--\eqref{eq:intro-prescribed-energy} is equivalent to the fixed point equation $u=T_{p,\beta}(u)$ on $\{u\in C^0(\Sigma):\min_\Sigma u>0\}$. 
Whenever $\mathcal C_{p,\beta}$ is compact, we denote by $d_{p,\beta}$ the Leray--Schauder degree of $I-T_{p,\beta}$ at zero on $\{u\in C^0(\Sigma):\min_\Sigma u>\delta,\ \nm{u}_\iy<R\}$ for $\delta>0$ sufficiently small and $R$ sufficiently large.

For $\beta\notin\mathcal Q$, Corollary~\ref{cor:uniform-compactness}\emph{(ii)} allows us to deform $p$ from $2$ to $1$ while keeping $\beta$ fixed. At $p=1$, eliminating $\la$ from \eqref{eq:intro-interpolation} and \eqref{eq:intro-prescribed-energy} gives
    \[ -\Delta_{g_0}u+hu=2\beta\,\frac{hfe^u}{\int_\Sigma hf(e^u-1)\,\rd v_{g_0}}. \]
The term $hu$ and the subtraction of $1$ in the denominator prevent a direct application of the degree formula for the singular mean field equation. We write $u=c+v$ with $\int_\Sigma hv\,\rd v_{g_0}=0$ and determine $c$ by integrating the equation. A second homotopy then reduces the computation to that for the singular mean field equation with parameter $2\beta$. Combining this reduction with the degree formula of Chen and Lin \cite{ChenLin03,ChenLin15}, we obtain the following result.

\begin{theorem}\label{thm:degree}
Let $\Sigma$ be orientable and denote its Euler characteristic by $\chi(\Sigma)$. Define the coefficients $b_\nu$ by the formal expansion
\be\label{eq:degree-series}     (1-x)^{\chi(\Sigma)-|D|}\prod_{a\in D}(1-x^{1+\al_a})=\sum_{\nu\ge0}b_\nu x^\nu. \ee
Then
\be\label{eq:degree-formula}    d_{p,\beta}=\sum_{\nu<\beta/(4\pi)}b_\nu \ee
for every $p\in(1,2]$ and $\beta>0$, and for $p=1$ and $\beta\in(0,+\iy)\setminus\mathcal Q$. In particular, if the sum in \eqref{eq:degree-formula} is nonzero, then $\mathcal C_{p,\beta}\ne\varnothing$.
\end{theorem}

We emphasize the strict inequality in the summation in \eqref{eq:degree-formula}. For $p>1$ and $\beta=\rho_{j+1}\in\mathcal Q$, Corollary~\ref{cor:uniform-compactness}\emph{(iii)} allows us to increase the energy from any $\beta'\in(\rho_j,\rho_{j+1})$ to $\rho_{j+1}$. Hence $d_{p,\rho_{j+1}}=d_{p,\beta'}$. In particular, since $b_0=1$, we have $d_{p,\beta}=1$ for $0<\beta\le4\pi(1+\al_D)$. Taking $p=2$ gives a positive critical point of $F|_{\ER_\beta}$ at the sharp threshold in \eqref{eq:intro-mt-threshold}.

\begin{corollary}\label{cor:degree-examples}
For the parameters in Theorem~\ref{thm:degree}, if $D=\varnothing$, then
\[ d_{p,\beta}=\binom{k-\chi(\Sigma)}{k},\qquad k=\left\lceil\frac{\beta}{4\pi}\right\rceil-1, \]
where the binomial coefficient is understood as $\prod_{j=1}^k(j-\chi(\Sigma))/k!$. If $\chi(\Sigma)\le0$ and all the orders $\al_a$ are nonnegative integers, then $d_{p,\beta}\ge1$. In particular, in the latter case $F|_{\ER_\beta}$ has a positive critical point for every $\beta>0$.
\end{corollary}

A positive integer order adds no new energy level to $\mathcal Q$, but it can change the degree. For example, on a smooth torus $d_{p,\beta}=1$ for every $p\in(1,2]$ and $\beta>0$. If we prescribe one conical point of angle $4\pi$ on the torus, the set $\mathcal Q=4\pi\N$ remains unchanged, whereas \eqref{eq:degree-series} becomes $(1-x^2)/(1-x)=1+x$. Thus the degree is $1$ for $0<\beta\le4\pi$ and $2$ for $\beta>4\pi$.

On the sphere the degree is particularly sensitive to the conical angle. For $p\in(1,2]$, in the absence of conical points it is $1$ for $0<\beta\le4\pi$, $-1$ for $4\pi<\beta\le8\pi$ and $0$ for $\beta>8\pi$. With one conical point of order $\al\notin\Z$, the generating function is $(1-x)(1-x^{1+\al})$. For $\al=-1/2$ the degree is $1$ on $(0,2\pi]$ and $-1$ on $(4\pi,6\pi]$, whereas for $\al=1/2$ it is $1$ on $(0,4\pi]$ and $-1$ on $(6\pi,10\pi]$. In both examples the degree vanishes at the remaining positive energies and gives existence on an interval above the sharp threshold. The same formulas hold for $p=1$ after excluding $\mathcal Q$.

\subsection{Strategy of the proof}

We describe the main difficulties in proving Theorems~\ref{thm:global-quantization}, \ref{thm:positive} and \ref{thm:integer}. Concentration at critical exponential growth has been studied extensively since the work of Lions \cite{Lions85}. For general Palais--Smale sequences, even the description of the concentration profiles is quite delicate \cite{AdimurthiPrashanth97,CostaTintarev14}. Here we use the equation satisfied by the critical points. We refer to \cite{BrezisMerle91,LiShafrir94} for the blow-up analysis of Liouville equations and to \cite{Druet06,Yang15,DruetThizy20,DMMT22} for quantization results at critical exponential growth. For blow-up estimates in the presence of singular data, see \cite{BartolucciMontefusco07,BartolucciTarantello02,BartolucciTarantello17}. 

\smallskip
\noindent\textbf{Comparison of bubbles.}
We use the bubble decomposition in \cite{ChenLiPartI}. For a related selection procedure at a vortex point, see \cite{LiLiu26}. 
To this end we use the bound
    \[ \la_n\int_\Sigma hf u_n^{2(p_n-1)}e^{u_n^{p_n}}\,\rd v_{g_0}\le C. \]
Each selected bubble contributes at least a fixed positive amount to the left-hand side. Thus the procedure terminates after finitely many steps. Integrating \eqref{eq:global-pde}, we obtain
\be\label{eq:mass} M_n:=\la_np_n\int_\Sigma hf u_n^{p_n-1}e^{u_n^{p_n}}\,\rd v_{g_0}=\int_\Sigma hu_n\,\rd v_{g_0}. \ee
The Green representation gives $cM_n\le u_n\le CM_n$ and $|\nabla u_n|\le CM_n$ on the boundary of each fixed coordinate disk around a blow-up point. It is important to retain the dependence on $M_n$, since the same quantity controls the contribution of the other blow-up points to the local estimates.
For regular bubbles and singular bubbles with $\al\not\in\N$, we compare $u_n$ with the corresponding radial solutions, as in \cite{MalchiodiMartinazzi14,DMMT22}. 
A further difficulty arises when $\al\in\N$ is a positive integer. The singular profile may be nonradial, and a group of $\al+1$ singular bubbles may have the same total mass as this profile. 
We estimate the circular mean and the flux of $u_n$ on circles enclosing the whole group. 
This yields a common exterior estimate for the two configurations while keeping track of the original bubbles. See also \cite{WeiZhang21} for non-simple blow-up in singular Liouville equations.

\smallskip
\noindent\textbf{Local Pohozaev identity.}
Suppose for the moment that a group of bubbles $\{x_{n,j}:~j\in J\}$ is separated from the remaining bubbles and that the heights $\ga_{n,j}=u_n(x_{n,j})$ within this group are asymptotically equal. 
Denote its total weight by $W=\sum_{j\in J}(1+\al_j)$, where we assign $\al=0$ to each regular bubble. 
According to the conical point lies inside the circle used in the Pohozaev identity or not, the limiting relation takes the form
    \[ W^2=(1+\al)W\qquad\text{or}\qquad W^2=W. \]
In Type~I the first identity requires the number of singular bubbles to be $1+\al$. In Type~II the singular bubble alone already has this weight. 
Thus a regular bubble cannot accompany a singular one, and Type~I at a conical point is possible only at a positive integer order. 

The difficulty is to justify $\ga_{n,j}\sim\ga_{n,i}$ in this argument. Indeed, near a bubble of height $\ga_{n,j}$ the rescaled difference $u_n-\ga_{n,j}$ is multiplied by $\frac{p_n}{2}\ga_{n,j}^{p_n-1}$. If we use the height $\ga_{n,i}$ to normalize the Pohozaev identity for a whole group, the other bubbles enter with the additional factors $(\ga_{n,i}/\ga_{n,j})^{p_n-1}$. 
Passing to a subsequence, let $p_n\to p_0$ and write $\La_n=\log(1/\la_n)$. For $p_0<2$, comparison up to suitable radii and the estimates in the intervening annuli give
    \[ \La_n=\left(1-\frac{p_n}{2}+o(1)\right)\ga_{n,j}^{p_n}. \]
Since $\la_n$ is common to all the bubbles, their heights are asymptotically equal. 
When $p_0=2$, we first prove $\la_n\to0$ and estimate the nonlinear source outside the selected regions relative to $M_n$. We then match the circular means with the Green representation. The dependence on the height $t$ in these equations is described by the function
    \[ F_n(t)=\frac{2-p_n}{2}t^{p_n}+2(p_n-1)\log t-\La_n. \]
Starting with a bubble of minimum height and using the monotonicity of $F_n$, we control the contribution of the other blow-up points, and give asymptotic equality of the heights in that group (see Lemma~\ref{lem:group-pohozaev}). 

We can now apply the local Pohozaev identity. If $m+1$ regular bubbles occur at a point, we treat them as a single group of weight $m+1$ in the next comparison, retaining their individual disks for the energy estimates. 
Each such step reduces the number of centers to be compared. This procedure also rules out further bubbles approaching the same point on a larger scale.

\smallskip
\noindent\textbf{Global quantization.}
To recover $\beta_n$, we estimate the two integrals in \eqref{eq:global-energy} separately. On a region $E_{n,j}$ of height $\ga_{n,j}$ and weight $w_j$, the leading terms are
\[\begin{aligned}
    \frac{\la_np_n^2}{2}\int_{E_{n,j}}hf(e^{u_n^{p_n}}-1)\,\rd v_{g_0} &=(4\pi w_j+o(1))\ga_{n,j}^{-2(p_n-1)},\\
    \frac{\la_np_n^2}{2}\int_{E_{n,j}}hf u_n^{p_n}e^{u_n^{p_n}}\,\rd v_{g_0} &=(4\pi w_j+o(1))\ga_{n,j}^{2-p_n}.
\end{aligned}\]
The powers of $\ga_{n,j}$ cancel in the local energy. Globally, we have to sum the two estimates separately over $j$ before taking the powers in \eqref{eq:global-energy}. Put $K_n=\min_j\ga_{n,j}$. For $p_0<2$ we have $\ga_{n,j}/K_n\to1$. For $p_0=2$ we obtain $1\le\ga_{n,j}/K_n\le C$ at distinct blow-up points. This suffices, since
    \[ \left(\frac{\ga_{n,j}}{K_n}\right)^{2-p_n}\to1,\qquad \left[\sum_j w_j\left(\frac{\ga_{n,j}}{K_n}\right)^{-2(p_n-1)}\right]^{\frac{2-p_n}{p_n}}\to1. \]
In both cases the powers of $K_n$ cancel. Together with the estimates outside the regions $E_{n,j}$, this gives $\beta_n\to4\pi\sum_j w_j$.

Finally, the leading terms do not determine the sign of $\beta_n-\beta$. For the role of higher-order energy estimates in the regular case, we refer to \cite{MalchiodiMartinazzi14,ManciniMartinazzi17,DMMT22}. 
For $p_n\ge1+\epsilon$ we apply the Pohozaev identity on smaller disks and use the strict concavity of $t\mapsto t^{(p_n-1)/p_n}$. With respect to the probability measure proportional to $hfe^{u_n^{p_n}}\,\rd v_{g_0}$ on such a disk, the variance of $u_n^{p_n}$ is bounded from below by a positive constant, since the limiting profile is nonconstant. On a disk of height $H_{n,j}$, the resulting gain in the energy is bounded below by $cH_{n,j}^{-2p_n}$, while the error in the normalized Pohozaev identity is $o(H_{n,j}^{-2p_n})$. By Lemma~\ref{lem:strict-local-energy} and H\"older's inequality, the resulting disjoint disks $F_{n,j}$ satisfy
    \[ \beta_n\ge\sum_j\beta_n(F_{n,j})>4\pi\sum_j w_j=\beta. \]

\smallskip
\noindent\textbf{Organization of the paper.}
In Section~\ref{sec:preliminaries} we recall the estimates of \cite[Sections~6--8]{ChenLiPartI} and fix the notation. Sections~\ref{sec:positive-estimates} and~\ref{sec:integer-estimates} are devoted to the local analysis at points of positive noninteger order and nonnegative integer order, respectively. In Section~\ref{sec:compactness} we compare the heights of the bubbles when $p_n\to2$ and complete the proofs of Theorems~\ref{thm:global-quantization} and~\ref{thm:compactness} and Corollary~\ref{cor:uniform-compactness}. Finally, in Section~\ref{sec:degree} we prove Theorem~\ref{thm:degree} and Corollary~\ref{cor:degree-examples}.

\vskip 0.1in
\paragraph{\bf Disclosure on AI assistance.}
Discussions with ChatGPT and Codex, mainly 6.2-sol and 6.2-Astra, helped shape the proof strategies and detailed arguments.

\section{Preliminaries and notations}\label{sec:preliminaries}
Let $(u_n)_n$ be a sequence of solutions of \eqref{eq:global-pde} satisfying \eqref{eq:global-assumptions}. Passing to a subsequence, we assume that $p_n\to p_0\in[1,2]$. We recall from \cite[Sections~6--8]{ChenLiPartI} the notation and the estimates used in the proof of the local quantization theorems.
Throughout the paper, we denote the functions
\be\label{SP-0}     \SR_n=\la_np_nhf u_n^{p_n-1}e^{u_n^{p_n}},\qquad \PR_n=\la_nhf(e^{u_n^{p_n}}-1), \ee
and the parameter
\be\label{Lambda} \La_n=\log(1/\la_n). \ee 
In particular, $\int_\Sigma\SR_n\,\rd v_0=M_n$, where $M_n$ is given by \eqref{eq:mass}. By \cite[Lemma~6.1 and Proposition~6.2]{ChenLiPartI}, there is a nonempty finite set $S$ such that $u_n$ is locally bounded on $\Sigma\setminus S$ and blows up at each point of $S$. We choose pairwise disjoint isothermal disks as in \eqref{eq:introduction-local-problem}. In the disk centered at $q\in S$ we write $\al=\al_q$, with $\al_q=0$ if $q\notin D$. If $g_0=e^{2\vp}|\rd x|^2$ and $h=|x|^{2\al}\widehat h_q$ in these coordinates, we put
    \[ h_n=e^{2\vp}\widehat h_q,\qquad f_n=h_n\cdot(f\circ\chi^{-1}), \]
where $\chi$ denotes the coordinate map. In local integrals we use the same symbols $\SR_n$ and $\PR_n$ for the densities with respect to $\rd x$, so that
\be\label{SP}      \SR_n=\la_np_n|x|^{2\al}f_nu_n^{p_n-1}e^{u_n^{p_n}},\qquad \PR_n=\la_n|x|^{2\al}f_n(e^{u_n^{p_n}}-1). \ee
In particular, on any subdomain $\Omega$ of the disk,
\be\label{eq:recalled-energy}
    \beta_n(\Omega)=\left(\frac{p_n^2}{2}\int_\Omega\PR_n\,\rd x\right)^{\frac{2-p_n}{p_n}}\left(\frac{p_n}{2}\int_\Omega u_n\SR_n\,\rd x\right)^{\frac{2(p_n-1)}{p_n}}. 
\ee
The estimates of \cite[Proposition~6.3]{ChenLiPartI} give 
\be cM_n\le u_n\le CM_n,\qquad |\nabla u_n|\le CM_n \quad \text{on }\pa B_\kappa. \ee 

For each $q\in S$, at least one selected bubble concentrates at $q$. Suppose that there are $N$ regular bubbles concentrating at $q$, and denote their centers by $x_{n,i}$, $1\le i\le N$. We reserve the index $i=0$ for a singular bubble when one is selected and put $x_{n,0}=0$.

We first define the separation radii. If $\al=0$, i.e., $m=0$ in Theorem~\ref{thm:integer}, then all the selected bubbles are regular, and we set
    \[r_{n,i}=\frac13\min\left\{\kappa,\min_{\substack{1\le j\le N\\j\ne i}}|x_{n,i}-x_{n,j}|\right\},\quad 1\le i\le N.\]
If $\al\ne0$, we set
\be\label{eq:rd-radii}
\begin{aligned}
    r_{n,i}&=\frac13\min\left\{\kappa,|x_{n,i}|,\min_{\substack{1\le j\le N\\j\ne i}}|x_{n,i}-x_{n,j}|\right\},\quad 1\le i\le N,\\
    r_{n,0}&=\frac13\min\left\{\kappa,\min_{1\le j\le N}|x_{n,j}|\right\}.
\end{aligned}
\ee
Here and below, we omit the minimum over an empty set.
For each regular bubble, we set
    \[\ga_{n,i}=u_n(x_{n,i}),\quad s_i=1\quad\text{and}\quad b_{n,i}=\begin{cases}
    f_n(x_{n,i}),&\text{if }\al=0,\\
    |x_{n,i}|^{2\al}f_n(x_{n,i}),&\text{if }\al\ne0,
    \end{cases}\quad 1\le i\le N.\]
If a singular bubble is selected at the origin, we set
    \[\ga_{n,0}=\begin{cases}
    u_n(0),&\text{if }\al\notin\Z,\\
    \displaystyle\max_{\overline B_{r_{n,0}}(0)}u_n,&\text{if }\al\in\N,
    \end{cases}
    \qquad s_0=1+\al\quad\text{and}\quad b_{n,0}=f_n(0).\]
For each selected bubble, we define its scale $\mu_{n,i}$ by
\be\label{eq:recalled-scales}
    \la_np_n^2b_{n,i}\mu_{n,i}^{2s_i}\ga_{n,i}^{2(p_n-1)}e^{\ga_{n,i}^{p_n}}=8s_i^2.
\ee
By \cite[Section~6]{ChenLiPartI}, we have
    \[\ga_{n,i}\to+\iy\quad\text{and}\quad\frac{\mu_{n,i}}{r_{n,i}}\to0.\]
We denote by $\bar u_{n,i}(r)$ the average of $u_n$ over $\pa B_r(x_{n,i})$.

For each regular bubble and each singular bubble of noninteger order, we further define the radial profile $t_{n,i}$ and the comparison radius $r_{n,i}^{(\eta)}$ by
\be\label{eq:recalled-comparison-radii}
\begin{gathered}
    t_{n,i}(r)=\log\left(1+\left(\frac{r}{\mu_{n,i}}\right)^{2s_i}\right),\\
    t_{n,i}(r_{n,i}^{(\eta)})=\frac{\eta p_n}{2}\ga_{n,i}^{p_n},\quad\text{for}\quad 0<\eta<1.
\end{gathered}
\ee
Let $B_{n,i}$ be the radial solution with value $\ga_{n,i}$ at its center, obtained by freezing the regular coefficients as in \cite[Lemma~8.2]{ChenLiPartI}. The estimates for $B_{n,i}$ are given in \cite[Lemma~7.1]{ChenLiPartI}. In particular, for any fixed $\eta\in(0,1)$, the comparison estimates of \cite[Lemma~8.2]{ChenLiPartI} apply in $B_{\bar r_{n,i}}(x_{n,i})$, where
    \[\bar r_{n,i}=\min\{r_{n,i},r_{n,i}^{(\eta)}\}.\]

Finally, suppose that $\al=m\in\N$ and that a singular bubble is selected at the origin. Identifying $\R^2$ with $\C$, we obtain from \cite[Lemma~6.8]{ChenLiPartI} that, after passing to a subsequence,
    \[\frac{p_n}{2}\ga_{n,0}^{p_n-1}\bigl(\ga_{n,0}-u_n(\mu_{n,0}z)\bigr)\to\log(1+|z^{s_0}-c|^2)\quad\text{in }C^1_{\loc}(\R^2),\]
for some $c\in\C$. We emphasize that, in this case, the limiting profile need not be radially symmetric and $\ga_{n,0}$ need not coincide with $u_n(0)$. The corresponding integral estimates are given in \cite[Lemmas~7.2 and~8.3]{ChenLiPartI}.

Throughout the paper we adopt the following conventions.
\begin{itemize}[labelindent=0pt,leftmargin=*]
\item The letters $c$ and $C$ denote positive constants independent of $n$ that may vary from line to line. Unless otherwise stated, all limits are taken as $n\to+\iy$. We pass to subsequences without relabeling and occasionally omit the index $n$ when no confusion can arise.
\item For $B_n>0$, we write $A_n=O(B_n)$ if $|A_n|\le CB_n$ and $A_n=o(B_n)$ if $A_n/B_n\to0$. For positive sequences, $A_n\lesssim B_n$ means $A_n\le CB_n$, and $A_n\asymp B_n$ means $cB_n\le A_n\le CB_n$. We write $A_n\ll B_n$ or, equivalently, $B_n\gg A_n$ if $A_n=o(B_n)$.
\item We set $\al_a=0$ for $a\in\Sigma\setminus D$. We denote the distance and the volume element of $g_0$ by $d_{g_0}$ and $\rd v_0=\rd v_{g_0}$, respectively. In isothermal coordinates we use the same notation for a function on $\Sigma$ and its coordinate representation. We write $B_r(x)$ for the Euclidean disk of radius $r$ centered at $x$, $B_r=B_r(0)$ and $\dist(x,E)=\inf_{y\in E}|x-y|$.
\item On a circle, $\nu$ and $\tau$ denote the outward unit normal and a unit tangent, respectively, and $\rd\sigma$ denotes arc length. We write $\bar u_n(r)$ and $\bar u_{n,i}(r)$ for the averages of $u_n$ over $\pa B_r$ and $\pa B_r(x_{n,i})$, respectively. For a radial function $v$, we write $v(r)$ for $v(x)$ when $|x|=r$.
\end{itemize}

\section{Singularity with positive non-integer order}
\label{sec:positive-estimates}

We work in a fixed isothermal chart centered at a blow-up point of order $\al\in(0,+\iy)\setminus\N$. We use the selection and the comparison estimates of \cite[Lemmas~6.7 and~8.2]{ChenLiPartI}, with the notation of Section~\ref{sec:preliminaries}. Passing to a subsequence, we may assume that all the ratios of distances and heights considered below have limits in $[0,+\iy]$.

\subsection{Extension to the separation radii}

We first show that the radial approximation holds up to any fixed level strictly less than one. We order the radii as in \cite[Sections~3.1 and~4.1]{ChenLiPartII} and compare the heights as in \cite[Theorem~4.1, Step~4.1]{DMMT22}. The difficulty here occurs when several regular bubbles approach the origin at different rates. We shall first compare their heights on the smallest scale on which the origin appears and then apply the Pohozaev identity on that scale.

Let $J$ denote the index set of the selected bubbles, so that
\be
    J=\begin{cases}
    \{1,\ldots,N\},&\text{in Type~I},\\
    \{0,\ldots,N\},&\text{in Type~II}.
    \end{cases}
\ee
We use the separation radii defined in \eqref{eq:rd-radii}. In Type~I we also write $s_0=1+\al$ for the weight of the conical point, although $0\notin J$. For $j\in J$, set
\be\label{eq:rd-logarithms}
 L_{n,j}(r)= \begin{cases}
  \log\bigl(1/(\la_n r^{2s_0})\bigr),&j=0,\\
  \log\bigl(1/(\la_n r^2|x_{n,j}|^{2\al})\bigr),&j\ge1.
 \end{cases}
\ee
Fix $\eta\in(0,1)$. For $\mu_{n,j}\ll r\le\bar r_{n,j}$, we have
\be\label{eq:rd-mean} \frac{p_n}{2}\bar u_{n,j}(r)\ga_{n,j}^{p_n-1} +\left(1-\frac{p_n}{2}\right)\ga_{n,j}^{p_n} +2(p_n-1)\log\ga_{n,j} =L_{n,j}(r)+O(1). \ee
Indeed, by \eqref{eq:recalled-scales} and \eqref{eq:recalled-comparison-radii},
\[ t_{n,j}(r)= \ga_{n,j}^{p_n}+2(p_n-1)\log\ga_{n,j}-L_{n,j}(r)+O(1). \]
On the other hand, by radial comparison, $(p_n/2)\ga_{n,j}^{p_n-1}(\ga_{n,j}-\bar u_{n,j}(r))=t_{n,j}(r)+O(1)$. Combining these equalities, we obtain \eqref{eq:rd-mean}. We also recall from \cite[Lemmas~6.1 and~6.6, (6.17)]{ChenLiPartI} that
\be\label{eq:rd-input}
\begin{gathered}
 \dist(x,\{0,x_{n,1},\ldots,x_{n,N}\}) |\nabla(u_n^{p_n})(x)|\le C,\\
 \dist(x,\{0,x_{n,1},\ldots,x_{n,N}\})^2 \la_n|x|^{2\al}f_nu_n^{2(p_n-1)}e^{u_n^{p_n}}\le C,\\
 \int_\Sigma(\SR_n+hu_n)\,\rd v_0\le C.
\end{gathered}
\ee
The first two estimates apply outside the singular core when such a core is present. At the endpoint $\bar r_{n,j}$ of the comparison we have, by \cite[Lemma~8.2]{ChenLiPartI},
\be\label{eq:rd-smallness}
\begin{cases}
 \log\ga_{n,j} =o\bigl(\log(1/(\bar r_{n,j}|x_{n,j}|^\al))\bigr),&j\ge1,\\
 \log\ga_{n,0}=o\bigl(\log(1/\bar r_{n,0})\bigr),&j=0.
\end{cases}
\ee
Since $\bar r_{n,j}\le |x_{n,j}|/3$ for $j\ge1$, we obtain $\bar r_{n,j}\ga_{n,j}^A\to0$ for any fixed $A>0$. We shall prove \eqref{eq:good-radii} below by induction. If this estimate fails at $i$, then $r_{n,i}$ itself is an endpoint as above for some $\eta<1$.

We begin with an observation concerning the origin when the selection gives only regular bubbles.

\begin{lemma}\label{lem:rd-hole}
Suppose $0\notin J$ and $B_{3\rho_n}\cap\{x_{n,j}:j\in J\}=\varnothing$, where $\rho_n\to0$. If $V_n=\max_{\overline B_{\rho_n}}u_n\to+\iy$, then
\be\label{eq:rd-hole-bound} V_n \le \max_{\pa B_{\rho_n}}u_n +CV_n^{1-p_n}. \ee
In particular, $V_n^{p_n}\le \max_{\pa B_{\rho_n}}u_n^{p_n}+C$.
\end{lemma}

\begin{proof}
The first assertion is precisely \cite[(6.44)]{ChenLiPartI}, which applies to every nonzero order when no singular bubble is selected. By the mean value theorem,
\[ V_n^{p_n}-\max_{\pa B_{\rho_n}}u_n^{p_n}\le p_n V_n^{p_n-1}\bigl(V_n-\max_{\pa B_{\rho_n}}u_n\bigr)\le C. \]
\end{proof}

\begin{lemma}\label{lem:rd-matching}
Let $i\in J$, $\delta_n=r_{n,i}$ and $\Ga_n=\ga_{n,i}$. Suppose that for some fixed $\eta\in(0,1)$,
\[ t_{n,i}(\delta_n)\le\eta p_n\Ga_n^{p_n}/2. \]
Set $J_i=\{j\in J:|x_{n,j}-x_{n,i}|=O(\delta_n)\}$ and $A_n=\bar u_{n,i}(\delta_n)$. Then $A_n\asymp\Ga_n$ and
\be\label{eq:rd-platform} u_n=A_n+O(\Ga_n^{1-p_n}), \qquad u_n\ge c\Ga_n. \ee
The first estimate holds locally uniformly in the coordinates $(x-x_{n,i})/\delta_n$ away from the limits of the centers and the origin. The second holds on $B_{R\delta_n}(x_{n,i})$ for every fixed $R>0$, with $c$ depending on $R$. Moreover, if $j\in J_i$ satisfies \eqref{eq:good-radii} and
\[ \log(\delta_n/r_{n,j}^{(\eta_2)}) =O(\ga_{n,j}^{p_n}) \]
for some $\eta_2\in(0,1)$, then
\be\label{eq:rd-green-inequality}
\begin{aligned}
 &\frac{p_n}{2}A_n\ga_{n,j}^{p_n-1} +\left(1-\frac{p_n}{2}\right)\ga_{n,j}^{p_n} +2(p_n-1)\log\ga_{n,j}\\
 &\hspace{18mm}\le L_{n,j}(\delta_n) +C\left[1+ \left(\frac{\ga_{n,j}}{\Ga_n}\right)^{p_n-1}\right].
\end{aligned}
\ee
\end{lemma}

\begin{proof}
By the comparison at $i$, $A_n\ge(1-\eta)\Ga_n+O(\Ga_n^{1-p_n})$. Integrating the first inequality in \eqref{eq:rd-input} along paths in the punctured limit plane gives $u_n^{p_n}=A_n^{p_n}+O(1)$ locally uniformly there. To obtain the lower bound across the punctures, choose $R'>R$ so large that the disk $B_n=B_{R'\delta_n}(x_{n,i})$ contains the whole group and its boundary stays away from the punctures in the rescaled variables. Set
\[ \psi_n(x)=\int_{B_n}G_{B_n}(x,y)|y|^{2\al}h_n(y)u_n(y)\,\rd y, \qquad -\Delta(u_n+\psi_n)=\SR_n. \]
Since $|x|^{2\al}h_n$ is bounded, \cite[(6.9)]{ChenLiPartI} yields $\||x|^{2\al}h_nu_n\|_{L^t}\le CM_n$ for any fixed $1<t<+\iy$. It follows by scaling that
\[ 0\le\psi_n\le CM_n\delta_n^{2-2/t} =o(\Ga_n^{1-p_n}). \]
Here we used \eqref{eq:rd-smallness} at $\delta_n$. The minimum principle applied to $u_n+\psi_n$ gives the second inequality in \eqref{eq:rd-platform}.

Fix $0<\eta_1<\eta_2$. In the Green representation of $u_n+\psi_n$, keep only the integral of $\SR_n$ over $B_{r_{n,j}^{(\eta_1)}}(x_{n,j})$. By \cite[(7.6)]{ChenLiPartI}, this disk carries mass $8\pi s_j(p_n\ga_{n,j}^{p_n-1})^{-1}(1+O(\ga_{n,j}^{-p_n}))$. Since $r_{n,j}^{(\eta_1)}=o(r_{n,j}^{(\eta_2)})$, taking the average on the larger circle yields
\[ \bar u_{n,j}(r_{n,j}^{(\eta_2)})\ge A_n+ \frac{4s_j}{p_n\ga_{n,j}^{p_n-1}} \log\frac{\delta_n}{r_{n,j}^{(\eta_2)}} -C\Ga_n^{1-p_n}-C\ga_{n,j}^{1-p_n}. \]
Indeed the error in the mass is multiplied by a logarithm of order $O(\ga_{n,j}^{p_n})$. Applying \eqref{eq:rd-mean} at the larger radius and using $L_{n,j}(r)-L_{n,j}(\delta_n)=2s_j\log(\delta_n/r)$, we obtain \eqref{eq:rd-green-inequality}.
\end{proof}

\begin{lemma}\label{lem:rd-finite-configuration}
Let $\delta_n\to0$, $i\in J$, $\Ga_n=\ga_{n,i}$ and $J_i=\{j\in J:|x_{n,j}-x_{n,i}|=O(\delta_n)\}$. Suppose that for every $j\in J_i$,
\[r_{n,j}\asymp\delta_n,\qquad\ga_{n,j}\asymp\Ga_n,\qquad r_{n,j}\le r_{n,j}^{(\eta_3)}\]
for some fixed $\eta_3\in(0,1)$. Assume also that, for any fixed $\theta\in(0,1)$,
\[\bar u_{n,j}(\theta r_{n,j})=A_n+O(\Ga_n^{1-p_n}),\qquad L_{n,j}(r_{n,j})=L_{n,i}(r_{n,i})+O(1),\]
where $A_n\asymp\Ga_n$ is independent of $j$.

Then $J_i=\{i\}$. Moreover, if $|x_{n,i}|=O(\delta_n)$, then $i=0$.
\end{lemma}

\begin{proof}
We first compare the heights. For $t>0$, let
\[ \Phi_n(t)=\frac{p_n}{2}A_nt^{p_n-1} +\left(1-\frac{p_n}{2}\right)t^{p_n} +2(p_n-1)\log t. \]
By \eqref{eq:rd-mean}, $\Phi_n(\ga_{n,j})=\Phi_n(\Ga_n)+O(1)$. For $t\asymp\Ga_n$,
\[ \Phi_n'(t)=\frac{p_n(p_n-1)}2A_nt^{p_n-2} +p_n\left(1-\frac{p_n}{2}\right)t^{p_n-1} +\frac{2(p_n-1)}t\ge c\Ga_n^{p_n-1}. \]
For $p_n\le3/2$ the second term gives the lower bound, while for $p_n\ge3/2$ the first term suffices. The mean value theorem gives
\be\label{eq:rd-additive-sync} \ga_{n,j}-\Ga_n=O(\Ga_n^{1-p_n}),\qquad (\Ga_n/\ga_{n,j})^{p_n-1}\to1. \ee

We next determine the limit away from the centers. Fix $\eta_3<\widetilde\eta<1$. Using $(1-b)^p\le1-pb+(p-1)b^2$ for $0\le b\le1$ and $1\le p\le2$ in the comparison near $x_{n,i}$, we obtain
\be\label{eq:rd-vanishing-neck} \delta_n^2\la_n|x|^{2\al}f_n \Ga_n^{2(p_n-1)}e^{u_n^{p_n}} \le C_K e^{-(1-\widetilde\eta)t_{n,i}(\delta_n)} =:C_K\epsilon_n\to0. \ee
This estimate extends to every compact set $K$ in the rescaled plane away from the limits of the centers and of the origin by \eqref{eq:rd-input}. In particular we do not need a rate of convergence for $\epsilon_n$.

We say that the origin is visible if $|x_{n,i}|=O(\delta_n)$. If it is visible and $0\notin J$, fix $\varepsilon>0$ so small that $B_{3\varepsilon\delta_n}$ contains no center. Applying Lemma~\ref{lem:rd-hole} in $B_{\varepsilon\delta_n}$, we find
\[ \delta_n^{2s_0}\la_n\Ga_n^{2(p_n-1)}e^{u_n^{p_n}} \le C_\varepsilon\epsilon_n. \]
Since $|x|^{2\al}\le C_\varepsilon\delta_n^{2\al}$ there, integration yields
\be\label{eq:rd-outer-hole-masses} \Ga_n^{p_n-1}\int_{B_{\varepsilon\delta_n}}\SR_n=O(\epsilon_n), \qquad \Ga_n^{2(p_n-1)}\int_{B_{\varepsilon\delta_n}}\PR_n=O(\epsilon_n). \ee

Set $b_n=0$ if the origin is visible and $b_n=x_{n,i}$ otherwise. Let $c_n=(p_n/2)\Ga_n^{p_n-1}$, $W_n(x)=c_n(u_n(b_n+\delta_n x)-A_n)$ and $\xi_j=\lim_n(x_{n,j}-b_n)/\delta_n$. By \eqref{eq:rd-smallness} and \eqref{eq:rd-vanishing-neck}, elliptic estimates give $W_n\to W$ in $C^1_{\loc}(\R^2\setminus\{\xi_j:j\in J_i\})$. Indeed, when $0\notin J$ the preceding estimate bounds the rescaled nonlinear term even at the origin, and the Dirichlet estimate on the small disk gives the required local bound for $W_n$. Integrating the equation about $\xi_j$ and using \eqref{eq:rd-additive-sync}, we obtain the logarithmic coefficient $-2s_j$. The gradient estimate in \eqref{eq:rd-input} excludes higher order poles and shows that the gradient of the remaining entire harmonic function vanishes at infinity. Consequently,
\be\label{eq:rd-log-limit} W=C_0-2\sum_{j\in J_i}s_j\log|x-\xi_j|, \ee
with the singular term present only for a selected singular bubble. Moreover,
\be\label{eq:rd-normalized-core} c_n\int_{B_{r_{n,j}/4}(x_{n,j})}\SR_n\to4\pi s_j,\qquad c_n^2\int_{B_{r_{n,j}/4}(x_{n,j})}\PR_n\to2\pi s_j. \ee
The radial tails are dominated by $(1+|y|^2)^{-(2-\widetilde\eta)}$, or by $|y|^{2\al}(1+|y|^{2s_0})^{-(2-\widetilde\eta)}$. The remaining mass vanishes by \eqref{eq:rd-vanishing-neck} and \eqref{eq:rd-outer-hole-masses}.

To conclude, we apply the Pohozaev identity. Let
\[ P_n(x,t)=\la_n|x|^{2\al}f_n(x)(e^{t^{p_n}}-1) -\tfrac12|x|^{2\al}h_n(x)t^2. \]
As in \cite[Lemma~2]{Pohozaev65}, multiplying the equation by $(x-b)\cdot\nabla u_n$ and integrating on $B_r(b)$ gives
\be\label{eq:rd-dilation}
\begin{aligned}
 r\int_{\pa B_r(b)} \left(\tfrac12|\nabla u_n|^2-|\pa_\nu u_n|^2\right) &=r\int_{\pa B_r(b)}P_n(x,u_n)\\
 &\quad-\int_{B_r(b)} (2P_n+(x-b)\cdot\nabla_xP_n)(x,u_n).
\end{aligned}
\ee
For $b=0$, integration on a punctured disk gives the same identity in the limit since, for fixed $n$, $\nabla u_n$ is bounded at the origin and $x\cdot\nabla |x|^{2\al}=2\al|x|^{2\al}$.

Apply \eqref{eq:rd-dilation} on $B_{R\delta_n}(b_n)$ and multiply by $c_n^2$. The comparison inside the separated disks, the neck bound, and \eqref{eq:rd-hole-bound} give $u_n\le C_R\Ga_n$ there. Consequently the linear volume and linear boundary terms are bounded by
\[
 \begin{cases}
 C_R\Ga_n^{2p_n}\delta_n^{2s_0},&b_n=0,\\
 C_R\Ga_n^{2p_n}\delta_n^2|x_{n,i}|^{2\al},&b_n=x_{n,i},
 \end{cases}
\]
and both expressions tend to zero by \eqref{eq:rd-smallness}. The primitive boundary term tends to zero by \eqref{eq:rd-vanishing-neck}. For $b_n=0$ the coefficient of the primitive in the volume term is $2s_0+x\cdot\nabla\log f_n(x)$. For a remote origin it is $2+O_R(\delta_n/|x_{n,i}|+\delta_n)$. In either case the coefficient error tends to zero uniformly on the integration disk.

Write $W_*=\sum_{j\in J_i}s_j$. Taking $n\to\iy$ and then $R\to\iy$ in \eqref{eq:rd-log-limit} gives $\nabla W=-2W_*\nu/R+O(R^{-2})$ on the outer circle. Its stress in \eqref{eq:rd-dilation} tends to $-4\pi W_*^2$. By \eqref{eq:rd-normalized-core}, the primitive mass is $2\pi W_*$ in the same normalization. The resulting identity is
\be\label{eq:rd-counting}
 \left(\sum_{j\in J_i}s_j\right)^2= \begin{cases}
   \sum_{j\in J_i}s_j,&\text{origin not visible},\\
   s_0\sum_{j\in J_i}s_j,&\text{origin visible}.
 \end{cases}
\ee
Since $W_*>0$, it equals one if the origin escapes to infinity and $s_0$ otherwise. In the latter case $s_0\notin\N$, so the group must contain the singular bubble. Its weight already equals $W_*$.
\end{proof}

\begin{lemma}\label{lem:rd-away}
Order the regular centers so that $r_{n,1}\le\cdots\le r_{n,N}$. Suppose $r_{n,i}=o(|x_{n,i}|)$ and \eqref{eq:good-radii} holds for every $j<i$ with $|x_{n,j}-x_{n,i}|=O(r_{n,i})$. Then
\[ \liminf_n\frac{2t_{n,i}(r_{n,i})} {p_n\ga_{n,i}^{p_n}}\ge1. \]
\end{lemma}

\begin{proof}
Suppose by contradiction that the assertion fails. Use $\delta_n,\Ga_n,J_i$ as in Lemma~\ref{lem:rd-matching}. Clearly $|x_{n,j}|/|x_{n,i}|\to1$ for every $j\in J_i$. If $j<i$ belongs to $J_i$, we may apply \eqref{eq:rd-platform} at $r_{n,j}^{(\eta)}$ for every $\eta\in(0,1)$. Thus $c\Ga_n\le(1-\eta+o(1))\ga_{n,j}$. Letting $\eta\uparrow1$, we get
\be\label{eq:rd-earlier-ratio} \Ga_n/\ga_{n,j}\to0. \ee
We claim that $\ga_{n,j}=O(\Ga_n)$ for all $j\in J_i$. Otherwise, after passing to a subsequence, we have $\ga_{n,j}\gg\Ga_n$ for some $j\in J_i$. If $j>i$, then $r_{n,j}\asymp\delta_n$ by the ordering. Since $L_{n,i}(\delta_n)=O(\Ga_n^{p_n})$, we have
\[ t_{n,j}(r_{n,j}) =\ga_{n,j}^{p_n}+2(p_n-1)\log \ga_{n,j}-L_{n,i}(\delta_n)+O(1) =\ga_{n,j}^{p_n}(1+o(1)). \]
Thus \eqref{eq:good-radii} holds at $j$ also in this case. For any fixed $0<\eta_2<1$ the scale identity gives $\log(\delta_n/r_{n,j}^{(\eta_2)})=O(\ga_{n,j}^{p_n})$. Subtracting \eqref{eq:rd-mean} at $i$ from \eqref{eq:rd-green-inequality} at $j$, we obtain
\[
\begin{aligned}
 &\frac{p_n}{2}A_n(\ga_{n,j}^{p_n-1}-\Ga_n^{p_n-1}) +\left(1-\frac{p_n}{2}\right)(\ga_{n,j}^{p_n}-\Ga_n^{p_n}) +2(p_n-1)\log(\ga_{n,j}/\Ga_n)\\
 &\qquad\le C[1+(\ga_{n,j}/\Ga_n)^{p_n-1}].
\end{aligned}
\]
For $p_n\le3/2$, the second summand divided by the right-hand scale $1+(\ga_{n,j}/\Ga_n)^{p_n-1}$ is at least $c\ga_{n,j}\Ga_n^{p_n-1}\to\iy$. For $p_n\ge3/2$ the first summand divided by that scale is at least $c\Ga_n^{p_n}\to\iy$. Both contradict the displayed inequality. Hence $\ga_{n,j}\le C\Ga_n$ for every $j\in J_i$.

It follows from \eqref{eq:rd-earlier-ratio} that $j\ge i$ and hence $r_{n,j}\asymp\delta_n$ for all $j\in J_i$. The argument giving \eqref{eq:rd-earlier-ratio} also shows that no such $j$ can satisfy \eqref{eq:good-radii}. By finiteness, after passing to a subsequence we have $r_{n,j}\le r_{n,j}^{(\eta_3)}$ for some common $\eta_3<1$. Comparison and \eqref{eq:rd-platform} now give all the hypotheses of Lemma~\ref{lem:rd-finite-configuration}. This is impossible since the center realizing the minimum in \eqref{eq:rd-radii} is distinct from $x_{n,i}$ and belongs to $J_i$.
\end{proof}

\begin{lemma}\label{lem:rd-high-inner}
Assume $0\notin J$ and $r_{n,1}\le\cdots\le r_{n,N}$. Let $i$ be the least index for which the inequality
\[ \liminf_n\frac{2t_{n,i}(r_{n,i})} {p_n\ga_{n,i}^{p_n}}\ge1 \]
fails. With $\delta_n$, $\Ga_n$ and $J_i$ as in Lemma~\ref{lem:rd-matching}, we have
\be\label{eq:rd-no-high} \ga_{n,j}\le C\Ga_n\qquad(j\in J_i). \ee
\end{lemma}
\begin{proof}
By Lemma~\ref{lem:rd-away}, we need only consider $\delta_n\asymp|x_{n,i}|$. Suppose by contradiction that $\ga_{n,j}\gg\Ga_n$ for some $j\in J_i$.

\smallskip\noindent\emph{Step 1.} We first show that $p_n\to2$ and $x_{n,j}$ approaches the origin much faster than $x_{n,i}$. Indeed, if $|x_{n,j}|\asymp\delta_n$, the argument of Lemma~\ref{lem:rd-away} applies since the two spatial logarithms differ by $O(1)$. In particular $j>i$ is impossible by the ordering of the radii. Hence $j<i$, $d_n:=|x_{n,j}|=o(\delta_n)$ and \eqref{eq:good-radii} holds at $j$. Since $r_{n,j}\le d_n/3$, we obtain
\be\label{eq:rd-inner-distance} 2s_0\log(1/d_n) \le\left(1-\frac{p_n}{2}+o(1)\right)\ga_{n,j}^{p_n} -\La_n+2(p_n-1)\log \ga_{n,j}+C. \ee
In particular $\log(1/d_n)=O(\ga_{n,j}^{p_n})$ since $\la_n\le C$. The scale identity gives
\[
\begin{aligned}
 2\log\frac{\delta_n}{r_{n,j}^{(\eta_2)}} ={}&\left(1-\frac{\eta_2p_n}{2}\right)\ga_{n,j}^{p_n} -\La_n+2(p_n-1)\log \ga_{n,j}\\
    &{}+2\al\log d_n+2\log\delta_n+O(1) \le C\ga_{n,j}^{p_n}.
\end{aligned}
\]
Since $r_{n,j}^{(\eta_2)}\le r_{n,j}=O(\delta_n)$, this gives $\log(\delta_n/r_{n,j}^{(\eta_2)})=O(\ga_{n,j}^{p_n})$. Subtracting \eqref{eq:rd-mean} at $i$ from \eqref{eq:rd-green-inequality} at $j$, we obtain
\be\label{eq:rd-high-comparison}
\begin{aligned}
 &\frac{p_n}{2}A_n\ga_{n,j}^{p_n-1} +\left(1-\frac{p_n}{2}\right)\ga_{n,j}^{p_n} +2(p_n-1)\log \ga_{n,j}\\
 &\quad\le \frac{p_n}{2}A_n\Ga_n^{p_n-1} +\left(1-\frac{p_n}{2}\right)\Ga_n^{p_n} +2(p_n-1)\log\Ga_n +2\al\log\frac{\delta_n}{d_n}\\
 &\qquad\quad+C\left[1+(\ga_{n,j}/\Ga_n)^{p_n-1}\right].
\end{aligned}
\ee
Dropping the first term on the left hand side and using $\Ga_n=o(\ga_{n,j})$, we get
\[ \left(1-\frac{p_n}{2}\right)\ga_{n,j}^{p_n} \le2\al\log(\delta_n/d_n)+o(\ga_{n,j}^{p_n}). \]
Since $\delta_n<1$ and $\la_n\le C$, combining this with \eqref{eq:rd-inner-distance} gives
\[ 1-\frac{p_n}{2} \le\frac{\al}{s_0}\left(1-\frac{p_n}{2}\right)+o(1). \]
Hence $p_n\to2$. We may suppose $p_n\ge3/2$. Retaining the first positive term in \eqref{eq:rd-high-comparison} now gives
\be\label{eq:rd-strong-inner-distance} \log(\delta_n/d_n) \ge c\left[\Ga_n\ga_{n,j}^{p_n-1}+(2-p_n)\ga_{n,j}^{p_n}\right]. \ee
In particular $d_n/\delta_n$ is smaller than every fixed inverse power of $\ga_{n,j}$.

\smallskip\noindent\emph{Step 2.} We extend the estimates at $j$ up to $r_{n,j}$. For simplicity write $\ga=\ga_{n,j}$, $R=r_{n,j}$, $p=p_n$ and $a=c\Ga_n$, where $c$ is chosen so that $u_n\ge a$ in $B_R(x_{n,j})$ by \eqref{eq:rd-platform}. By \eqref{eq:rd-strong-inner-distance}, $R\ga^A\to0$ for all $A>0$. Applying the comparison with $\eta_1=7/8$ and integrating up to $r_0=r_{n,j}^{(3/4)}$, we obtain
\[ \int_{B_{r_0}(x_{n,j})}\SR_n =\frac{8\pi}{p\ga^{p-1}}\bigl(1+O(\ga^{-p})\bigr). \]
The exact mean equation is
\[ -2\pi r\bar u_{n,j}'(r) =\int_{B_r(x_{n,j})}(\SR_n-|x|^{2\al}h_nu_n). \]
The linear Green potential is smaller than every inverse power of $\ga$. Source positivity and $\bar u_{n,j}(R)\ge a$ first give
\[ \log(R/r_0)=O(\ga^p). \]
Integrating the flux lower bound then yields
\be\label{eq:rd-full-tail-upper} \bar u_{n,j}(r)\le \ga-\frac{2t}{p\ga^{p-1}}+O(\ga^{1-p}), \qquad t=\log(r^2/\mu_{n,j}^2),\quad r_0\le r\le R. \ee
The relative core error is integrated over an interval of length $O(\ga^p)$. The rough gradient estimate gives bounded circular oscillation of $u_n^p$, so $u_n^p$ is bounded above by the $p$-th power of the right side in \eqref{eq:rd-full-tail-upper}, up to $O(1)$. Writing $B(t)=\ga-2t/(p\ga^{p-1})$, one has $a/2\le B(t)\le \ga/4+o(\ga)$, and
\[
\begin{aligned}
 t+B(t)^p-\ga^p &=-\left(1-\frac p2\right)\ga^p -\frac p2 B(t)\ga^{p-1}+B(t)^p\\
 &\le-c\left[(2-p)\ga^p+a\ga^{p-1}\right].
\end{aligned}
\]
Changing variables to $t$ in the source integral proves
\be\label{eq:rd-full-tail-small} \ga^{p-1}\int_{B_R(x_{n,j})\setminus B_{r_0}(x_{n,j})}\SR_n \le C\ga^p e^{-c[(2-p)\ga^p+a\ga^{p-1}]} =o(\ga^{-A}) \ee
for every fixed $A>0$. The weight is comparable to its center value throughout the regular separation disk. A second integration of the mean equation gives
\be\label{eq:rd-full-tail}
\begin{gathered}
 \bar u_{n,j}(R)=\ga-\frac{2}{p\ga^{p-1}}\log(R^2/\mu_{n,j}^2)+O(\ga^{1-p}),\\
 -R\bar u_{n,j}'(R)=\frac4{p\ga^{p-1}}+O(\ga^{1-2p}).
\end{gathered}
\ee
Both statements hold at $R/2$ as well. Evaluation at every fixed level followed by $\eta\uparrow1$ gives
\[ a\le \bar u_{n,j}(R)=o(\ga). \]

\smallskip\noindent\emph{Step 3.} We isolate a group of at least two points near the origin. Take a center in $J_i$ of largest height $H_n^*$, and let $q_n$ be its distance to the nearest other point, including $0$. Group together the points at mutual distance $O(q_n(H_n^*)^A)$ for some $A>0$. After extraction this is an equivalence relation. The class containing the chosen center also contains its nearest neighbor. Its diameter is at most $q_n(H_n^*)^B$ for some $B>0$, and the distance to the remaining points divided by this diameter grows faster than any power of $H_n^*$. By \eqref{eq:rd-strong-inner-distance}, the entire class lies in $B_{o(\delta_n)}(0)$.

If two points in this class are at distance $o(RH^{-A})$ for every $A>0$, where $R$ and $H$ are its diameter and largest height, pass to their equivalence class under this finer relation. The new class is proper, as it cannot contain both endpoints of a diameter. Its distance to the other points still exceeds its diameter times every fixed power of its largest height. Repeating finitely many times, we obtain a set $I$ of at least two indices. Denoting its diameter, largest regular height, least mutual distance and distance to the complement by $R_n,H_n,\rho_n,D_n$, respectively, we have for some $B>0$
\be\label{eq:rd-inner-group}
\begin{gathered}
 \rho_n\ge R_nH_n^{-B},\qquad D_n/(R_nH_n^A)\to\iy,\\
 R_nH_n^A=o(\delta_n),\qquad R_nH_n^A\to0 \quad\hbox{for every fixed }A>0.
\end{gathered}
\ee
In particular $r_{n,j}=o(\delta_n)$ for $j\in I\setminus\{0\}$. Thus $j<i$, so \eqref{eq:rd-earlier-ratio} and the estimates of Step~2 hold at $j$.

Take $b_n=0$ if $0\in I$, and otherwise take $b_n$ to be a regular center indexed by $I$. Use the buffer $B_{R_nH_n^6}(b_n)$. Remove each regular disk of radius $r_{n,j}/2$ and, when $0\in I$, a disk about $0$ whose radius is a sufficiently small fixed fraction of the distance to the nearest regular center. All removed radii are between $cR_nH_n^{-B}$ and $CR_n$. For each regular member, write
\[ A_{n,j}=\bar u_{n,j}(r_{n,j}/2), \]
and use subscripts $H$ and $K$ for members of maximal and minimal height, respectively. By \eqref{eq:rd-full-tail}, the mean $A_{n,H}$ satisfies
\[
\begin{aligned}
 \log\!\left(r_{n,H}^2\la_n b_{n,H} H_n^{2(p_n-1)}e^{A_{n,H}^{p_n}}\right) ={}&-\left(1-\frac{p_n}{2}\right)H_n^{p_n}\\
 &-\frac{p_n}{2}A_{n,H}H_n^{p_n-1} +A_{n,H}^{p_n}+O(1)\\
 \le{}&-c\Ga_nH_n^{p_n-1}.
\end{aligned}
\]
Here $c\Ga_n\le A_{n,H}=o(H_n)$. Paths from this circle through the remaining buffer satisfy
\[ \int\frac{\rd s}{\dist(x,\{0\}\cup\{x_{n,j}:j\in I\setminus\{0\}\})} \le C\left(1+\log\frac{R_nH_n^6}{\rho_n}\right)\le C\log H_n. \]
Use finitely many segments with detours around the removed disks. Integrating \eqref{eq:rd-input}, and absorbing coefficient and length ratios into fixed powers of $H_n$, yields
\be\label{eq:rd-inner-neck-pointwise} R_n^2\la_n|x|^{2\al}f_nu_n^{2(p_n-1)}e^{u_n^{p_n}} \le H_n^Ce^{-c\Ga_nH_n^{p_n-1}}. \ee
If $0\in I$, Lemma~\ref{lem:rd-hole} gives the same estimate in the omitted disk about the origin since $|x|^{2\al}$ attains its maximum on the boundary. Thus the integrals of the source and its primitive outside the regular disks are $o(H_n^{-A})$ for every $A>0$.

\smallskip\noindent\emph{Step 4.} We now compare $H_n$ with $K_n=\min_{j\in I\setminus\{0\}}\ga_{n,j}$. By \eqref{eq:rd-full-tail-small}, each regular disk carries source at most $CK_n^{1-p_n}$. Recall that the signed measure $(\SR_n-hu_n)\,\rd v_0$ has uniformly bounded total variation. In the Green representation the identity
\[ \frac1{2\pi}\int_0^{2\pi}\log|z+re^{it}-y|\,\rd t =\log\max\{r,|z-y|\} \]
bounds the difference of any two comparison kernels by $C\log H_n$ inside the buffer and by $CH_n^{-6}$ outside. The local linear potential is superpolynomially small by \eqref{eq:rd-inner-group} and the moment bounds. Hence
\be\label{eq:rd-inner-mean-difference} |A_{n,j}-A_{n,k}|\le CK_n^{1-p_n}\log H_n+CH_n^{-6}+o(H_n^{-A}). \ee
Each identity at the separation radius in \eqref{eq:rd-full-tail} has the form
\[ \frac{p_n}{2}A_{n,j}\ga_{n,j}^{p_n-1} +\left(1-\frac{p_n}{2}\right)\ga_{n,j}^{p_n} +2(p_n-1)\log\ga_{n,j} =L_{n,j}(r_{n,j})+O(1). \]
The right-hand sides differ by $O(\log H_n)$ because the ratios of the radii and, when the origin is visible, of the distances to the origin are bounded above and below by fixed powers of $H_n$. Subtract the identities for $H_n$ and $K_n$, multiplying \eqref{eq:rd-inner-mean-difference} by the smaller factor $K_n^{p_n-1}$. This gives
\be\label{eq:rd-inner-sync}
\begin{aligned}
 &\frac{p_n}{2}A_{n,H}(H_n^{p_n-1}-K_n^{p_n-1})\\
 &\quad+\left(1-\frac{p_n}{2}\right)(H_n^{p_n}-K_n^{p_n}) +2(p_n-1)\log(H_n/K_n)\le C\log H_n+o(1).
\end{aligned}
\ee
The terms are nonnegative and $A_{n,H}\ge c\Ga_n$. Since $p_n-1\ge1/2$,
\[ 1-(K_n/H_n)^{p_n-1} \le\frac{C\log H_n}{\Ga_nH_n^{p_n-1}}+o(1)\to0. \]
Hence $\ga_{n,j}/H_n\to1$ for every $j\in I\setminus\{0\}$.

\smallskip\noindent\emph{Step 5.} We apply \eqref{eq:rd-dilation} on $B_{T_n}(b_n)$ with $T_n=R_nH_n$ and multiply by $c_n^2$, where $c_n=(p_n/2)H_n^{p_n-1}$. Since all the regular disks of $I$ are contained in $B_{CR_n}(b_n)$, the Green representation on $\pa B_{T_n}(b_n)$ gives
\[ \nabla(c_nu_n)=-2\sum_{j\in I\setminus\{0\}} (H_n/\ga_{n,j})^{p_n-1} \frac{x-b_n}{T_n^2}+o(T_n^{-1}). \]
The multipole error is $O(R_n/T_n)$ after multiplication by $T_n$. The noncore error is superpolynomially small by \eqref{eq:rd-inner-neck-pointwise} and local integrability of $|x-y|^{-1}$. The exterior signed source contributes at most $Cc_nT_n/(R_nH_n^6)=o(1)$ in this normalization. The linear potential has an $L^q$ forcing bound for $q>2$. Its normalized gradient vanishes by \eqref{eq:rd-inner-group}. The primitive boundary term vanishes by the same pointwise estimate. Quadratic terms and coefficient errors vanish since $R_n$ is superpolynomially small and $u_n\le CH_n$. When $0\notin I$, $T_n=o(|b_n|)$. When $0\in I$, $x\cdot\nabla(|x|^{2\al}h_n)=(2\al+O(T_n))|x|^{2\al}h_n$.

Let $m=|I\setminus\{0\}|$. Each regular disk contributes $4\pi+o(1)$ to the normalized source and $2\pi+o(1)$ to the normalized primitive. As in \eqref{eq:rd-counting}, we conclude that $m^2=m$ if $0\notin I$, while $m^2=s_0 m$ if $0\in I$. The former contradicts $m\ge2$, and the latter contradicts $m\ge1$ and $\al\notin\N$. This proves \eqref{eq:rd-no-high}.
\end{proof}

\begin{lemma}\label{lem:rd-typeI}
If $0\notin J$, then for each $1\le i\le N$,
\be\label{eq:rd-typeI-conclusion} \liminf_n\frac{2t_{n,i}(r_{n,i})} {p_n\ga_{n,i}^{p_n}}\ge1 . \ee
\end{lemma}

\begin{proof}
Up to renumbering we may assume $r_{n,1}\le\cdots\le r_{n,N}$. If \eqref{eq:rd-typeI-conclusion} fails, choose the least such $i$. By Lemma~\ref{lem:rd-away}, $\delta_n=r_{n,i}\asymp |x_{n,i}|$. By Lemma~\ref{lem:rd-high-inner}, all the heights in $J_i$ are $O(\ga_{n,i})$. Thus \eqref{eq:rd-earlier-ratio} excludes any $j<i$ from $J_i$. It follows that
\[ r_{n,j}\asymp\delta_n,\qquad |x_{n,j}|\asymp\delta_n \quad(j\in J_i), \]
and no member of $J_i$ satisfies \eqref{eq:good-radii}, again by the argument giving \eqref{eq:rd-earlier-ratio}. Passing to a subsequence we may therefore choose $\eta_3<1$ with $r_{n,j}\le r_{n,j}^{(\eta_3)}$ for every $j\in J_i$. By \eqref{eq:rd-platform} and radial comparison, all the assumptions of Lemma~\ref{lem:rd-finite-configuration} are satisfied. As the origin is visible, that lemma gives $i=0$, a contradiction.
\end{proof}

\begin{lemma}\label{lem:rd-typeII}
If $0\in J$, then the estimate holds at the conical point as well as at all regular centers, namely
\be\label{eq:rd-typeII-conclusion} \liminf_n\frac{2t_{n,j}(r_{n,j})} {p_n\ga_{n,j}^{p_n}}\ge1 \qquad(0\le j\le N). \ee
\end{lemma}

\begin{proof}
We may assume $r_{n,1}\le\cdots\le r_{n,N}$. After passing to a subsequence, choose $0\le N''\le N$ such that
\[ r_{n,j}=o(r_{n,0})\ (1\le j\le N''),\qquad r_{n,0}=O(r_{n,j})\ (j>N''). \]
For $1\le j\le N''$ we have $r_{n,j}=o(|x_{n,j}|)$ since $3r_{n,0}\le |x_{n,j}|$. Lemma~\ref{lem:rd-away} proves \eqref{eq:rd-typeII-conclusion} for these indices by induction.

We next prove \eqref{eq:rd-typeII-conclusion} for $j=0$. Arguing by contradiction, let $\delta_n=r_{n,0}$ and $\Ga_n=\ga_{n,0}$. By \eqref{eq:rd-smallness} we have $\delta_n\to0$. Hence $J_0$ contains a regular center, and for every regular $j\in J_0$,
\be\label{eq:rd-central-geometry} |x_{n,j}|\asymp\delta_n,\qquad r_{n,j}=O(\delta_n),\qquad L_{n,j}(\delta_n)=L_{n,0}(\delta_n)+O(1). \ee
We claim that $\ga_{n,j}=O(\Ga_n)$ for $j\in J_0$. If $\ga_{n,j}\gg\Ga_n$ and $j>N''$, then $r_{n,j}\asymp\delta_n$ and \eqref{eq:rd-central-geometry} gives $t_{n,j}(r_{n,j})=(1+o(1))\ga_{n,j}^{p_n}$. Thus \eqref{eq:good-radii} holds at $j$, as it does for $1\le j\le N''$.

For any fixed $\eta_2\in(0,1)$ we have $\log(\delta_n/r_{n,j}^{(\eta_2)})=O(\ga_{n,j}^{p_n})$. Subtracting \eqref{eq:rd-mean} at $0$ from \eqref{eq:rd-green-inequality}, we obtain the same contradiction as in Lemma~\ref{lem:rd-away}, by \eqref{eq:rd-central-geometry}. This proves the claim. In particular \eqref{eq:rd-earlier-ratio} excludes all $1\le j\le N''$ from $J_0$. As in the preceding lemma, \eqref{eq:rd-platform} and the claim allow us to apply Lemma~\ref{lem:rd-finite-configuration}. This contradicts the existence of a regular center in $J_0$.

Finally, suppose $i>N''$ is the first remaining index for which the conclusion fails. Let $\delta_n=r_{n,i}$ and $\Ga_n=\ga_{n,i}$. If $0\in J_i$, then $|x_{n,i}|\asymp\delta_n$ and $r_{n,0}=O(\delta_n)$. Applying \eqref{eq:rd-platform} on the singular level circles and letting the level tend to one gives
\be\label{eq:rd-last-ratio} \Ga_n/\ga_{n,0}\to0. \ee
For each fixed singular cutoff, its scale identity gives
\[ 2s_0\log\frac{\delta_n}{r_{n,0}^{(\eta_2)}} =\left(1-\frac{\eta_2p_n}{2}\right)\ga_{n,0}^{p_n} +2(p_n-1)\log\ga_{n,0}-L_{n,0}(\delta_n)+O(1) =O(\ga_{n,0}^{p_n}). \]
But $L_{n,0}(\delta_n)=L_{n,i}(\delta_n)+O(1)=O(\Ga_n^{p_n})$. We may therefore use \eqref{eq:rd-green-inequality} with $j=0$. The factor $s_0$ in the singular mass cancels the corresponding factor in the radial logarithm. Subtracting \eqref{eq:rd-mean} as before contradicts \eqref{eq:rd-last-ratio}. Hence $0\notin J_i$, so $r_{n,i}=o(|x_{n,i}|)$ and Lemma~\ref{lem:rd-away} completes the proof.
\end{proof}

We summarize the conclusions of the preceding two lemmas.

\begin{lemma}\label{lem:radius-extension}
For every $i\in J$ we have
\be\label{eq:good-radii} \liminf_n\frac{2t_{n,i}(r_{n,i})} {p_n\ga_{n,i}^{p_n}}\ge1. \ee
Consequently $r_{n,i}^{(\eta)}=o(r_{n,i})$ for every fixed $\eta\in(0,1)$.
\end{lemma}
\begin{proof}
The estimate follows from Lemmas~\ref{lem:rd-typeI} and~\ref{lem:rd-typeII}. Given $\eta<1$, apply it first with a level $\eta'\in(\eta,1)$ and use $r_{n,i}^{(\eta)}/r_{n,i}^{(\eta')}\to0$.
\end{proof}

\begin{lemma}\label{lem:core-integrals}
Let $0<\eta_0<\eta_1<1$ be fixed and put
\be\label{eq:physical-core-disks} D_{n,i}=B_{r_{n,i}^{(\eta_0)}}(x_{n,i}),\qquad \mathcal C_n=\bigcup_i D_{n,i}, \ee
with $i$ ranging over $J$. Then
\be\label{eq:core-masses} \int_{D_{n,i}}\SR_n =\frac{8\pi s_i}{p_n\ga_{n,i}^{p_n-1}} \bigl(1+O(\ga_{n,i}^{-p_n})\bigr),\qquad \int_{D_{n,i}}\PR_n =\frac{8\pi s_i}{p_n^2\ga_{n,i}^{2(p_n-1)}}(1+o(1)), \ee
with $s_i=1$ for $i\ge1$ and $s_0=1+\al$.
\end{lemma}
\begin{proof}
By Lemma~\ref{lem:radius-extension} we can compare the solution up to $r_{n,i}^{(\eta_1)}$. Applying \cite[(7.6)]{ChenLiPartI} on $D_{n,i}$ and changing variables by the corresponding scale $\mu_{n,i}$, we use
\[ \int_{\R^2}\frac{\rd y}{(1+|y|^2)^2}=\pi,\qquad \int_{\R^2}\frac{|y|^{2\al}\,\rd y} {(1+|y|^{2s_0})^2}=\frac{\pi}{s_0}. \]
In the logarithmic radial variable the integrated error is bounded by $C\ga_{n,i}^{-p_n}\int_0^\iy e^{-(1-\widetilde\eta)t}\,\rd t$ for some $\widetilde\eta\in(\eta_1,1)$. The comparison error on the smaller disk is exponentially small since $\eta_0<\eta_1$. The variation of the regular coefficients and the constant term in $\PR_n$ give errors of smaller order. Substitution of \eqref{eq:recalled-scales} proves \eqref{eq:core-masses}.
\end{proof}

\subsection{Decay of the multipliers}

Our next aim is to prove that $\la_n\to0$. We begin with a lower bound obtained by keeping a single disk in the Green representation.

\begin{lemma}\label{lem:multiplier-green}
Let $d_{n,i}=|x_{n,i}|$ for $i\ge1$. There exist $c,C>0$ independent of $n$ and $i$ such that, for every $i\ge1$,
\be\label{eq:multiplier-green-ordinary} cM_n\ga_{n,i}^{p_n-1} +\left(1-\frac{p_n}{2}\right)\ga_{n,i}^{p_n} +2(p_n-1)\log\ga_{n,i} \le\La_n+2\al\log(1/d_{n,i})+C . \ee
If $0\in J$, then
\be\label{eq:multiplier-green-singular} cM_n\ga_{n,0}^{p_n-1} +\left(1-\frac{p_n}{2}\right)\ga_{n,0}^{p_n} +2(p_n-1)\log\ga_{n,0} \le\La_n+C . \ee
\end{lemma}

\begin{proof}
Fix $0<\eta'<\eta<1$ and let $p=p_n$, $\ga=\ga_{n,i}$, $r=r_{n,i}^{(\eta)}$. By Lemma~\ref{lem:radius-extension},
\be\label{eq:multiplier-fixed-mean} \bar u_{n,i}(r)=(1-\eta)\ga+O(\ga^{1-p}), \ee
while the disk of level $\eta'$ has source mass $8\pi s_i(p\ga^{p-1})^{-1}(1+O(\ga^{-p}))$ by Lemma~\ref{lem:core-integrals}. Subtract a small positive constant from the Green kernel and keep only the contribution of this disk in the remaining positive integral. Since the average of $\log(1/|x-y|)$ on $\pa B_r(x_{n,i})$ equals $\log(1/r)$ for $y$ in the disk, by \cite[(6.11)]{ChenLiPartI} we get
\be\label{eq:multiplier-own-core} \bar u_{n,i}(r)\ge cM_n+ \frac{4s_i}{p\ga^{p-1}}\log(1/r)-C\ga^{1-p}. \ee
For a regular index, the scale identity is
\be\label{eq:multiplier-ordinary-log} 2\log(1/r)=\left(1-\frac{\eta p}{2}\right)\ga^p-\La_n +2(p-1)\log\ga+2\al\log d_{n,i}+O(1). \ee
Since $r\le d_{n,i}/3$, this also gives
\[ 2s_0\log(1/d_{n,i}) \le (1-\eta p/2)\ga^p-\La_n+2(p-1)\log\ga+C \le C\ga^p. \]
Thus $\log(1/r)=O(\ga^p)$ since $\La_n\ge-C$ by \cite[(6.7)]{ChenLiPartI}. This justifies the error term in \eqref{eq:multiplier-own-core}. Multiplying that inequality by $p\ga^{p-1}/2$ and using \eqref{eq:multiplier-fixed-mean} and \eqref{eq:multiplier-ordinary-log}, we obtain \eqref{eq:multiplier-green-ordinary} after cancellation of the terms involving $\eta$. At $i=0$ the same computation uses $2s_0\log(1/r)$ in the scale identity and the same weight $s_0$ in the Green estimate. This gives \eqref{eq:multiplier-green-singular}.
\end{proof}

\begin{lemma}\label{lem:multiplier-decay}
If $0$ is a blow-up point of order $\al\in(0,+\iy)\setminus\N$, then
\be\label{eq:multiplier-decay} \la_n\to0 . \ee
\end{lemma}
\begin{proof}
\smallskip\noindent\emph{Step 1.} We may assume $p_n\to p_0\in[1,2]$. If $0\in J$, \eqref{eq:multiplier-green-singular} implies $\La_n\to+\iy$. Indeed, for $p_0<2$ the power term diverges, and for $p_0=2$ the logarithmic term diverges.

It remains to consider the configuration with only regular bubbles. The scale identity and Lemma~\ref{lem:radius-extension}, with $r_{n,i}\le d_{n,i}/3$, imply
\be\label{eq:multiplier-distance-bound} 2s_0\log(1/d_{n,i}) \le \left(1-\frac{p_n}{2}+o(1)\right)\ga_{n,i}^{p_n} -\La_n +2(p_n-1)\log\ga_{n,i}+C . \ee
Eliminate $\log(1/d_{n,i})$ between \eqref{eq:multiplier-green-ordinary} and \eqref{eq:multiplier-distance-bound}. This gives
\be\label{eq:multiplier-subcritical-lower}
\begin{aligned}
 cM_n\ga_{n,i}^{p_n-1} +\left(1-\frac{p_n}{2}-o(1)\right)\ga_{n,i}^{p_n} +2(p_n-1)\log\ga_{n,i} \le\La_n+C .
\end{aligned}
\ee
In particular $\La_n\to+\iy$ for $p_0<2$, including $p_0=1$.

Suppose now that $p_n\to2$ and, along a subsequence,
\be\label{eq:multiplier-contradiction} \la_n\ge\la_*>0 . \ee
All constants in the remaining proof may depend on $\la_*$. We take $3/2\le p_n\le2$. By \eqref{eq:multiplier-green-ordinary},
\be\label{eq:multiplier-height-distance} M_n\ga_{n,i}^{p_n-1}\le C\log(1/d_{n,i}),\qquad \la_n\ga_{n,i}^{2(p_n-1)}d_{n,i}^{2\al}\le C . \ee

\smallskip\noindent\emph{Step 2.} We estimate the source and its logarithmic moment up to each separation circle. Write $p=p_n$, $\ga=\ga_{n,i}$, $\mu=\mu_{n,i}$, $d=d_{n,i}$, $r_i=r_{n,i}$ and $\ell=\log(1/r_i)$. By the scale identity and Lemma~\ref{lem:radius-extension},
\be\label{eq:multiplier-small-separation-log} \ell=o(\ga^p),\qquad M_n\ga^{p-1}\le C\ell. \ee
Indeed $2\ell\le(1-p/2+o(1))\ga^p+O(\log\ga)$ after discarding the nonpositive spatial logarithm. The second bound follows from \eqref{eq:multiplier-height-distance} and $d\ge3r_i$.

Take fixed $\eta_0<\eta_1<1$ close to one and $r_0=r_{n,i}^{(\eta_0)}$, so $r_0/r_i\le e^{-c\ga^p}$. The inner comparison gives
\be\label{eq:multiplier-inner-data} \bar u_{n,i}(r_0)=\ga-\frac2{p\ga^{p-1}}\log(r_0^2/\mu^2) +O(\ga^{1-p}),\qquad r_0\bar u'_{n,i}(r_0)=-\frac4{p\ga^{p-1}}+O(\ga^{1-2p}). \ee
The nonnegative source and the exact mean equation imply
\[ \bar u_{n,i}(r)\le\bar u_{n,i}(r_0) +r_0\bar u'_{n,i}(r_0)\log(r/r_0)+CM_nr^{3/2}. \]
The linear error follows from \cite[(6.9)]{ChenLiPartI} with exponent four, both before and after integration against $\rd r/r$. The error in the flux across the inner circle is integrated over $O(\ga^p)$, while $M_n\ga^{p-1}r_i^{3/2}\le C\ell e^{-3\ell/2}=o(1)$. Thus, for $t=\log(r^2/\mu^2)$,
\be\label{eq:multiplier-tail-upper} 0<\bar u_{n,i}(r)\le b(t):=\ga-\frac{2t}{p\ga^{p-1}} +C\ga^{1-p},\qquad r_0\le r\le r_i. \ee
The rough gradient estimate gives
\be\label{eq:multiplier-tail-angular} \sup_{\pa B_r(x_{n,i})}u_n^p\le b(t)^p+C. \ee

Let $t_0=\log(r_0^2/\mu^2)$ and $T=\log(r_i^2/\mu^2)$. For
\[ E_n(t)=t-\ga^p+b(t)^p \]
we have, after increasing $n$,
\be\label{eq:multiplier-exponent-derivative} E_n'(t)=1-2\left(\frac{b(t)}{\ga}\right)^{p-1}\ge c>0. \ee
Indeed $b(t)/\ga\le1-\eta_0+o(1)$ and $p\ge3/2$. At $t=T$, the scale identity and \eqref{eq:multiplier-height-distance} give
\be\label{eq:multiplier-tail-endpoint}
 \begin{gathered}
 T-\ga^p =\log(\la_n\ga^{2(p-1)}d^{2\al}r_i^2)+O(1) \le-2\ell+C,\\
 0<b(T)\le C\ell/\ga^{p-1},\qquad b(T)^p=o(\ell),\qquad E_n(T)\le-2\ell+o(\ell).
 \end{gathered}
\ee
The upper bound for $b(T)$ follows by direct substitution in \eqref{eq:multiplier-tail-upper}, using \eqref{eq:multiplier-contradiction} and $\log(1/d)\le\ell+C$. The estimate $b(T)^p=o(\ell)$ is
\[ \frac{b(T)^p}{\ell} \le C\left(\frac{\ell}{\ga^p}\right)^{p-1}\to0. \]
From \eqref{eq:multiplier-exponent-derivative},
\be\label{eq:multiplier-tail-two-integrals} \int_{t_0}^T e^{E_n(t)}\,\rd t+ \int_{t_0}^T(T-t)e^{E_n(t)}\,\rd t \le Ce^{E_n(T)}. \ee
The second integral will control the error when we integrate the circular mean equation once more.

Polar integration, the scale identity, and \eqref{eq:multiplier-tail-angular} now yield
\be\label{eq:multiplier-complete-tail}
\begin{aligned}
 &\ga^{p-1}\int_{B_{r_i}(x_{n,i})\setminus B_{r_0}(x_{n,i})}\SR_n +\ga^{2(p-1)} \int_{B_{r_i}(x_{n,i})\setminus B_{r_0}(x_{n,i})}\PR_n\\
 &\quad+\ga^{p-1} \int_{B_{r_i}(x_{n,i})\setminus B_{r_0}(x_{n,i})} \log\frac{r_i}{|x-x_{n,i}|}\SR_n(x)\,\rd x \le Ce^{-2\ell+o(\ell)}.
\end{aligned}
\ee
Integrating the exact mean equation a second time, and using the last integral in \eqref{eq:multiplier-complete-tail}, proves
\be\label{eq:multiplier-complete-mean} \bar u_{n,i}(r_{n,i}) =\ga_{n,i} -\frac2{p_n\ga_{n,i}^{p_n-1}} \log(r_{n,i}^2/\mu_{n,i}^2) +O(\ga_{n,i}^{1-p_n}). \ee
We also have
\be\label{eq:multiplier-complete-masses}
 \begin{gathered}
 \int_{B_{r_{n,i}}(x_{n,i})}\SR_n =\frac{8\pi}{p_n\ga_{n,i}^{p_n-1}}(1+o(1)),\\
 \int_{B_{r_{n,i}}(x_{n,i})}\PR_n =\frac{8\pi}{p_n^2\ga_{n,i}^{2(p_n-1)}}(1+o(1)).
 \end{gathered}
\ee
The same statements hold after decreasing $r_{n,i}$ by any fixed factor. Only the inner fixed-level source formula needs the relative $O(\ga_{n,i}^{-p_n})$ precision.

\smallskip\noindent\emph{Step 3.} We now choose a group of points without any preliminary restriction on their heights. Let $s_n$ be the smallest distance between two points of $\{0,x_{n,1},\ldots,x_{n,N}\}$. For this geometric construction put $y_{n,0}=0$ and $y_{n,j}=x_{n,j}$ for $1\le j\le N$. After passing to a subsequence we may fix a pair realizing $s_n$ and assume the existence, for every pair of distinct indices $j,a\in\{0,\ldots,N\}$, of the limit of
\[ \frac{\log(|y_{n,j}-y_{n,a}|/s_n)} {\log\log(1/s_n)}\in[0,\iy]. \]
By the triangle inequality, two points are in the same equivalence class if they coincide or if this limit is finite. Let $R_n$ be the diameter of the class containing the closest pair and put $L_n=\log(1/R_n)$. For some fixed $C>0$ we have
\be\label{eq:multiplier-group-geometry}
 \begin{gathered}
  s_n\le R_n\le s_n(\log(1/s_n))^C,\qquad L_n=\log(1/s_n)+O(\log\log(1/s_n)),\\
  |y_{n,j}-y_{n,k}|\ge R_nL_n^{-C}\quad(j\ne k\text{ in the class}),\\
  \frac{D_n}{R_nL_n^B}\to\iy \quad\hbox{for every fixed }B>0.
 \end{gathered}
\ee
Here $D_n$ is the distance to all other local geometric points, or a fixed chart radius if none remains. There are no other global blow-up points within the chart.

Let $I$ be the regular indices in the group and $m=|I|$. If $0$ belongs to the group then $m\ge1$. Otherwise $m\ge2$. For $i\in I$,
\be\label{eq:multiplier-group-radii} R_nL_n^{-C}\le r_{n,i}\le CR_n,\qquad \log(1/r_{n,i})=L_n+O(\log L_n),\qquad L_n=o(\ga_{n,i}^{p_n}). \ee
Set
\[ \Ga_n=\max_{i\in I}\ga_{n,i},\qquad k_n=\min_{i\in I}\ga_{n,i},\qquad A_{n,i}=\bar u_{n,i}(r_{n,i}). \]
Substituting the scale identity into \eqref{eq:multiplier-complete-mean} gives
\be\label{eq:multiplier-complete-matching} \frac{p_n}{2}A_{n,i}\ga_{n,i}^{p_n-1} +\left(1-\frac{p_n}{2}\right)\ga_{n,i}^{p_n} +2(p_n-1)\log\ga_{n,i} =\log\frac1{\la_nr_{n,i}^2d_{n,i}^{2\al}}+O(1). \ee
The right-hand sides are bounded by $CL_n$ and differ by at most $C\log L_n$. If $0$ is outside the group, all $d_{n,i}$ are asymptotically equal on this scale.

Write $A_{n,\Ga}$ and $A_{n,k}$ for the means $A_{n,i}$ at members attaining $\Ga_n$ and $k_n$, respectively. Retain the largest bubble's core in the positive Green representation on its complete separation circle. Equations \eqref{eq:multiplier-complete-matching} and \eqref{eq:multiplier-height-distance} imply
\be\label{eq:multiplier-group-height-bounds} M_n\Ga_n^{p_n-1}\le CL_n,\qquad cL_n\le A_{n,\Ga}\Ga_n^{p_n-1}\le CL_n,\qquad A_{n,\Ga}^{p_n}=o(L_n). \ee
The last assertion follows from $L_n=o(\Ga_n^{p_n})$.

\smallskip\noindent\emph{Step 4.} We show that the heights in $I$ are asymptotically equal. Let $\xi_n=0$ if the group contains the origin, and otherwise take $\xi_n$ to be one of its centers. Set
\[ S_n^*=R_nL_n^6,\qquad T_n=R_nL_n . \]
In the buffer $B_{2S_n^*}(\xi_n)$ remove the regular disks of radii $r_{n,i}/2$. If $0$ belongs to the group, remove also a disk of radius $\rho_n$ about $0$, with
\[ \rho_n\asymp\min_{i\in I}|x_{n,i}|,\qquad B_{3\rho_n}(0)\cap\{x_{n,1},\ldots,x_{n,N}\}=\varnothing. \]
Within the remaining region a path from the highest bubble's comparison circle to any point can be chosen with
\be\label{eq:multiplier-neck-path} \int\frac{\rd s} {\dist(x,\{0,x_{n,1},\ldots,x_{n,N}\})}\le C\log L_n . \ee
To construct it, use radial segments between circles and detour around the finitely many removed disks. Each radius ratio is bounded by a fixed power of $L_n$ by \eqref{eq:multiplier-group-geometry}--\eqref{eq:multiplier-group-radii}. The rough bound on $\nabla(u_n^{p_n})$ and \eqref{eq:multiplier-group-height-bounds} give
\be\label{eq:multiplier-neck-low} u_n^{p_n}=o(L_n) \ee
uniformly in this region.

If the group contains $0$, let $V_n=\max_{\overline B_{\rho_n}}u_n$. When $V_n$ is unbounded we pass to a subsequence and apply Lemma~\ref{lem:rd-hole}. For bounded $V_n$ the same inequalities hold after increasing $C$. Thus
\be\label{eq:multiplier-hole-filled} V_n\le\max_{\pa B_{\rho_n}}u_n+CV_n^{1-p_n},\qquad V_n^{p_n}\le\max_{\pa B_{\rho_n}}u_n^{p_n}+C=o(L_n). \ee
Consequently \eqref{eq:multiplier-neck-low} holds in the whole of $B_{2S_n^*}(\xi_n)$ outside the regular disks.

By \eqref{eq:multiplier-height-distance} and the group geometry,
\be\label{eq:multiplier-buffer-coefficient} \Ga_n^{2(p_n-1)}|x|^{2\al}\le L_n^C \qquad\hbox{on }B_{2S_n^*}(\xi_n). \ee
If the group contains $0$, compare $|x|$ to $d_{n,\Ga}$. Their ratio is at most a fixed power of $L_n$. Otherwise the ratio tends uniformly to $1$. From \eqref{eq:multiplier-neck-low}--\eqref{eq:multiplier-buffer-coefficient},
\be\label{eq:multiplier-buffer-density} \Ga_n^{p_n-1}\SR_n+\Ga_n^{2(p_n-1)}\PR_n \le L_n^C e^{o(L_n)} \ee
on the noncore buffer. Its area is $O(e^{-2L_n}L_n^{12})$. Its normalized source and primitive integrals, and the same integrals with a factor $L_n$, tend to zero.

Compare the circles for $A_{n,\Ga}$ and $A_{n,k}$ by the identity for the circular average of the logarithmic kernel used in \eqref{eq:rd-inner-mean-difference}. Inside the buffer their kernels differ by $C\log L_n$ and the group source mass is $O(k_n^{1-p_n})$. The estimate \eqref{eq:multiplier-buffer-density} controls the noncore source. Outside, the difference is $O(R_n/S_n^*)$, so the normalized exterior error is at most $CM_nk_n^{p_n-1}L_n^{-6}=O(L_n^{-5})$. The error from the regular part of the Green function is smaller. Consequently
\be\label{eq:multiplier-mean-difference} |A_{n,\Ga}-A_{n,k}|k_n^{p_n-1}\le C\log L_n. \ee

Subtract the two equations \eqref{eq:multiplier-complete-matching}. Using \eqref{eq:multiplier-mean-difference} gives
\be\label{eq:multiplier-synchronization-inequality}
\begin{aligned}
 &\frac{p_n}{2}A_{n,\Ga} (\Ga_n^{p_n-1}-k_n^{p_n-1})\\
 &\quad+\left(1-\frac{p_n}{2}\right) (\Ga_n^{p_n}-k_n^{p_n}) +2(p_n-1)\log(\Ga_n/k_n)\le C\log L_n .
\end{aligned}
\ee
Every term on the left is nonnegative. By \eqref{eq:multiplier-group-height-bounds},
\[ L_n\left[1-(k_n/\Ga_n)^{p_n-1}\right]\le C\log L_n. \]
Since $p_n\to2$,
\be\label{eq:multiplier-synchronization} \ga_{n,i}/\Ga_n\to1\qquad(i\in I). \ee

\smallskip\noindent\emph{Step 5.} It remains to apply the Pohozaev identity. Set $c_n=(p_n/2)\Ga_n^{p_n-1}$, $v_n=c_nu_n$, $a_n(x)=|x|^{2\al}h_n(x)$ and $b_n(x)=|x|^{2\al}f_n(x)$. On $\Omega_n=B_{T_n}(\xi_n)$ we have
\be\label{eq:multiplier-group-integrals} c_n\int_{\Omega_n}\SR_n\to4\pi m,\qquad c_n^2\int_{\Omega_n}\PR_n\to2\pi m. \ee
This follows from \eqref{eq:multiplier-complete-masses}, \eqref{eq:multiplier-buffer-density}, and \eqref{eq:multiplier-synchronization}.

The group disks lie in $B_{CR_n}(\xi_n)$, so their normalized Green field on $\pa\Omega_n$ is $-2m\nu/T_n+o(T_n^{-1})$. For the noncore source use \eqref{eq:multiplier-buffer-density} and $\int_{B_{2S_n^*}}|x-y|^{-1}\,\rd y\le CS_n^*$. After multiplication by $T_n$, its error is $O(T_nS_n^*L_n^Ce^{o(L_n)})=o(1)$. The exterior and regular derivative errors are respectively $Cc_nM_nT_n/S_n^*=O(L_n^{-4})$ and $Cc_nM_nT_n=o(1)$. Hence
\be\label{eq:multiplier-boundary-gradient} \nabla v_n=-2m\frac{x-\xi_n}{T_n^2}+o(T_n^{-1}) \quad\hbox{uniformly on }\pa\Omega_n. \ee

The linear volume term is negligible because
\[ \int_{\Omega_n}a_nv_n^2 \le C(c_nM_n)^2|\Omega_n|^{1/2} \le CL_n^2T_n\to0. \]
Also $|2a_n+(x-\xi_n)\cdot\nabla a_n|\le Ca_n$. If $\xi_n=0$, this follows from the power weight. Otherwise $T_n=o(|\xi_n|)$. The boundary bounds \eqref{eq:multiplier-neck-low} and \eqref{eq:multiplier-buffer-coefficient} give
\be\label{eq:multiplier-boundary-remainders} T_n\int_{\pa\Omega_n}a_nv_n^2\to0,\qquad T_nc_n^2\int_{\pa\Omega_n}\PR_n\to0. \ee
Indeed each is bounded by $T_n^2L_n^Ce^{o(L_n)}$.

Apply \eqref{eq:rd-dilation} on $\Omega_n$, multiply by $c_n^2$, and reverse the sign. With $a_n=|x|^{2\al}h_n$ and $b_n=|x|^{2\al}f_n$, this is
\be\label{eq:multiplier-pohozaev}
\begin{aligned}
 &\int_{\pa\Omega_n} \left[((x-\xi_n)\cdot\nabla v_n)\pa_\nu v_n -\frac{T_n}{2}|\nabla v_n|^2\right]\\
 &=c_n^2\int_{\Omega_n} (2+(x-\xi_n)\cdot\nabla\log b_n)\PR_n -T_nc_n^2\int_{\pa\Omega_n}\PR_n\\
 &\quad-\frac12\int_{\Omega_n} (2a_n+(x-\xi_n)\cdot\nabla a_n)v_n^2 +\frac{T_n}{2}\int_{\pa\Omega_n}a_nv_n^2.
\end{aligned}
\ee

By \eqref{eq:multiplier-boundary-gradient}, the left side of \eqref{eq:multiplier-pohozaev} tends to $4\pi m^2$. Equations \eqref{eq:multiplier-group-integrals} and \eqref{eq:multiplier-boundary-remainders} show that the right side tends to $4\pi s_0 m$ if the group contains $0$ and to $4\pi m$ otherwise. In the first case we obtain
\[ m=s_0, \]
which is impossible since $m\in\N$ and $\al\notin\N$. In the second case we would have $m=1$, contrary to $m\ge2$. This completes the proof of \eqref{eq:multiplier-decay}.
\end{proof}

\subsection{Estimates between the selected centers}

We now estimate $u_n$ outside the disks $D_{n,i}$. As in \cite[Sections~3.3 and~4.3]{ChenLiPartII}, we first estimate the circular means and then control their oscillation. Write $d_{n,i}=|x_{n,i}|$ for $i\ge1$ and $d_{n,0}=0$ if $0\in J$. By Lemma~\ref{lem:multiplier-decay},
\be\label{eq:neck-lambda-log} \La_n\to+\iy. \ee
The following estimate holds for all $1\le p_n\le2$.

\begin{lemma}\label{lem:neck-mean}
Let $\eta\in(0,1)$ be fixed. There is $C>0$ such that for $i\ge1$ and $r_{n,i}^{(\eta)}\le r\le\kappa$ we have
\be\label{eq:neck-mean-estimate}
\begin{aligned}
 \frac{p_n}{2}\bar u_{n,i}(r)\ga_{n,i}^{p_n-1} &+\left(1-\frac{p_n}{2}\right)\ga_{n,i}^{p_n} +2(p_n-1)\log\ga_{n,i}\\
 &\le \La_n+2\log(1/r)+2\al\log(1/d_{n,i})+C\\
 &\qquad{}+CM_n\ga_{n,i}^{p_n-1}r^{3/2}.
\end{aligned}
\ee
If $0\in J$, the same estimate holds for $i=0$ with $2\log(1/r)+2\al\log(1/d_{n,i})$ replaced by $2s_0\log(1/r)$. Moreover, at the selected indices we have
\be\label{eq:neck-positive-green}
\begin{aligned}
 cM_n\ga_{n,i}^{p_n-1} &+\left(1-\frac{p_n}{2}\right)\ga_{n,i}^{p_n} +2(p_n-1)\log\ga_{n,i}\\
 &\le\La_n+2\al\log(1/d_{n,i})+C \qquad(i\ge1),\\
 cM_n\ga_{n,0}^{p_n-1} &+\left(1-\frac{p_n}{2}\right)\ga_{n,0}^{p_n} +2(p_n-1)\log\ga_{n,0} \le\La_n+C \qquad(0\in J).
\end{aligned}
\ee
In particular,
\be\label{eq:neck-coefficient} \la_n\ga_{n,i}^{2(p_n-1)}d_{n,i}^{2\al}\le C\quad(i\ge1),\qquad \la_n\ga_{n,0}^{2(p_n-1)}\le C\quad(0\in J). \ee
\end{lemma}

\begin{proof}
Fix $i\in J$ and put $r_0=r_{n,i}^{(\eta)}$. Comparing up to a larger fixed level and applying Lemma~\ref{lem:core-integrals}, we find
\be\label{eq:neck-inner-flux} \bar u_{n,i}(r_{n,i}^{(\eta)})=(1-\eta)\ga_{n,i} +O(\ga_{n,i}^{1-p_n}),\qquad -r_{n,i}^{(\eta)}\bar u'_{n,i}(r_{n,i}^{(\eta)}) =\frac{4s_i}{p_n\ga_{n,i}^{p_n-1}} (1+O(\ga_{n,i}^{-p_n})). \ee
Indeed the contribution of the linear term to the flux at $r_0$ is negligible by \eqref{eq:rd-smallness}. More generally, by H\"older's inequality and \cite[(6.9)]{ChenLiPartI} with exponent four,
\be\label{eq:neck-linear-potential} \int_{B_r(x_{n,i})}|x|^{2\al}h_nu_n\le CM_nr^{3/2},\qquad \int_0^r\frac1t\int_{B_t(x_{n,i})}|x|^{2\al}h_nu_n\,\rd t \le CM_nr^{3/2}. \ee
For $t\ge r_0$, integrating the equation gives
\[ -2\pi t\bar u'_{n,i}(t) =\int_{B_t(x_{n,i})}\SR_n-\int_{B_t(x_{n,i})}|x|^{2\al}h_nu_n \ge\int_{D_{n,i}}\SR_n-\int_{B_t(x_{n,i})}|x|^{2\al}h_nu_n, \]
where we take $\eta_0=\eta$ in \eqref{eq:physical-core-disks}. Integrating with respect to $\rd t/t$ between $r_0$ and $r$ yields
\[ \bar u_{n,i}(r) \le(1-\eta)\ga_{n,i} -\frac{4s_i}{p_n\ga_{n,i}^{p_n-1}}\log(r/r_0) +O(\ga_{n,i}^{1-p_n})+CM_nr^{3/2}. \]
As $\log(r/r_0)=O(\ga_{n,i}^{p_n})$, the error in \eqref{eq:neck-inner-flux} gives at most $O(\ga_{n,i}^{1-p_n})$ upon integration. Substituting the scale identity at $r_0$ now gives \eqref{eq:neck-mean-estimate}. Finally \eqref{eq:neck-positive-green} follows from Lemma~\ref{lem:multiplier-green}, and retaining only the logarithmic term gives \eqref{eq:neck-coefficient}.
\end{proof}

\subsection{Quantization in the critical regime}
We assume first that $p_n\to2$. We shall need a lower bound on the distance between distinct centers in terms of $\la_n$.

\begin{lemma}\label{lem:neck-geometric-separation}
Suppose $N\ge1$ and denote by $s_n$ the least distance between distinct points of $\{0,x_{n,1},\ldots,x_{n,N}\}$. Then there exists $C>0$ such that
\be\label{eq:neck-geometric-rate} \log(1/s_n)\le C\La_n,\qquad \log(1/d_{n,i})\le C\La_n\quad(i\ge1). \ee
\end{lemma}

\begin{proof}
Suppose by contradiction that $\La_n=o(\log(1/s_n))$ along a subsequence. As in Step~3 of the proof of Lemma~\ref{lem:multiplier-decay}, take the class containing a pair at distance $s_n$. As in that construction, put $y_{n,0}=0$ and $y_{n,j}=x_{n,j}$ for $1\le j\le N$. Let $I$ index the points $y_{n,j}$ in the class. The selected bubbles in this class are indexed by $I\cap J$. Write $R_n$ for the diameter of the class and $D_n^{\rm ext}$ for its distance to the remaining points. By \eqref{eq:multiplier-group-geometry}, for $L_n=\log(1/R_n)$ we have
\be\label{eq:neck-contrary-group}
\begin{gathered}
 \La_n=o(L_n),\qquad R_n=e^{-L_n},\qquad \min_{\substack{i,j\in I\\i\ne j}}|y_{n,i}-y_{n,j}| \ge R_nL_n^{-C},\\
 D_n^{\rm ext}/(R_nL_n^B)\to\iy \quad\hbox{for every fixed }B>0.
\end{gathered}
\ee
In particular $\log(1/r_{n,i})=L_n+O(\log L_n)$ for each selected member of the group. If $0\in I$, then $\log(1/d_{n,i})=L_n+O(\log L_n)$ for $i\ge1$ in $I$. Otherwise the distances $d_{n,i}$ are asymptotically equal. By \eqref{eq:good-radii} and \eqref{eq:neck-positive-green}, at each selected index of the group,
\be\label{eq:neck-group-bounds} L_n=o(\ga_{n,i}^{p_n}),\qquad M_n\ga_{n,i}^{p_n-1}\le CL_n. \ee
For the first bound, discard the nonpositive spatial logarithms in the scale identity and use $p_n\to2$.

We follow Step~2 of the proof of Lemma~\ref{lem:multiplier-decay}, indicating why the argument still holds when $\la_n\to0$. Let $\ga=\ga_{n,i}$ and $b(t)=\ga-2t/(p_n\ga^{p_n-1})+C\ga^{1-p_n}$. By \eqref{eq:neck-linear-potential} and \eqref{eq:neck-group-bounds}, the same flux argument gives $u_n^{p_n}\le b(t)^{p_n}+C$ on the annulus between the level $\eta_0$ and $r_{n,i}$. For $\eta_0$ close to one the function $E(t)=t-\ga^{p_n}+b(t)^{p_n}$ satisfies $E'\ge c>0$. At the outer endpoint $T$ corresponding to a regular index,
\be\label{eq:neck-tail-endpoint} T-\ga^{p_n}\le-2L_n+O(\log L_n),\qquad b(T)\le CL_n/\ga^{p_n-1},\qquad b(T)^{p_n}=o(L_n). \ee
The first bound uses \eqref{eq:neck-coefficient}. The second uses $\La_n=o(L_n)$. Thus both the source tail and its logarithmic moment are $O(e^{-2L_n+o(L_n)})$ after normalization, by \eqref{eq:multiplier-tail-two-integrals}. For a singular bubble, use $t=\log(r^{2s_0}/\mu_{n,0}^{2s_0})$ and replace $2L_n$ by $2s_0 L_n$. Consequently the complete means $A_{n,i}=\bar u_{n,i}(r_{n,i})$ satisfy
\be\label{eq:neck-complete-matching}
\begin{aligned}
 \frac{p_n}{2}A_{n,i}\ga_{n,i}^{p_n-1} &+\left(1-\frac{p_n}{2}\right)\ga_{n,i}^{p_n} +2(p_n-1)\log\ga_{n,i}\\
 &=\La_n+2\log(1/r_{n,i}) +2\al\log(1/d_{n,i})+O(1)\quad(i\ge1),\\
 \frac{p_n}{2}A_{n,0}\ga_{n,0}^{p_n-1} &+\left(1-\frac{p_n}{2}\right)\ga_{n,0}^{p_n} +2(p_n-1)\log\ga_{n,0}\\
 &=\La_n+2s_0\log(1/r_{n,0})+O(1)\quad(0\in I\cap J),
\end{aligned}
\ee
and the complete masses are
\be\label{eq:neck-complete-masses} \int_{B_{r_{n,i}}(x_{n,i})}\SR_n =\frac{8\pi s_i}{p_n\ga_{n,i}^{p_n-1}}(1+o(1)),\qquad \int_{B_{r_{n,i}}(x_{n,i})}\PR_n =\frac{8\pi s_i}{p_n^2\ga_{n,i}^{2(p_n-1)}}(1+o(1)). \ee

We can now compare the heights as in Step~4 of that proof. Let $H_n$ and $K_n$ denote the largest and smallest heights among the bubbles indexed by $I\cap J$. The right hand sides of \eqref{eq:neck-complete-matching} differ by $O(\log L_n)$, and the Green contribution of the disk corresponding to $H_n$ gives
\be\label{eq:neck-common-platform} cL_n\le A_{n,H}H_n^{p_n-1}\le CL_n,\qquad A_{n,H}^{p_n}=o(L_n). \ee
In the disk of radius $R_nL_n^6$ about the group, \eqref{eq:multiplier-neck-path} gives $u_n^{p_n}=o(L_n)$ outside the complete bubble disks. If $0$ is unrepresented, use Lemma~\ref{lem:rd-hole} in the small disk about $0$. The normalized densities are then bounded by $L_n^Ce^{o(L_n)}$ by \eqref{eq:neck-coefficient}, since for a regular maximum the ratio $|x|/d_{n,H}$ is at most a fixed power of $L_n$. Here $d_{n,H}$ denotes the distance of that maximum to $0$. Comparing the circular means and subtracting \eqref{eq:neck-complete-matching} as in \eqref{eq:multiplier-mean-difference}--\eqref{eq:multiplier-synchronization}, we get
\[ |A_{n,H}-A_{n,K}|K_n^{p_n-1}\le C\log L_n,\qquad \ga_{n,i}/H_n\to1\quad\hbox{for each }i\in I\cap J. \]
The exterior source error is still $O(L_n^{-5})$, since $M_nK_n^{p_n-1}\le CL_n$.

Set $c_n=(p_n/2)H_n^{p_n-1}$, $v_n=c_nu_n$, and $T_n=R_nL_n$. On an enclosing circle centered at $\xi_n=0$ if $0\in I$, and at a group center otherwise, the same Green calculation gives
\[ \nabla v_n=-2W\nu/T_n+o(T_n^{-1}),\qquad c_n\int_{B_{T_n}(\xi_n)}\SR_n\to4\pi W,\qquad c_n^2\int_{B_{T_n}(\xi_n)}\PR_n\to2\pi W, \]
where $W=\sum_{i\in I\cap J} s_i$. The exterior gradient error is $O(L_n^{-4})$ after multiplication by $T_n$. The noncore and primitive boundary errors vanish by their density bound. The linear volume is $O(L_n^2T_n)=o(1)$. Its boundary term also vanishes, because removing $\la_n$ costs only $e^{\La_n}=e^{o(L_n)}$.

Write $a=|x|^{2\al}h_n$ and $X=x-\xi_n$. The dilation identity \eqref{eq:rd-dilation}, with its sign reversed, is
\be\label{eq:neck-pohozaev-identity}
\begin{aligned}
 &\int_{\pa B_{T_n}(\xi_n)} \left[(X\cdot\nabla v_n)\pa_\nu v_n-\frac{T_n}{2}|\nabla v_n|^2\right]\\
 &=c_n^2\int_{B_{T_n}(\xi_n)} \bigl(2+X\cdot\nabla\log(|x|^{2\al}f_n)\bigr)\PR_n -c_n^2T_n\int_{\pa B_{T_n}(\xi_n)}\PR_n\\
 &\quad-\frac12\int_{B_{T_n}(\xi_n)}(2a+X\cdot\nabla a)v_n^2 +\frac{T_n}{2}\int_{\pa B_{T_n}(\xi_n)}av_n^2.
\end{aligned}
\ee
Its limit gives
\be\label{eq:neck-geometric-pohozaev} W^2=W\quad(0\notin I),\qquad W^2=s_0 W\quad(0\in I). \ee
If $0\notin I$ this is impossible since $W\ge2$. If $0\in I$ without a singular bubble, then $W$ is an integer and cannot equal $s_0$. Finally, if the singular bubble belongs to the group, there is also at least one regular member, so $W>s_0$. This contradiction proves the first inequality in \eqref{eq:neck-geometric-rate}. The second follows from $s_n\le d_{n,i}$.
\end{proof}

\begin{lemma}\label{lem:neck-critical-rates}
For each $i\in J$ we have
\be\label{eq:neck-scalar-rates} (2-p_n)\ga_{n,i}^{p_n}\le C\La_n,\qquad \La_n=o(\ga_{n,i}^{p_n}), \ee
and
\be\label{eq:neck-logarithmic-rate} (2-p_n)\log\bigl(1+\la_n\ga_{n,i}^{2(p_n-1)}\bigr)\to0. \ee
Moreover, setting $K_n=\min_{i\in J}\ga_{n,i}$, we have
\be\label{eq:neck-weak-height-rate} (\ga_{n,i}/K_n)^{2-p_n}\to1. \ee
\end{lemma}

\begin{proof}
The first inequality in \eqref{eq:neck-scalar-rates} follows from \eqref{eq:neck-positive-green} and Lemma~\ref{lem:neck-geometric-separation}. To prove the second one, fix $\eta\in(0,1)$. For $i\ge1$, we have
\[ \La_n=\left(1-\frac{\eta p_n}{2}\right)\ga_{n,i}^{p_n} +2(p_n-1)\log\ga_{n,i} +2\al\log d_{n,i}+2\log r_{n,i}^{(\eta)}+O(1). \]
Dropping the two nonpositive spatial logarithms and dividing by $\ga_{n,i}^{p_n}$ gives $\limsup_n\La_n/\ga_{n,i}^{p_n}\le1-\eta$. At $i=0$ the same argument applies with $2s_0\log r_{n,0}^{(\eta)}$ in place of the two logarithms. Letting $\eta\uparrow1$ proves the assertion.

If $\la_n\ga_{n,i}^{2(p_n-1)}\le1$, the expression in \eqref{eq:neck-logarithmic-rate} is bounded by $(2-p_n)\log2$. Otherwise $\La_n\le2(p_n-1)\log\ga_{n,i}$, so
\[ (2-p_n)\ga_{n,i}^{p_n}\le C\log\ga_{n,i}. \]
Therefore
\[ (2-p_n)\log\bigl(1+\la_n\ga_{n,i}^{2(p_n-1)}\bigr) \le C\frac{(\log\ga_{n,i})^2}{\ga_{n,i}^{p_n}}\to0. \]
Finally, writing $H_n=\max_{i\in J}\ga_{n,i}$ and applying \eqref{eq:neck-scalar-rates} at both extreme heights, we find
\[ (2-p_n)(H_n/K_n)^{p_n}\le C\La_n/K_n^{p_n}=o(1). \]
When $p_n<2$, this implies
\[ 0\le(2-p_n)\log(H_n/K_n) \le\frac{2-p_n}{p_n}\log\frac{C}{2-p_n}\to0. \]
When $p_n=2$ the assertion is immediate. Exponentiation proves \eqref{eq:neck-weak-height-rate}.
\end{proof}

\begin{lemma}\label{lem:neck-positive-remainder}
Let $i\in J$, $\tau>0$ and $\nu_n\to0$. Suppose
\[ \Ga_n=\bar u_{n,i}(\tau\nu_n)\to+\iy,\qquad \Ga_n=o(\ga_{n,i}), \]
Then
\be\label{eq:neck-positive-remainder} \la_n\Ga_n^{2(p_n-1)}e^{\Ga_n^{p_n}} \nu_n^2(\nu_n+d_{n,i})^{2\al}\to0 . \ee
Here the spatial factor is $\nu_n^{2s_0}$ when $i=0$.
\end{lemma}

\begin{proof}
We first consider $i\ge1$. For every fixed $\eta\in(0,1)$ one has $r_{n,i}^{(\eta)}\le\tau\nu_n$ for $n$ large. Indeed, otherwise comparison up to the level $\eta$ would give
\[ \bar u_{n,i}(\tau\nu_n) \ge (1-\eta+o(1))\ga_{n,i}, \]
contrary to $\Ga_n=o(\ga_{n,i})$. Thus \eqref{eq:neck-mean-estimate} is available at $\tau\nu_n$. Suppose, along a subsequence, that the left side of \eqref{eq:neck-positive-remainder} is at least $\ve>0$. Taking logarithms gives
\[ \La_n+2\log(1/\nu_n) +2\al\log(1/(\nu_n+d_{n,i})) \le\Ga_n^{p_n}+O(\log\Ga_n). \]
All terms on the left are nonnegative for large $n$. Thus
\[ \La_n+\log(1/\nu_n)=O(\Ga_n^{p_n}),\qquad \log(1/d_{n,i})=O(\Ga_n^{p_n}) \]
by \eqref{eq:neck-geometric-rate}. Apply \eqref{eq:neck-mean-estimate} on the circle $\tau\nu_n$. Its linear error is absorbed into its first term, since $M_n\le C$ and $\nu_n^{3/2}/\Ga_n\to0$. Dropping the remaining nonnegative terms, one obtains
\[ \Ga_n\ga_{n,i}^{p_n-1}\le C\Ga_n^{p_n}. \]
This contradicts $\Ga_n=o(\ga_{n,i})$ since $p_n\to2$. For $i=0$ the same argument applies with $2s_0\log(1/\nu_n)$ in the first inequality and without the term involving $d_{n,i}$ thereafter. We also observe that for a regular index with $d_{n,i}=O(\nu_n)$, \eqref{eq:neck-geometric-rate} and \eqref{eq:neck-mean-estimate} give directly
\[ \Ga_n\ga_{n,i}^{p_n-1}\le C\La_n,\qquad \Ga_n^{p_n}=o(\La_n), \]
and then the left side of \eqref{eq:neck-positive-remainder} is bounded by $e^{-\La_n+o(\La_n)}$.
\end{proof}

\begin{lemma}\label{lem:neck-covering}
Fix $\eta_0<1$ sufficiently close to one and let $\mathcal C_n$ be given by \eqref{eq:physical-core-disks}. Let $\widetilde\Ga_n\to+\iy$ sufficiently slowly, with $\widetilde\Ga_n=o(K_n)$. For $i\in J$, denote by $\widetilde\nu_{n,i}$ the first radius at which $\bar u_{n,i}=\widetilde\Ga_n$. Then $D_{n,i}\subset B_{\widetilde\nu_{n,i}}(x_{n,i})$ and
\[ u_n\le2\widetilde\Ga_n\quad\hbox{in } B_\kappa\setminus\bigcup_{i\in J}B_{2\widetilde\nu_{n,i}}(x_{n,i}). \]
Moreover, for all $x\in B_\kappa\setminus\mathcal C_n$,
\be\label{eq:neck-logarithmic-cover} u_n(x)\le C\widetilde\Ga_n+ C\sum_{i\in J}s_i\ga_{n,i}^{1-p_n} \log\frac{C}{|x-x_{n,i}|}. \ee
The constant $C$ can be chosen independently of $\eta_0$ close to one.
\end{lemma}

\begin{proof}
We follow the continuation argument of \cite[(4.76)--(4.111)]{DMMT22} and \cite[Sections~3.3 and~4.3]{ChenLiPartII}. We give the details concerning the weight and the possible absence of a singular bubble.

\smallskip\noindent\emph{Step 1.} Let $C_G$ be the gradient constant in \eqref{eq:rd-input}. Fix $C_*>20\pi C_G$ and $B_*>20(1+s_0)$ before choosing $\eta_0$ close enough to one. For $j\in J$, let $\nu_{n,j}\le3\kappa/2$ be the largest radius such that
\be\label{eq:neck-continuation-definition} |u_n(x)-\bar u_{n,j}(r)|\le C_*\bar u_{n,j}(r)^{1-p_n} +B_*\sum_{|x_{n,\ell}-x_{n,j}|\le3r/2} s_\ell\ga_{n,\ell}^{1-p_n} \log\frac{6r}{|x-x_{n,\ell}|} \ee
holds for every $r\in[r_{n,j}^{(\eta_0)},\nu_{n,j}]$ and every $x\in B_r(x_{n,j})\setminus\mathcal C_n$. By radial comparison this estimate holds up to $r_{n,j}^{(\eta)}$ for every fixed $\eta\in(\eta_0,1)$ and $n$ sufficiently large. We choose the original chart to contain $B_{2\kappa}$.

We claim that for every $j\in J$,
\be\label{eq:neck-end-mean-bounded} \bar u_{n,j}(\nu_{n,j})=O(1). \ee
If this were false, after extraction each terminal mean would either be bounded or tend to infinity. Choose the smallest radius $\nu_n=\nu_{n,i}$ among those with divergent terminal mean. By the bounds on fixed annuli, $\nu_n\to0$. Integrating the signed flux and using \eqref{eq:neck-linear-potential} gives, for $0<t\le r$,
\be\label{eq:noninteger-stopping-monotonicity} \bar u_{n,j}(r)\le\bar u_{n,j}(t)+CM_nr^{3/2}. \ee
Choose large fixed $R$ and small fixed $\tau$ so the circles of radii $R$ and $\tau$ about the rescaled reference center avoid every limiting node. In particular, \eqref{eq:noninteger-stopping-monotonicity} with $t=\tau\nu_n$, $r=\nu_n$ gives $\Ga_n:=\bar u_{n,i}(\tau\nu_n)\to\iy$. This comparison is valid even if the stopping circle crosses a physical core. Integrate \eqref{eq:rd-input} along paths whose lengths and distances to the nodes are comparable to $\nu_n$. On each fixed rescaled neck the oscillation of $u_n^{p_n}$ is $O(1)$, and so the oscillation of $u_n$ is $O(\Ga_n^{1-p_n})$. Adding the linear Dirichlet potential gives a superharmonic function with the same boundary data. Thus
\[
 \begin{gathered}
 \Ga_n\to\iy,\qquad u_n=\Ga_n+O(\Ga_n^{1-p_n}) \quad\hbox{on compact rescaled necks},\\
 u_n\ge\Ga_n-O(\Ga_n^{1-p_n})-CM_n\nu_n^{3/2} \quad\hbox{in the enclosing ball}.
 \end{gathered}
\]
Every fixed-level disk of a neighboring index has radius $o(\nu_n)$. For the reference index this follows by using a larger fixed level in the initialization. For a different neighbor its separation radius is $O(\nu_n)$, and \eqref{eq:good-radii} with a larger fixed level gives the same conclusion. Evaluating the lower bound on each such level yields $\limsup\Ga_n/\ga_{n,\ell}\le1-\eta$ for every fixed $\eta<1$. Letting $\eta\uparrow1$ proves
\be\label{eq:neck-stopping-height} \Ga_n=o(\ga_{n,\ell})\quad \hbox{for }|x_{n,\ell}-x_{n,i}|=O(\nu_n). \ee
The lower bound and \cite[(6.14)]{ChenLiPartI} give $\nu_n^2e^{\ve\Ga_n/2}\le C$, so the linear potential improves to $o(\Ga_n^{1-p_n})$.

\smallskip\noindent\emph{Step 2.} We estimate the nonlinear potential outside the disks $D_{n,\ell}$. For every $\ell$ with $|x_{n,\ell}-x_{n,i}|=O(\nu_n)$ we claim $\liminf_n\nu_{n,\ell}/\nu_n>0$. Otherwise the minimality of $\nu_n$ implies $\bar u_{n,\ell}(\nu_{n,\ell})=O(1)$. By \eqref{eq:noninteger-stopping-monotonicity}, the mean on a circle of radius comparable to $\nu_n$ avoiding the limiting centers would be bounded, a contradiction. Apply \eqref{eq:neck-continuation-definition} at these neighboring centers with radii equal to a small fixed multiple of $\nu_n$. Off the resulting disks use the gradient estimate. If an unselected origin is separated from the limiting centers, apply Lemma~\ref{lem:rd-hole} there together with the lower bound of Step~1. This gives, in $B_{R\nu_n}(x_{n,i})\setminus\mathcal C_n$, with the sum over the neighboring centers,
\be\label{eq:neck-preliminary-oscillation} |u_n-\Ga_n|\le C\Ga_n^{1-p_n} +B_*\sum_\ell s_\ell\ga_{n,\ell}^{1-p_n} \log\frac{C\nu_n}{|x-x_{n,\ell}|}. \ee
Outside the physical cores, $\ga_{n,\ell}^{-p_n}\log(C\nu_n/|x-x_{n,\ell}|) \le C(1-\eta_0)+o(1)$. Using \eqref{eq:neck-stopping-height} and $|a+b|^{p_n}\le a^{p_n}+C(a^{p_n-1}|b|+|b|^{p_n})$, we obtain, for any small prescribed $\sigma>0$,
\[ u_n^{p_n}\le\Ga_n^{p_n}+C+ \frac\sigma{N+1}\sum_\ell\log\frac{C\nu_n}{|x-x_{n,\ell}|}. \]
For the source we also use $u_n^{p_n-1}\le C\Ga_n^{p_n-1}(1+\sum_\ell \log(C\nu_n/|x-x_{n,\ell}|))$. Increasing $\sigma$ slightly absorbs the last factor. In the variables $y=x_{n,i}+\nu_n z$, take the logarithmic kernel in $L^2$ and each power in $L^{2(N+1)}$. For $\sigma<1$ H\"older's inequality gives uniformly in the positions of the centers
\[ \int_{B_{R\nu_n}(x_{n,i})}\log\frac{C\nu_n}{|x-y|} \prod_\ell\max\left\{1,\frac{C\nu_n}{|y-x_{n,\ell}|}\right\}^{\sigma/(N+1)} \,\rd y\le C\nu_n^2. \]
The weight on this disk is bounded by $C(\nu_n+d_{n,i})^{2\al}$. Hence the contribution of the nonlinear source outside $\mathcal C_n$ to the Green potential is bounded by
\[ C\la_n\Ga_n^{p_n-1}e^{\Ga_n^{p_n}} \nu_n^2(\nu_n+d_{n,i})^{2\al} =o(\Ga_n^{1-p_n}), \]
by Lemma~\ref{lem:neck-positive-remainder}.

\smallskip\noindent\emph{Step 3.} We now improve \eqref{eq:neck-continuation-definition} at the endpoint $\nu_n$. In the Dirichlet representation on $B_{R\nu_n}(x_{n,i})$, for $x\notin D_{n,\ell}$ the contribution of $D_{n,\ell}$ is
\[ \frac{4s_\ell+o(1)}{p_n\ga_{n,\ell}^{p_n-1}} \log\frac{C\nu_n}{|x-x_{n,\ell}|} +O(\ga_{n,\ell}^{1-p_n}). \]
For this formula, split the logarithmic integral at $|y-x_{n,\ell}|=|x-x_{n,\ell}|/2$. In the inner part the logarithm differs from its value at $x_{n,\ell}$ by $O(1)$. In the outer part, which can occur only when $x$ is within twice the physical radius, the single-bubble tail density times the physical radius squared is $O(\ga_{n,\ell}^{1-p_n})$ by \cite[(7.6)]{ChenLiPartI}. Scaling the integrable logarithm therefore gives the displayed error. The regular part of the Dirichlet kernel contributes the same order. The formula for the circle average holds also when the circle intersects a core. Indeed, averaging the logarithm gives $\log\max\{r,|y-x_{n,i}|\}$, whose difference from the value at the core center is $O(1)$ when $r\asymp\nu_n$ and the core radius is $o(\nu_n)$.

For large $R$, the rough bound on the outer boundary gives oscillation at most $(2\pi C_G+o(1))\Ga_n^{1-p_n}$. The harmonic extension has at most the same oscillation. Subtracting the averages at $\tau\nu_n$ and $\nu_n$ in the Dirichlet formula, the core logarithms change by $O(1)$ times their masses, which are $o(\Ga_n^{1-p_n})$ by \eqref{eq:neck-stopping-height}. Hence $\bar u_{n,i}(\nu_n)=\Ga_n+O(\Ga_n^{1-p_n})$. For $x\in B_{\nu_n}(x_{n,i})$, the core term after subtracting the mean at $\nu_n$ is
\[ \frac{4s_\ell+o(1)}{p_n\ga_{n,\ell}^{p_n-1}}\, \log\frac{\max\{\nu_n,|x_{n,\ell}-x_{n,i}|\}} {|x-x_{n,\ell}|} +O(\ga_{n,\ell}^{1-p_n}). \]
If $|x_{n,\ell}-x_{n,i}|>3\nu_n/2$, its absolute value is $O(\ga_{n,\ell}^{1-p_n})$. For the remaining centers the absolute logarithm is at most $\log(6\nu_n/|x-x_{n,\ell}|)$. The linear and noncore potentials are $o(\Ga_n^{1-p_n})$. Thus the constant term and the logarithmic coefficient in \eqref{eq:neck-continuation-definition} can both be decreased strictly at $\nu_n$. Continuity contradicts the first stop and proves \eqref{eq:neck-end-mean-bounded}.

\smallskip\noindent\emph{Step 4.} Let $\widetilde\Ga_n$ be as in the statement. By \eqref{eq:neck-end-mean-bounded} and comparison on every fixed level, $\widetilde\nu_{n,i}$ exists, lies between $r_{n,i}^{(\eta)}$ and $\nu_{n,i}$ for any fixed $\eta<1$ and $n$ large, and tends to zero by the bounds on fixed annuli. The estimate \eqref{eq:neck-logarithmic-cover} follows directly from \eqref{eq:neck-continuation-definition} in the union of these disks outside $\mathcal C_n$.

For a point $x$ outside all these disks, let $r$ be its distance to the closest represented center $x_{n,i}$. The mean at radius $r\ge\widetilde\nu_{n,i}$ is at most $\widetilde\Ga_n+CM_nr^{3/2}$ by \eqref{eq:noninteger-stopping-monotonicity}. Suppose first that the distance of $x$ to the geometric nodes is at least $r/C_0$ for a fixed $C_0$. Delete from the circle through $x$ the arcs within distance $cr$ of a node. Choose $c<1/(4C_0)$ so that the deleted arcs have total length less than one quarter of the circle. On the remaining arcs, paths of length $O(r)$ at distance at least $c' r$ from the nodes connect to $x$. By \eqref{eq:rd-input}, the corresponding $p_n$-th powers differ from $u_n(x)^{p_n}$ by $O(1)$. The mean bound on the circle therefore gives $u_n(x)\le(4/3+o(1))\widetilde\Ga_n$. At a fixed distance from the blow-up point the same estimate follows directly from the annular bound.

If the origin is unrepresented, the distance comparison can fail only in $B_{d_n/4}(0)$, where $d_n=\min_{j\ge1}|x_{n,j}|$. On its boundary use the estimate just proved outside the level disks and use \eqref{eq:neck-continuation-definition} inside them. Lemma~\ref{lem:rd-hole} transfers the resulting bound into the hole. The distances from each represented center to points of the hole differ by bounded ratios, so the logarithms change by $O(1)$. This proves \eqref{eq:neck-logarithmic-cover} there. If a level disk meets the hole, its radius is at least $3d_n/4$, so doubling that disk includes the hole. If none meets the hole, the boundary bound is $(4/3+o(1))\widetilde\Ga_n$, and the hole estimate gives $u_n\le2\widetilde\Ga_n$ throughout it. Thus fixed enlargements of the level disks give the asserted complement bound.
\end{proof}

\begin{lemma}\label{lem:neck-two-moments}
Let $C_1>4$ be sufficiently large in terms of the constant in \eqref{eq:neck-logarithmic-cover}. There is a sequence $\widetilde\Ga_n\to+\iy$ as in Lemma~\ref{lem:neck-covering} such that
\be\label{eq:neck-slow-level}
\begin{gathered}
 \la_n(1+\widetilde\Ga_n^{p_n}) e^{C_1\widetilde\Ga_n^{p_n}} =o(K_n^{2-p_n}),\\
 (2-p_n)\log\left(1+ \la_n\ga_{n,i}^{2(p_n-1)} e^{C_1\widetilde\Ga_n^{p_n}}\right)\to0 \qquad\hbox{for every }i.
\end{gathered}
\ee
For this sequence we have
\be\label{eq:neck-two-noncore-moments}
\begin{aligned}
 \frac{p_n}{2} \int_{B_\kappa\setminus\mathcal C_n} u_n\SR_n\,\rd x &=o(K_n^{2-p_n}),\\
 \frac{p_n^2}{2} \int_{B_\kappa\setminus\mathcal C_n} \PR_n\,\rd x &=O(\la_ne^{C_1\widetilde\Ga_n^{p_n}}).
\end{aligned}
\ee
In particular, for the original selection,
\be\label{eq:neck-local-quantization} \beta_n(B_\kappa)\to4\pi\sum_{i\in J}s_i. \ee
\end{lemma}

\begin{proof}
For a fixed value of $\widetilde\Ga_n$, the two assertions of \eqref{eq:neck-slow-level} follow from \eqref{eq:neck-lambda-log}, $K_n^{2-p_n}\ge1$ and \eqref{eq:neck-logarithmic-rate}. A diagonal argument gives the desired sequence simultaneously for the finitely many indices. Off the enlarged disks in Lemma~\ref{lem:neck-covering}, $u_n\le2\widetilde\Ga_n$. On their union outside $\mathcal C_n$, use \eqref{eq:neck-logarithmic-cover} and the integrability estimate following \eqref{eq:neck-preliminary-oscillation}. The two integrals in \eqref{eq:neck-two-noncore-moments}, including their prefactors, are thus bounded respectively by
\[ C\la_n(1+\widetilde\Ga_n^{p_n})e^{C_1\widetilde\Ga_n^{p_n}}, \qquad C\la_ne^{C_1\widetilde\Ga_n^{p_n}}. \]
Here we use that the weight is bounded. Equivalently, after rescaling a disk of radius $\nu$ its weighted area is at most $C\nu^2(\nu+d_{n,i})^{2\al}$. This proves \eqref{eq:neck-two-noncore-moments}.

On the other hand, the radial calculation in Lemma~\ref{lem:core-integrals} gives
\be\label{eq:neck-two-core-moments}
\begin{aligned}
 \frac{p_n^2}{2}\int_{D_{n,i}}\PR_n\,\rd x &=(4\pi s_i+o(1))\ga_{n,i}^{-2(p_n-1)},\\
 \frac{p_n}{2}\int_{D_{n,i}}u_n\SR_n\,\rd x &=(4\pi s_i+o(1))\ga_{n,i}^{2-p_n}.
\end{aligned}
\ee
Divide the two full moments by $K_n^{-2(p_n-1)}$ and $K_n^{2-p_n}$, respectively. By \eqref{eq:neck-weak-height-rate}, the second quotient tends to $4\pi\sum_{i\in J}s_i$. The first is bounded below by a positive constant, by retaining a disk of minimum height, and above by $C(1+\la_nK_n^{2(p_n-1)}e^{C_1\widetilde\Ga_n^{p_n}})$. Its power $(2-p_n)/p_n$ therefore tends to one by \eqref{eq:neck-slow-level}. The powers of $K_n$ cancel in \eqref{eq:recalled-energy}, proving \eqref{eq:neck-local-quantization}.
\end{proof}

\subsection{Quantization in the subcritical regime}
We now assume $p_n\to p_0\in[1,2)$. In this case the radius estimate and the Green lower bound determine the leading term of every height.

\begin{lemma}\label{lem:noninteger-subcritical-rates}
Suppose $p_n\to p_0\in[1,2)$ and put
\[ H_n=\max_{i\in J}\ga_{n,i}. \]
Then, for every $i\in J$,
\be\label{eq:noninteger-subcritical-rates} \La_n=\left(1-\frac{p_n}{2}+o(1)\right)\ga_{n,i}^{p_n}\to\iy, \qquad \frac{\ga_{n,i}}{H_n}\to1, \qquad M_nH_n^{p_n-1}\le C. \ee
Moreover $\log(1/r_{n,i})=o(\La_n)$ for $i\in J$ and $\log(1/d_{n,i})=o(\La_n)$ for $i\ge1$.
\end{lemma}

\begin{proof}
Let $i\ge1$, $r=r_{n,i}$ and $d=d_{n,i}$. By Lemma~\ref{lem:multiplier-green} and the scale identity at $r$ together with \eqref{eq:good-radii}, we have
\be\label{eq:noninteger-subcritical-pair}
 \begin{aligned}
 &\left(1-\frac{p_n}{2}\right)\ga_{n,i}^{p_n} +2(p_n-1)\log\ga_{n,i} +cM_n\ga_{n,i}^{p_n-1} \le\La_n+2\al\log(1/d)+C,\\
 &\La_n+2\al\log(1/d)+2\log(1/r) \le\left(1-\frac{p_n}{2}\right)\ga_{n,i}^{p_n} +2(p_n-1)\log\ga_{n,i}+o(\ga_{n,i}^{p_n}).
 \end{aligned}
\ee
Comparing the two inequalities gives
\[ 2\log(1/r)+cM_n\ga_{n,i}^{p_n-1} \le o(\ga_{n,i}^{p_n})+C. \]
Since $r\le d/3$, we obtain $\log(1/r)+\log(1/d)=o(\ga_{n,i}^{p_n})$. At $i=0$ the same inequalities hold with the distance terms omitted and $2\log(1/r)$ replaced by $2s_0\log(1/r_{n,0})$. Hence $\log(1/r_{n,0})=o(\ga_{n,0}^{p_n})$. In either case we conclude that
\[ \La_n=\left(1-\frac{p_n}{2}+o(1)\right)\ga_{n,i}^{p_n}. \]
Since $1-p_0/2>0$, all the ratios $\ga_{n,i}/H_n$ tend to one and the estimates on the logarithms follow.

Finally, decompose the integral defining $M_n$ according as $u_n^{p_n}\le\La_n/2$ or $u_n^{p_n}>\La_n/2$. The first part is at most $C(1+\La_n)e^{-\La_n/2}$ since $hf\in L^1(\Sigma)$. On the second set we have
\[ u_n^{p_n-1}\le(\La_n/2)^{-(p_n-1)/p_n} u_n^{2(p_n-1)}. \]
By \cite[(6.8)]{ChenLiPartI}, it follows that
\be\label{eq:subcritical-field-scale} M_n\le C\La_n^{-(p_n-1)/p_n},\qquad M_n\ga_{n,i}^{p_n-1}\le C . \ee
Taking an index of largest height proves the last assertion of \eqref{eq:noninteger-subcritical-rates}.
\end{proof}

\begin{lemma}\label{lem:neck-subcritical}
Let $p_n\to p_0\in[1,2)$ and let $H_n=\max_{i\in J}\ga_{n,i}$. Then, for every $i\in J$,
\be\label{eq:neck-subcritical-rates} \left(1-\frac{p_n}{2}\right)\ga_{n,i}^{p_n} =\La_n+o(\ga_{n,i}^{p_n}),\qquad \frac{\ga_{n,i}}{\max_j\ga_{n,j}}\to1, \ee
Furthermore, if $\eta<1$ is fixed sufficiently close to one and $\eta_0=\eta$ in \eqref{eq:physical-core-disks}, then
\be\label{eq:positive-subcritical-complement} \sup_{B_\kappa\setminus\mathcal C_n}u_n \le(1-\eta+o(1))H_n. \ee
On this complement $\SR_n$, $\PR_n$ and $u_n\SR_n$ are $O(e^{-c\La_n})$ for some $c>0$. In particular,
\[ \beta_n(B_\kappa)\to4\pi\sum_{i\in J}s_i. \]
\end{lemma}

\begin{proof}
By Lemma~\ref{lem:noninteger-subcritical-rates} we have \eqref{eq:neck-subcritical-rates}. It remains to estimate the complement of the disks $D_{n,i}$.

As in \cite[Sections~3.2 and~4.2]{ChenLiPartII}, we first compare the circular means on annuli about the selected points. Put $\sigma_n=\min\{e^{-\sqrt{\La_n}},\min_{i\in J}r_{n,i}/100\}$. Then $\log(1/\sigma_n)=o(\La_n)$. For every fixed $\eta\in(0,1)$, the scale identity gives
\[ \log\frac1{r_{n,i}^{(\eta)}} =\frac{p_n(1-\eta)}{4s_i}H_n^{p_n}+o(H_n^{p_n}). \]
Thus $r_{n,i}^{(\eta)}=o(\sigma_n)$. For $r_{n,i}^{(\eta)}\le r\le\sigma_n$, the flux estimate \eqref{eq:noninteger-stopping-monotonicity}, valid for all $p_n\in[1,2]$, gives
\[ \bar u_{n,i}(r) \le (1-\eta)\ga_{n,i}+O(\ga_{n,i}^{1-p_n})+CM_nr^{3/2} =(1-\eta+o(1))H_n. \]
The rough gradient estimate makes the oscillation of $u_n^{p_n}$ on these circles bounded, so the same estimate holds pointwise. In the complement of the $\sigma_n$-disks, also removing $B_{\sigma_n}(0)$ when the origin is unrepresented, paths from their boundary circles satisfy
\[ \int\frac{\rd \ell}{\dist(x,\{0,x_{n,1},\ldots,x_{n,N}\})} \le C\bigl(1+\log(1/\sigma_n)\bigr)=o(H_n^{p_n}). \]
Indeed we can choose radial segments and circular arcs avoiding the finitely many excluded disks. Integrating \eqref{eq:rd-input} along these paths gives oscillation $o(H_n^{p_n})$ for $u_n^{p_n}$. When $0\notin J$, Lemma~\ref{lem:rd-hole} extends the bound to $B_{\sigma_n}(0)$. This proves \eqref{eq:positive-subcritical-complement}.

Choose $\eta$ so that $(1-\eta)^{p_0}<(1-p_0/2)/4$. Then for some fixed $c>0$,
\[ \la_n(1+u_n^{p_n})e^{u_n^{p_n}} \le C(1+H_n^{p_n})e^{-cH_n^{p_n}} \qquad\hbox{on }B_\kappa\setminus\mathcal C_n. \]
This controls $\SR_n$, $\PR_n$, and $u_n\SR_n$ after multiplication by the bounded weight. It also bounds their logarithmic potentials, since the kernel is uniformly integrable in its pole. Every fixed power of $H_n$ can be absorbed in the exponential error. Hence \eqref{eq:neck-two-core-moments} and \eqref{eq:neck-subcritical-rates} give
\[
\begin{aligned}
 \frac{p_n^2}{2}\int_{B_\kappa}\PR_n &=\left(4\pi\sum_{i\in J}s_i+o(1)\right)H_n^{-2(p_n-1)},\\
 \frac{p_n}{2}\int_{B_\kappa}u_n\SR_n &=\left(4\pi\sum_{i\in J}s_i+o(1)\right)H_n^{2-p_n}.
\end{aligned}
\]
Inserting the two expressions in \eqref{eq:recalled-energy} gives the assertion, since the exponents sum to one and the powers of $H_n$ cancel, also for $p_0=1$.
\end{proof}

\subsection{Local classification and quantization}
\label{sec:positive-proof}

We now determine the number and the type of bubbles that may occur at the origin.

\begin{lemma}\label{lem:noninteger-subcritical-balance}
If $p_n\to p_0\in[1,2)$, then $J=\{0\}$ and
\[ \beta_n(B_\kappa)\to4\pi(1+\al). \]
\end{lemma}

\begin{proof}
Let $W=\sum_{i\in J}s_i$, $c_n=(p_n/2)H_n^{p_n-1}$ and $v_n=c_nu_n$. By Lemmas~\ref{lem:core-integrals} and~\ref{lem:neck-subcritical}, all the heights are asymptotic to $H_n$ and the contributions from $B_\kappa\setminus\mathcal C_n$ are exponentially small. Thus
\[ c_n\SR_n\rightharpoonup4\pi W\delta_0, \qquad c_n^2\PR_n\rightharpoonup2\pi W\delta_0 \quad\hbox{in }B_\kappa. \]
By \eqref{eq:subcritical-field-scale} and \cite[(6.9)]{ChenLiPartI}, $v_n$ is bounded in $L^r(\Sigma)$ for each finite $r>1$. After passing to a subsequence, $v_n$ converges weakly in these spaces and strongly in $C^1_{\loc}(B_\kappa\setminus\{0\})$ to a function $v$. Indeed, away from $0$ the normalized nonlinear term tends to zero uniformly by \eqref{eq:positive-subcritical-complement}. Passing to the limit in the equation in the sense of distributions and subtracting the fundamental solution, we get
\be\label{eq:noninteger-subcritical-exterior-field} v(x)=-2W\log|x|+R(x),\qquad R\in W^{2,r}(B_{\kappa/2})\quad\hbox{for every finite }r>1. \ee
In fact $|x|^{2\al}h_nv_n$ is bounded in each of these $L^r$ spaces since $\al>0$. In particular $R$ has bounded gradient near $0$.

We apply \eqref{eq:rd-dilation} on $B_\rho$, $0<\rho<\kappa/2$, and multiply by $-c_n^2$. We first let $n\to\iy$. The primitive on $\pa B_\rho$ gives no contribution. Since
\[ 2+x\cdot\nabla\log(|x|^{2\al}f_n) =2s_0+x\cdot\nabla\log f_n, \]
the nonlinear volume term tends to $4\pi s_0 W$. As for the linear term, by the uniform $L^r$ bounds on $v_n$ and convergence on annuli the absolute value of the limiting volume integral is at most
\[ C\int_{B_\rho}|x|^{2\al}v(x)^2\,\rd x \le C\rho^{2s_0}(1+|\log\rho|^2), \]
and the linear boundary term is of the same order by \eqref{eq:noninteger-subcritical-exterior-field}.

On $\pa B_\rho$ we have $\nabla v=-2W\nu/\rho+O(1)$. Letting $\rho\downarrow0$ in the boundary integral gives
\be\label{eq:noninteger-subcritical-whole-balance} 4\pi W^2=4\pi s_0 W. \ee
Consequently $W=s_0$. If $0\notin J$, then $W=N$ is an integer, contrary to $s_0\notin\N$. If $0\in J$, then $W=s_0+N$ and hence $N=0$. The energy limit now follows from Lemma~\ref{lem:neck-subcritical}.
\end{proof}

\begin{lemma}\label{lem:noninteger-critical-classification}
If $p_n\to2$, then the original selection at $0$ consists of exactly one singular bubble.
\end{lemma}

\begin{proof}
We apply Corollary~\ref{cor:critical-separation} below. Its proof uses the preceding estimates on the separation radii, the multiplier and the integrals outside the selected disks, independently of the local classification. The origin is included among the conical points in \eqref{eq:mixed-geometric-indices}. Since $\al\notin\N$, no contraction in the corollary can remove a regular center converging to $0$. Such a center would therefore have the same limit as the origin in the final family, a contradiction. The assertion follows from \cite[Proposition~6.9]{ChenLiPartI}.
\end{proof}

\begin{proof}[\bf Proof of Theorem~\ref{thm:positive} for $\al>0$]
Passing to a subsequence, suppose that $p_n\to p_0\in[1,2]$. By Lemma~\ref{lem:multiplier-decay}, $\la_n\to0$. For $p_0<2$ the conclusion follows from Lemma~\ref{lem:noninteger-subcritical-balance}. For $p_0=2$, Lemma~\ref{lem:noninteger-critical-classification} gives $J=\{0\}$, and we apply \eqref{eq:neck-local-quantization} with $s_0=1+\al$. Thus in either case
\be\label{eq:final-local-energy} \beta_n(B_\kappa)\to4\pi(1+\al). \ee
\end{proof}

\section{The local problem at nonnegative integer orders}
\label{sec:integer-estimates}

We turn to the proof of Theorem~\ref{thm:integer}. The new difficulty can already be seen in \eqref{eq:rd-counting}. At a point of order $m\in\N$, this identity is consistent with the concentration of exactly $m+1$ regular bubbles. Moreover, the singular bubble itself need not be radial. We shall first show that the two configurations can be treated in the same way outside a disk containing all the corresponding maxima. We then prove that no other bubble can approach the same point.

Throughout the proof we work in the coordinates of \eqref{eq:introduction-local-problem}. We first assume $m\ge1$ and return to $m=0$ in Subsection~\ref{subsec:regular-proof}. For $m\ge1$ we write $s_0=1+m$ for the weight of the conical point in both types of blow-up. For a measurable set $\Omega$ in the coordinate disk and $t\ge0$, set
\be\label{eq:integer-local-integrals}
\begin{gathered}
 J_{n,t}(\Omega)=\la_n\int_\Omega|x|^{2m}f_nu_n^t e^{u_n^{p_n}}\,\rd x,\\
 Q_n(r)=\int_{B_r}\bigl(\SR_n-|x|^{2m}h_nu_n\bigr)\,\rd x =-2\pi r\bar u_n'(r).
\end{gathered}
\ee
For each regular bubble we use the notation of Section~\ref{sec:preliminaries}, with $r_{n,j}$ given by \eqref{eq:rd-radii}.
For $x\in B_{r_{n,j}}(x_{n,j})$ we have
\[ \frac{|x|^{2m}f_n(x)}{b_{n,j}} =1+O\!\left(\frac{|x-x_{n,j}|}{|x_{n,j}|}\right). \]
Consequently the estimates for regular bubbles in \cite[Lemma~8.2]{ChenLiPartI} and Lemma~\ref{lem:core-integrals} apply on the corresponding comparison disks. For the corresponding comparison arguments, see also \cite[Proposition~3.1]{DMMT22} and \cite[Proposition~5.1]{ChenLiPartI}.

As in the preceding section, our first aim is to show that the comparison extends to every fixed level $\eta<1$. For brevity, we say that the separation radius $r_{n,j}$ of a regular bubble is good if
\be\label{eq:integer-good-radius} \liminf_n\frac{2t_{n,j}(r_{n,j})} {p_n\ga_{n,j}^{p_n}}\ge1. \ee
We will see that \eqref{eq:integer-good-radius} may fail only for the $s_0$ regular bubbles described above. In this case we shall obtain an analogue of \eqref{eq:integer-good-radius} for the disk enclosing them.

\subsection{Estimates for the circular mean and the flux}

We begin with two estimates which hold uniformly for $p_n\in[1,2]$. In the first one we continue the estimate for the circular mean from an initial circle of radius $r_{0,n}$ to a larger circle on which $u_n$ is still comparable to its maximum.

\begin{lemma}\label{lem:integer-scalar-continuation}
Let $0<\eta_0<\eta<1$ and suppose that there exist sequences $H_n\to+\iy$, $r_{0,n}\to0$ and $T_{0,n}\to+\iy$ satisfying
\be\label{eq:integer-initial-data}
\begin{gathered}
 T_{0,n}\le\eta_0p_nH_n^{p_n}/2,\qquad \bar u_n(r_{0,n})=H_n- \frac{2T_{0,n}}{p_nH_n^{p_n-1}}+O(H_n^{1-p_n}),\\
 Q_n(r_{0,n})=\frac{8\pi s_0}{p_nH_n^{p_n-1}}(1+o(1)), \qquad \log\bigl(\la_nr_{0,n}^{2s_0}H_n^{2(p_n-1)} e^{H_n^{p_n}}\bigr)=T_{0,n}+O(1).
\end{gathered}
\ee
Suppose also that $u_n\le CH_n$ in $B_{r_{0,n}}$. Define $T_n$ and $\ell_n$ by
\be\label{eq:integer-annular-parameters} T_n(r)=T_{0,n}+2s_0\log(r/r_{0,n}),\qquad \ell_n=r_{0,n}\exp\frac{\eta p_nH_n^{p_n}/2-T_{0,n}}{2s_0}. \ee
Assume that on the annulus $r_{0,n}\le |x|\le\ell_n$ we have
\be\label{eq:integer-annular-separation} \dist(x,\{0,x_{n,1},\ldots,x_{n,N}\})\ge c|x| \qquad(r_{0,n}\le|x|\le\ell_n). \ee
We also assume that \cite[(6.43)]{ChenLiPartI} holds on this annulus. If the separation condition holds only up to an exterior radius $D_n<\ell_n$, we replace $\ell_n$ by $D_n$ in the conclusions below.

Then $\ell_n=o(H_n^{-K})$ for every fixed $K>0$. Moreover, uniformly for $r_{0,n}\le|x|\le\ell_n$, we have
\be\label{eq:integer-annular-estimates}
\begin{gathered}
 \frac{u_n(x)}{H_n}=1- \frac{2T_n(|x|)}{p_nH_n^{p_n}}+o(1),\\
 |H_n^{p_n}-u_n(x)^{p_n}|\le C(1+T_n(|x|)),\\
 \la_n|x|^{2s_0}H_n^{2(p_n-1)}e^{u_n(x)^{p_n}} \le Ce^{-c_\eta T_n(|x|)}, \qquad c_\eta=(1-\eta)/2,\\
 H_n^{p_n-1}\int_{B_{\ell_n}\setminus B_{r_{0,n}}} \SR_n \le Ce^{-c_\eta T_{0,n}}.
\end{gathered}
\ee
Finally, throughout $B_{\ell_n}$ we have
\[ cH_n\le u_n\le CH_n. \]
\end{lemma}

\begin{proof}
For simplicity we omit the index $n$ and write $\theta=p-1$ and $a(x)=|x|^{2m}h_n(x)$. We first observe that, by \cite[(6.43)]{ChenLiPartI} and \eqref{eq:integer-annular-separation},
\[ \osc_{\pa B_r}u^p \le 2\pi r\sup_{\pa B_r}|\nabla u^p|\le C. \]
In particular, by \eqref{eq:integer-initial-data}, $\min_{\pa B_{r_0}}u\ge (1-\eta_0)H-O(H^{-\theta})$. Since $(-\Delta+a)u\ge0$, comparison with $\min_{\pa B_{r_0}}u\,[1-C(r_0^2-|x|^2)]$, for $C$ sufficiently large, gives $u\ge cH$ on $B_{r_0}$. It follows from \cite[(6.45)]{ChenLiPartI} that
\[ r_0^2e^{c\epsilon H}\le C. \]
Fix $K_0>2$. We first restrict ourselves to the largest interval $[r_0,r_*]$ on which $r\le\min\{\ell,H^{-K_0}\}$ and $u\ge(1-\eta)H/2$ on $\pa B_r$. Here and below $\ell$ is shortened if required by the separation condition. By \cite[(6.9)]{ChenLiPartI} and H\"older's inequality with exponents $4$ and $4/3$, we have
\[ H^\theta\int_{B_r}a u +H^\theta\int_{B_r}\log(r/|y|)a(y)u(y)\,\rd y \le CH^\theta M_n r^{3/2}=o(1). \]
The logarithmic kernel has $L^{4/3}(B_r)$ norm $O(r^{3/2})$. In particular
\[ Q(r)\ge Q(r_0)-\int_{B_r}a u \ge \frac{8\pi s_0}{pH^\theta}(1-o(1)). \]
Integrating the equation for $\bar u$ and using $T(r)-T_0=2s_0\log(r/r_0)$, we obtain, in view of the oscillation estimate,
\[ u(x)\le H-\frac{2T(|x|)}{pH^\theta} +\frac{C+o(1)(T(|x|)-T_0)}{H^\theta}. \]
For $t=2T/(pH^p)\le\eta$,
\be\label{eq:integer-continuation-exponent} 1-(1-t)^p=p\int_0^t(1-s)^{p-1}\,\rd s \ge p(t-t^2/2),\qquad T+H^p((1-t)^p-1)\le-(1-\eta)T. \ee
Here we have used $1\le p\le2$. The error in the upper bound for $u$ changes $u^p$ by at most $O(1)+o(1)T$. Hence, by the last equality in \eqref{eq:integer-initial-data},
\[ \la r^{2s_0}H^{2\theta}e^{u(x)^p} =\exp\!\left(T(r)+u(x)^p-H^p+O(1)\right) \le Ce^{-c_\eta T(r)}. \]
Since $u\le CH$ and $\rd T=2s_0\,\rd r/r$, polar integration gives
\[ \int_{B_r\setminus B_{r_0}}\SR_n \le CH^{-\theta}\int_{T_0}^{T(r)}e^{-c_\eta s}\,\rd s \le CH^{-\theta}e^{-c_\eta T_0}. \]
Recalling the definition of $Q$ and using \eqref{eq:integer-initial-data} once more, we deduce that, uniformly for $r_0\le r\le r_*$,
\[ Q(r)=\frac{8\pi s_0}{pH^\theta}(1+o(1)). \]
The nonlinear contribution to the mean from the new annulus is at most
\[ CH^{-\theta}\int_{T_0}^{T(r)}(T(r)-s)e^{-c_\eta s}\,\rd s \le CH^{-\theta}e^{-c_\eta T_0}(1+T(r)-T_0)=o(H). \]
The error due to the initial flux is $o(H^{-\theta})(T(r)-T_0)=o(H)$. This proves the first assertion of \eqref{eq:integer-annular-estimates} up to $r_*$. In particular, $u\ge(1-\eta+o(1))H$ on $\pa B_{r_*}$. If $r_*=H^{-K_0}$, the comparison at the beginning of the proof gives $u\ge cH$ in $B_{r_*}$, whence $H^{-2K_0}e^{c\epsilon H}\le C$, a contradiction. We conclude that $r_*=\ell$ and that $\ell=o(H^{-K})$ for every fixed $K>0$, since $K_0$ is arbitrary. Finally, integrating $|Q|\le CH^{-\theta}$ gives $|u-H|\le CH^{-\theta}(1+T)$, which implies the second assertion of \eqref{eq:integer-annular-estimates}. The bounds on $B_\ell$ now follow from those on $B_{r_0}$ and the estimates on the annulus.
\end{proof}

In order to integrate the equation for the circular mean over an interval of logarithmic length comparable to $H_n^{p_n}$, we need a more precise estimate of the flux. We obtain it from the Pohozaev identity on a slightly larger disk.

\begin{lemma}\label{lem:integer-scalar-precision}
Under the assumptions of Lemma~\ref{lem:integer-scalar-continuation}, suppose that $B_{r_{0,n}/2}$ contains either a singular bubble of the form \cite[(6.42)]{ChenLiPartI} with $H_n=\ga_{n,0}$ and bounded parameter $c$, or $s_0$ regular bubbles such that
\be\label{eq:integer-constituent-geometry} |x_{n,j}|\asymp|x_{n,j}-x_{n,k}|\asymp r_{0,n}, \qquad \ga_{n,j}=H_n+O(H_n^{1-p_n})\quad(j\ne k). \ee
In the latter case assume that the regular comparison extends to the separation circles and that their levels are bounded away from one. Assume in both cases that these are all the bubbles in $B_{r_{0,n}}$, and that we can reach the radius $\ell_n$ in \eqref{eq:integer-annular-parameters} without meeting another center. For $K>0$ sufficiently large, put
\be\label{eq:integer-scalar-domain} R_n=r_{0,n}H_n^K,\qquad E_n=B_{R_n}(0). \ee
Then we have
\be\label{eq:integer-scalar-pohozaev}
\begin{gathered}
 p_n^2J_{n,p_n-1}(E_n)^2 =8\pi s_0 J_{n,0}(E_n)+o(H_n^{2-4p_n}),\\
 Q_n(R_n)^2=8\pi s_0 J_{n,0}(E_n)+o(H_n^{2-4p_n}),\\
 Q_n(R_n)\ge\frac{8\pi s_0} {p_n(\max_{E_n}u_n)^{p_n-1}}-o(H_n^{1-3p_n}).
\end{gathered}
\ee
Moreover, the following estimate holds for the first moment of $|H_n^{p_n}-u_n^{p_n}|$,
\be\label{eq:integer-first-deficit} \frac{\displaystyle\int_{E_n}|x|^{2m}f_ne^{u_n^{p_n}} |H_n^{p_n}-u_n^{p_n}|\,\rd x} {\displaystyle\int_{E_n}|x|^{2m}f_ne^{u_n^{p_n}}\,\rd x} \le C, \ee
and consequently
\be\label{eq:integer-scalar-source}
\begin{gathered}
 J_{n,0}(E_n)=\frac{8\pi s_0}{p_n^2H_n^{2(p_n-1)}} \bigl(1+O((p_n-1)H_n^{-p_n})+o(H_n^{-2p_n})\bigr),\\
 Q_n(R_n)=\frac{8\pi s_0}{p_nH_n^{p_n-1}} \bigl(1+O((p_n-1)H_n^{-p_n})+o(H_n^{-2p_n})\bigr).
\end{gathered}
\ee
For $r_{0,n}\le r\le\ell_n$, the mean satisfies
\be\label{eq:integer-scalar-matching} \frac{p_n}{2}\bar u_n(r)H_n^{p_n-1} +\frac{2-p_n}{2}H_n^{p_n}+2(p_n-1)\log H_n =\La_n+2s_0\log(1/r)+O(1). \ee
In particular, in the case of $s_0$ regular bubbles, we do not assume \eqref{eq:integer-good-radius} for the individual centers.
\end{lemma}

\begin{proof}
We omit the index $n$ as in the preceding proof. By \eqref{eq:integer-annular-parameters} we have $R/\ell\le H^Ke^{-cH^p}$, and by Lemma~\ref{lem:integer-scalar-continuation} we have $\ell=o(H^{-A})$ for any fixed $A>0$. We choose $K$ so large that
\[ \epsilon_H=e^{-c_\eta T(R)}=o(H^{-2p}), \qquad 2s_0 c_\eta K>4. \]
\emph{Step 1. Estimate of the boundary integral.} We first claim that
\be\label{eq:integer-scalar-rough-mass} J_0(E)\asymp H^{2-2p},\qquad \int_E\bigl|\la p|x|^{2m}f_nu^{p-1}e^{u^p} -|x|^{2m}h_nu\bigr|\le CH^{1-p}. \ee
Indeed $J_p(E)\ge cH^pJ_0(E)$ and $\la\int_E|x|^{2m}f_n\le e^{-cH^p}J_0(E)$. Substituting into the local energy bound yields
\[ C\ge\frac{p^2}{2} \left(J_0(E)-\la\int_E|x|^{2m}f_n\,\rd x\right)^{(2-p)/p} J_p(E)^{2(p-1)/p} \ge cH^{2(p-1)}J_0(E). \]
For the lower bound, use a fixed rescaled disk of a constituent profile. For a regular bubble, \eqref{eq:recalled-scales} and first-order convergence give
\[ \la b_{n,j}\mu_{n,j}^2e^{\ga_{n,j}^p} =\frac{8}{p^2\ga_{n,j}^{2(p-1)}}, \qquad e^{u(x_{n,j}+\mu_{n,j}y)^p-\ga_{n,j}^p} \longrightarrow (1+|y|^2)^{-2}. \]
Their integral on that rescaled disk is at least $cH^{2-2p}$. For the singular bubble, in the coordinates $x=\mu_{n,0}y$, the factor is $8s_0^2/(p^2H^{2(p-1)})$, and the limiting density is $|y|^{2m}(1+|y^{s_0}-c|^2)^{-2}$. Its integral on a fixed disk containing a maximum is positive. Finally $pJ_{p-1}(E)\le CH^{p-1}J_0(E)$ and $\int_E a u\le CHR^{2s_0}$, which gives the bound for the integral of the signed source.

In order to estimate the boundary term in the Pohozaev identity to the required order, we separate the contribution of the source in $E$. More precisely, put $S=\la p|x|^{2m}f_nu^{p-1}e^{u^p}-|x|^{2m}h_nu$ and
\[ \mathcal H_R(x)=u(x)-\frac1{2\pi} \int_E\log\frac1{|x-y|}S(y)\,\rd y. \]
This function is harmonic in $E$. By \eqref{eq:integer-annular-estimates}, the exterior nonlinear source on $R<|y|<\ell$ is bounded by $CH^{1-p}\epsilon_HR^{2s_0 c_\eta}|y|^{-2-2s_0 c_\eta}$. For its gradient kernel, split at $2R$ and use
\[ \sup_{|x|\le R}\int_{R<|y|<2R}|x-y|^{-1}\,\rd y\le CR. \]
The source beyond $\ell$ contributes $C/\ell$ by \cite[(6.7)]{ChenLiPartI}. The local linear source is bounded by $CH|y|^{2m}$, and the harmonic part in the fixed coordinate disk has bounded gradient. Hence
\be\label{eq:integer-harmonic-precision} \nm{\nabla\mathcal H_R}_{L^\iy(E)} \le C\left(\frac{H^{1-p}\epsilon_H}{R} +\frac1\ell+H\ell^{2s_0-1}+1\right). \ee

The following identity allows us to evaluate the boundary integral without any assumption of radial symmetry,
\be\label{eq:integer-exact-cancellation} \frac R2\int_{\pa E} \bigl((\pa_\nu u)^2-(\pa_\tau u)^2\bigr) -\frac{Q(R)^2}{4\pi} =-\int_E S(x)x\cdot\nabla\mathcal H_R(x)\,\rd x. \ee
Indeed, integrating $\operatorname{div}((x\cdot\nabla u)\nabla u-\tfrac12x|\nabla u|^2)=-Sx\cdot\nabla u$ over $E$, we only have to compute the contribution of $u-\mathcal H_R$. By symmetry we obtain
\[ -\int_E S(x)x\cdot\nabla(u-\mathcal H_R)(x)\,\rd x =\frac1{2\pi}\iint_{E\times E} S(x)S(y)\frac{x\cdot(x-y)}{|x-y|^2}\,\rd x\,\rd y =\frac{Q(R)^2}{4\pi}. \]
In the last equality, interchange $x$ and $y$ and average, using $x\cdot(x-y)+y\cdot(y-x)=|x-y|^2$. Equations \eqref{eq:integer-scalar-rough-mass} and \eqref{eq:integer-harmonic-precision} bound the right side by
\[ C\left(H^{2-2p}\epsilon_H+H^{1-p}R/\ell +H^{2-p}R\ell^{2s_0-1}+H^{1-p}R\right) =o(H^{2-4p}). \]

\emph{Step 2. Application of the Pohozaev identity.} We apply \eqref{eq:rd-dilation} with the primitive $\la|x|^{2m}f_n e^{u^p}-a u^2/2$, where $a=|x|^{2m}h_n$. The change of primitive by a function independent of $u$ is allowed by the divergence theorem. Writing $L_j=\int_E a u^j$ and using $x\cdot\nabla|x|^{2m}=2m|x|^{2m}$, we obtain
\[
\begin{aligned}
 &\frac R2\int_{\pa E}\bigl((\pa_\nu u)^2-(\pa_\tau u)^2\bigr)\\
 &\quad=2s_0 J_0(E)-s_0 L_2-R\la\int_{\pa E}|x|^{2m}f_ne^{u^p} +\frac R2\int_{\pa E}a u^2\\
 &\qquad+\la\int_E |x|^{2m}(x\cdot\nabla f_n)e^{u^p} -\frac12\int_E|x|^{2m}(x\cdot\nabla h_n)u^2.
\end{aligned}
\]
The terms after $2s_0 J_0(E)$ are bounded in absolute value by
\[ C\bigl(H^{2-2p}\epsilon_H+RJ_0(E)+H^2R^{2s_0}\bigr) =o(H^{2-4p}). \]
The first term is the nonlinear boundary bound, by \eqref{eq:integer-annular-estimates}. The remaining terms use $u\le CH$, bounded coefficient derivatives, and the size of $R$. Using \eqref{eq:integer-exact-cancellation} gives $Q(R)^2=8\pi s_0 J_0(E)+o(H^{2-4p})$. Since $Q(R)=pJ_{p-1}(E)-L_1$ and $L_1=O(HR^{2s_0})$, replacing $Q(R)$ by $pJ_{p-1}(E)$ has the same precision. For $V=\max_Eu$, use
\[ Q(R)\le pV^{p-1}J_0(E) =\frac{pV^{p-1}}{8\pi s_0} \bigl(Q(R)^2+o(H^{2-4p})\bigr). \]
Here $V\asymp H$ and $Q(R)\asymp H^{1-p}$ by continuation. Dividing by the positive flux gives the last line of \eqref{eq:integer-scalar-pohozaev}.

\emph{Step 3. Proof of \eqref{eq:integer-first-deficit}.} We first consider the case of $s_0$ regular bubbles.
On each disk $B_{r_{n,j}/2}(x_{n,j})$, the regular comparison and \eqref{eq:integer-constituent-geometry}, with $t=t_{n,j}(|x-x_{n,j}|)$, give
\be\label{eq:integer-deficit-core-bound} |H^p-u^p|\le C(1+t),\qquad \la|x|^{2m}f_ne^{u^p}\,\rd x \le CH^{2-2p}e^{-ct}\,\rd t\,\rd\theta. \ee
The second estimate follows from the regular scale identity and \eqref{eq:integer-continuation-exponent}, since all these disks are contained in the disks corresponding to a common fixed level below one. Their coefficient factors are uniformly comparable. Integrating the density in \eqref{eq:integer-deficit-core-bound}, with or without the deficit factor, gives a bound of $CH^{2-2p}$.

It remains to estimate the integral outside these disks. On the part of $B_{r_0}$ at distance comparable to $r_0$ from all the centers and from $0$, integration of the gradient estimate along paths of length $O(r_0)$ gives $|H^p-u^p|\le C(1+T_0)$. The same argument, starting on a comparison circle, bounds the integral of $\la|x|^{2m}f_ne^{u^p}$ there by $CH^{2-2p}e^{-cT_0}$. \cite[Lemma~6.8]{ChenLiPartI} gives the same estimates in the remaining disk about $0$. This is where we need to have selected every singular profile, including the nonradial ones. On $B_R\setminus B_{r_0}$, we get from \eqref{eq:integer-annular-estimates} that
\[ |H^p-u^p|\le C(1+T),\qquad \la|x|^{2m}f_ne^{u^p}\,\rd x \le CH^{2-2p}e^{-cT}\,\rd T\,\rd\theta. \]
These regions contribute $O(H^{2-2p})$ to the numerator.

For a singular profile with bounded parameter $c$, write $x=\mu_{n,0}y$ and take a slowly increasing rescaled cutoff $a_n$ with $\log a_n=o(H_n^{p_n/2})$ and normalized profile error at most one on $B_{a_n}$. The exponent's Taylor remainder is $o(1)$. Its primitive density and deficit are bounded by
\[ CH^{2-2p}|y|^{2m}(1+|y^{s_0}-c|^2)^{-2}\,\rd y, \qquad C+2\log(1+|y^{s_0}-c|^2), \]
respectively. Their product is integrable uniformly for bounded $c$, since it is $O(|y|^{-2s_0-2}\log|y|)$ at infinity. We apply Lemma~\ref{lem:integer-scalar-continuation} from the radius $a_n\mu_{n,0}$ outwards as above. This proves \eqref{eq:integer-first-deficit} in both cases.

\emph{Step 4. Proof of \eqref{eq:integer-scalar-source} and \eqref{eq:integer-scalar-matching}.} Introduce the probability measure $\rd\nu=J_0(E)^{-1}\la|x|^{2m}f_ne^{u^p}\,\rd x$. Since $cH\le u\le CH$ on $E$, the derivative of $s^{(p-1)/p}$ on the range of $u^p/H^p$ is bounded by $C(p-1)$. Applying the mean value theorem and using \eqref{eq:integer-first-deficit}, we get
\be\label{eq:integer-deficit-moments}
 \begin{gathered}
 J_{p-1}(E)=H^{p-1}J_0(E) (1+O((p-1)H^{-p})),\\
 J_p(E)=H^pJ_0(E)(1+O(H^{-p})).
 \end{gathered}
\ee
Substitute the first line into \eqref{eq:integer-scalar-pohozaev} and divide by $J_0(E)\asymp H^{2-2p}$. The result is
\[ p^2H^{2(p-1)}J_0(E)\bigl(1+O((p-1)H^{-p})\bigr) =8\pi s_0+o(H^{-2p}). \]
This gives both statements in \eqref{eq:integer-scalar-source}. For $r$ between $r_0$ and $R$, estimate $Q(R)-Q(r)$ by the tail from $T(r)$ to $T(R)$ and the small linear term. For $r\ge R$, the tail starting at $T(R)$ is $o(H^{1-2p})$. Hence throughout the annulus on which $u$ is comparable to $H$
\[ Q(r)=\frac{8\pi s_0}{pH^{p-1}} +O(H^{1-2p})+O(H^{1-p}e^{-cT(r)}). \]
Integrating over its logarithmic length $O(H^p)$ gives
\[ \bar u(r)=H-\frac{2T(r)}{pH^{p-1}}+O(H^{1-p}). \]
The scale relation in \eqref{eq:integer-initial-data} yields \eqref{eq:integer-scalar-matching}.
\end{proof}

\subsection{The separation radii when \texorpdfstring{$p_n\to p_0<2$}{the limiting exponent is less than two}}

In this subsection we fix $\epsilon>0$ so that $1\le p_n\le2-\epsilon$ for all large $n$. We order the separation radii as in \cite[Sections~3.1 and~4.1]{ChenLiPartII}. The difference occurs when the singularity is visible on the scale of the first radius for which \eqref{eq:integer-good-radius} fails. We shall use the preceding two lemmas to continue the comparison beyond this scale. We emphasize that the estimates below also apply when $p_0=1$.

\begin{lemma}\label{lem:integer-subcritical-radii}
Suppose that $p_n\to p_0<2$. Up to a subsequence, if there is no singular bubble, then either \eqref{eq:integer-good-radius} holds for every regular bubble or there exist a set $C$ of exactly $s_0$ regular indices and sequences $d_n\to0$, $H_n\to+\iy$ such that
\be\label{eq:integer-subcritical-configuration} |x_{n,j}|\asymp|x_{n,j}-x_{n,k}|\asymp r_{n,j}\asymp d_n, \qquad \ga_{n,j}=H_n+O(H_n^{1-p_n})\quad(j,k\in C,\ j\ne k). \ee
In the latter case \eqref{eq:integer-good-radius} holds for $j\notin C$. If a singular bubble is selected, we let $C=\varnothing$, take $H_n=\ga_{n,0}$ and have \eqref{eq:integer-good-radius} for every regular bubble.

In either case in which we have defined $H_n$, we can choose $r_{0,n}$ and $T_{0,n}$ satisfying \eqref{eq:integer-initial-data} and, with $T_n$ as in \eqref{eq:integer-annular-parameters}, we have
\be\label{eq:integer-subcritical-exterior-radius} \liminf_n\frac{2T_n(D_n)}{p_nH_n^{p_n}}\ge1, \ee
where $D_n=c\min\{\kappa,\min_{j\notin C}|x_{n,j}|\}$ for a sufficiently small fixed $c>0$. As usual, the minimum over an empty set is omitted.
\end{lemma}

\begin{proof}
\emph{Step 1. An estimate at a good radius.} Consider a regular bubble satisfying \eqref{eq:integer-good-radius}. Write $\ga=\ga_{n,j}$, $d=|x_{n,j}|$, $r=r_{n,j}$ and $p=p_n$. We claim that
\be\label{eq:integer-subcritical-own-green} \frac{2-p}{2}\ga^p+2(p-1)\log \ga+c_1M_n\ga^{p-1} \le\La_n+2m\log(1/d)+C. \ee
Indeed, fix $\eta\in(0,1)$ and write $r_\eta=r_{n,j}^{(\eta)}$ as in \eqref{eq:recalled-comparison-radii}. Taking the circular mean of the Green representation on $\pa B_{r_\eta}(x_{n,j})$ and keeping the integral over a smaller fixed level, we get from \eqref{eq:core-masses} that
\[ (1-\eta)\ga+O(\ga^{1-p}) \ge cM_n+\frac{4}{p\ga^{p-1}}(1+O(\ga^{-p}))\log(1/r_\eta) -C\ga^{1-p}. \]
By \eqref{eq:recalled-scales} and \eqref{eq:recalled-comparison-radii},
\[ 2\log(1/r_\eta) =(1-\eta p/2)\ga^p-\La_n-2m\log(1/d)+2(p-1)\log \ga+O(1). \]
In particular $\log(1/r_\eta)=O(\ga^p)$, since $\la_n\le C$. Multiply the preceding Green estimate by $p\ga^{p-1}/2$ and substitute this identity to obtain \eqref{eq:integer-subcritical-own-green}. By \eqref{eq:integer-good-radius} we also have
\be\label{eq:integer-subcritical-good-inequality} \La_n+2m\log(1/d)+2\log(1/r) \le\frac{2-p}{2}\ga^p+2(p-1)\log \ga+o(\ga^p). \ee
Subtracting \eqref{eq:integer-subcritical-own-green} yields $\log(1/r)=o(\ga^p)$ and then $\log(1/d)=o(\ga^p)$. Consequently
\be\label{eq:integer-subcritical-good-height} \La_n=\frac{2-p}{2}\ga^p+o(\ga^p). \ee
In particular, the existence of a single good radius already implies $\la_n\to0$. We have used only the upper bound on $\la_n$ in deriving this estimate.

\emph{Step 2. The first radius at which \eqref{eq:integer-good-radius} fails.} Assume first that there is no selected singular bubble. Up to renumbering we may suppose $r_{n,1}\le\cdots\le r_{n,N}$. If all these radii satisfy \eqref{eq:integer-good-radius} there is nothing to prove. Otherwise let $i$ be the first exception and write $d_n=r_{n,i}$, $\Ga_n=\ga_{n,i}$. We consider the indices $j$ such that $|x_{n,j}-x_{n,i}|=O(d_n)$. As in the proof of \eqref{eq:rd-platform}, the regular comparison and the gradient estimate give a common boundary value $A_n\asymp\Ga_n$, up to an error $O(\Ga_n^{1-p_n})$, on fixed rescaled circles avoiding the centers and the origin. Comparison with a subsolution of the linear equation gives $u_n\ge c\Ga_n$ in the enclosed disk. If $d_n=o(|x_{n,i}|)$, the coefficient divided by its value at $x_{n,i}$ is $1+O(d_n/|x_{n,i}|)$ on every fixed multiple of this disk. Hence the argument of Lemma~\ref{lem:rd-away} applies. For clarity we give the estimates for the heights in both cases.

When $|x_{n,i}|\asymp d_n$, it is convenient to introduce
\be\label{eq:integer-subcritical-matching-function} \Phi_{n,D}(s)=-\frac{2-p_n}{p_n}s+ \frac{2}{p_ns^{p_n-1}} \bigl(\La_n-2s_0\log D-2(p_n-1)\log s\bigr). \ee
At the radius where \eqref{eq:integer-good-radius} fails, the regular comparison gives
\be\label{eq:integer-subcritical-parent-anchor} A_n=\Phi_{n,d_n}(\Ga_n)+O(\Ga_n^{1-p_n}), \qquad \La_n-2s_0\log d_n=O(\Ga_n^{p_n}). \ee
If $d_n=o(|x_{n,i}|)$, replace $2s_0\log(1/d_n)$ in these expressions by $2\log(1/d_n)+2m\log(1/|x_{n,i}|)$. This still bounds $\La_n$ above by $C\Ga_n^{p_n}$, and all origin distances in the finite collision class are comparable. The height arguments that follow are therefore identical in that case. For an earlier index $j$ with a good radius, the two inequalities give $(\epsilon/4)\ga_{n,j}^{p_n}\le\La_n\le C\Ga_n^{p_n}$. Thus $\ga_{n,j}\le C\Ga_n$. Consider instead a member at distance $O(d_n)$ from the reference center with $r_{n,j}\ge d_n$. Its separation radius is $O(d_n)$ by its distance to the reference center. In a collision at the origin, $|x_{n,j}|\ge3r_{n,j}$ and $|x_{n,j}|=O(d_n)$, so
\[ t_{n,j}(r_{n,j}) =\ga_{n,j}^{p_n} -\bigl(\La_n+2s_0\log(1/d_n)\bigr) +2(p_n-1)\log \ga_{n,j}+O(1). \]
For a regular collision the parenthetical term instead uses $2\log(1/d_n)+2m\log(1/|x_{n,i}|)$. Both parenthetical terms are $O(\Ga_n^{p_n})$ by the identity at the reference center. If $\ga_{n,j}/\Ga_n\to\iy$, the scale ratio $2t_{n,j}(r_{n,j})/(p_n\ga_{n,j}^{p_n})$ has lower limit at least one, so every fixed comparison level fits. Retaining such a core in positive Dirichlet Green comparison gives
\[ A_n\le\Phi_{n,d_n}(\ga_{n,j}) +O(\Ga_n^{1-p_n}+\ga_{n,j}^{1-p_n}). \]
If $\ga_{n,j}/\Ga_n\to\iy$, its right side is bounded above by
\[ -\frac{\epsilon}{2}\ga_{n,j} +\frac{C\Ga_n^{p_n}}{\ga_{n,j}^{p_n-1}}+O(1)<0. \]
This contradicts $A_n>0$. Here we use only $\ga_{n,j}^{1-p_n}\le1$.

Thus all the heights under consideration are comparable to $\Ga_n$. If $j<i$, then for any fixed $\eta<1$ the comparison at level $\eta$ gives $c\Ga_n\le (1-\eta)\ga_{n,j}+O(\ga_{n,j}^{1-p_n})$. Letting first $n\to+\iy$ and then $\eta\uparrow1$, we obtain a contradiction. The same argument shows that the levels at all these separation radii are bounded away from one. The radii are therefore comparable to $d_n$. The corresponding circular means differ by $O(\Ga_n^{1-p_n})$, while the spatial logarithms in \eqref{eq:rd-mean} differ by $O(1)$. We observe that the function
\[ \frac{p_n}{2}A_ns^{p_n-1} +\left(1-\frac{p_n}{2}\right)s^{p_n} +2(p_n-1)\log s \]
has derivative bounded below by $c\Ga_n^{p_n-1}$ for $s\asymp\Ga_n$, since $2-p_n\ge\epsilon$. By the mean value theorem any two heights differ by $O(\Ga_n^{1-p_n})$.

\emph{Step 3. Counting the regular bubbles.} Let $k$ denote the number of the above indices and $H_n$ the largest of their heights. We rescale about $b_n=0$ if $|x_{n,i}|\asymp d_n$, and about $b_n=x_{n,i}$ otherwise. Write $\xi_j=\lim_n(x_{n,j}-b_n)/d_n$ after passing to a subsequence. For $b_n=0$ the scale identity and the comparison on a circle of radius a small fixed multiple of $d_n$ give, with $t_*$ the value of the regular logarithmic variable on this circle,
\[ d_n^{2s_0}\la_nH_n^{2(p_n-1)}e^{u_n^{p_n}}\le Ce^{-ct_*}, \qquad t_*\to\iy. \]
To obtain this inequality use \eqref{eq:integer-continuation-exponent} at the comparison level, then propagate it along fixed rescaled paths by \cite[(6.43)]{ChenLiPartI}. On the boundary of the origin hole the oscillation of $u_n^{p_n}$ is bounded. Equation \cite[(6.44)]{ChenLiPartI} extends the bound inside. In a regular collision the prefactor is $d_n^2|x_{n,i}|^{2m}$ in place of $d_n^{2s_0}$. The linear term vanishes after normalization since $d_n^2H_n^{p_n}\to0$ by the lower bound on the larger disk and exponential moment. With $c_n=p_nH_n^{p_n-1}/2$, each constituent therefore gives normalized source $4\pi$ and primitive $2\pi$, while the remaining fixed rescaled neck contributes $o(1)$. The logarithmic limit, obtained by taking the residues of the sources, is
\[ c_n\bigl(u_n(b_n+d_n x)-A_n\bigr) \longrightarrow C_0-2\sum_{j=1}^k\log|x-\xi_j| \]
locally away from the limiting centers. Indeed, the gradient bound excludes poles of higher order and implies that the gradient of the harmonic remainder is $O(1/|x|)$ at infinity. Thus this remainder is constant. Applying \eqref{eq:rd-dilation} on $B_{Rd_n}(b_n)$ and letting first $n\to+\iy$ and then $R\to+\iy$, we obtain $4\pi k^2=4\pi k$ if $d_n=o(|x_{n,i}|)$, and $4\pi k^2=4\pi s_0 k$ otherwise. Only the coefficient of the primitive changes, from $2$ to $2+2m$. The first case is impossible since then $k\ge2$. In the second case $k=s_0$, which proves \eqref{eq:integer-subcritical-configuration}. Denote this set of $s_0$ indices by $C$.

\emph{Step 4. Continuation to the next separation radius.} Choose $r_{0,n}=C_0'd_n$ with $C_0'$ so large that the comparison disks of the $s_0$ bubbles lie in $B_{r_{0,n}/2}$. Since their heights differ by $O(H_n^{1-p_n})$, for every $j\in C$ we have
\[ T_{0,n}:=\log\!\left(\la_nr_{0,n}^{2s_0}H_n^{2(p_n-1)} e^{H_n^{p_n}}\right) =t_{n,j}(r_{n,j})+O(1). \]
Consequently $T_{0,n}\to\iy$ and $2T_{0,n}/(p_nH_n^{p_n})\le\eta_0<1$ for some fixed $\eta_0$. The comparison mean on a constituent circle, propagated by the rough gradient bound, gives the required mean at $r_{0,n}$. The leading source gives $Q_n(r_{0,n})=8\pi s_0(1+o(1))/(p_nH_n^{p_n-1})$. The regular comparison and the origin barrier give $u_n\le CH_n$ inside $B_{r_{0,n}}$. These are precisely \eqref{eq:integer-initial-data}.

We claim that \eqref{eq:integer-subcritical-exterior-radius} holds. Otherwise Lemma~\ref{lem:integer-scalar-continuation}, applied up to $D_n$, gives
\[ A_n=\Phi_{n,D_n}(H_n)+o(H_n),\qquad A_n\asymp H_n. \]
The separated neck at scale $D_n$ has this common value up to $o(H_n)$ by the rough gradient estimate. A lower barrier gives $u_n\ge cH_n$ inside it, including at every encountered regular center. In particular its height $\ga_{n,j}$ is at least $cH_n$. At that scale $|x_{n,j}|\asymp D_n$. All radii $o(D_n)$ in this finite class are good. Indeed the first bad such radius would lie in a regular collision to which Lemma~\ref{lem:rd-away} applies, with all preceding smaller radii in that collision good. For a radius comparable to $D_n$, a height $\ga_{n,j}\gg H_n$ would give $t_{n,j}(r_{n,j})=\ga_{n,j}^{p_n}+O(H_n^{p_n}+\log \ga_{n,j})$, so that every fixed level fits. In either case one can retain a fixed-level core in the positive comparison. Since $\La_n+2s_0\log(1/D_n)=O(H_n^{p_n})$, it gives
\[ cH_n\le A_n \le-\frac{\epsilon}{2}\ga_{n,j} +\frac{CH_n^{p_n}}{\ga_{n,j}^{p_n-1}}+o(H_n)+O(1), \]
which is impossible for $\ga_{n,j}/H_n\to\iy$. Thus all encountered heights are comparable to $H_n$. If their good separation radius were $o(D_n)$, a circle at level $\eta<1$ within it would have mean $(1-\eta)\ga_{n,j}+O(\ga_{n,j}^{1-p_n})$ and lie in the region where $u_n\ge cH_n$. Sending $\eta\uparrow1$ contradicts the bounded height ratio. All encountered radii are comparable to $D_n$, and the same argument shows that the available levels at those radii are uniformly below one. The comparison gives $A_n=\Phi_{n,D_n}(\ga_{n,j})+o(H_n)$. Writing $S_n=\La_n+2s_0\log(1/D_n)$, we have $S_n\ge cH_n^{p_n}$ from the matching for $H_n$. For $s\asymp H_n$,
\[ \Phi_{n,D_n}'(s) =-\frac{2-p_n}{p_n} -\frac{2(p_n-1)}{p_ns^{p_n}} \bigl(S_n-2(p_n-1)\log s+2\bigr) \le-\epsilon/2. \]
It follows that $\ga_{n,j}-H_n=o(H_n)$, uniformly including $p_n\to1$.

On the $D_n$ scale the inner region contributes normalized source $4\pi s_0$ and primitive $2\pi s_0$. By \eqref{eq:integer-annular-estimates} the central annulus contributes $O(e^{-cT_{0,n}})=o(1)$ to each normalized integral, using the positive height floor for the primitive. Each encountered regular constituent contributes $4\pi$ and $2\pi$. The estimates on the remaining fixed rescaled neck are the same as at the formation scale. Thus the logarithmic limit has residues $2s_0,2,\ldots,2$, and the boundary and volume terms of \eqref{eq:rd-dilation} give
\[ 4\pi(s_0+k)^2=4\pi s_0(s_0+k) \]
where $k\ge1$ is the number of regular bubbles at distance comparable to $D_n$ from the origin. This contradiction proves \eqref{eq:integer-subcritical-exterior-radius}.

\emph{Step 5. The remaining regular bubbles.} Assume that another radius fails to satisfy \eqref{eq:integer-good-radius}. Take the smallest such radius outside $C$. The regular case has already been excluded, so the corresponding disk, enlarged by a fixed factor, contains the whole group $C$. Denote its scale and height by $D_n$ and $\Ga_n$, respectively, using $D_n$ here for this larger scale. As above, $u_n\ge c\Ga_n$ on the enclosed disk. By applying \eqref{eq:integer-subcritical-exterior-radius} at each fixed level $\eta<1$ and then letting $\eta\uparrow1$, we obtain $\Ga_n/H_n\to0$. On the other hand, \eqref{eq:integer-subcritical-parent-anchor} gives $\La_n-2s_0\log D_n=O(\Ga_n^{p_n})$. Integrating the lower estimate for the flux of the $s_0$ inner bubbles, we find
\[ 0<\bar u_n(D_n)\le\Phi_{n,D_n}(H_n)+o(H_n)+O(1) \le-\frac{\epsilon}{2}H_n +\frac{C\Ga_n^{p_n}}{H_n^{p_n-1}}+o(H_n)<0. \]
Indeed the initial scale relation gives
\[ 2s_0\log(1/r_{0,n}) =H_n^{p_n}-\La_n+2(p_n-1)\log H_n-T_{0,n}+O(1) \le CH_n^{p_n}. \]
Thus integration of the relative $o(1)$ flux error from the initial central circle to the next separation scale costs $o(H_n)$. The linear logarithmic potential is bounded by $CM_nD_n^{3/2}$ by \cite[(6.9)]{ChenLiPartI} and H\"older's inequality. Since $\Ga_n/H_n\to0$, the term $C\Ga_n^{p_n}/H_n^{p_n-1}$ is $o(H_n)$. The contradiction excludes a later failure.

Finally, if a singular bubble was selected, we take $H_n=\ga_{n,0}$ and $r_{0,n}=a_n\mu_{n,0}$, where $a_n\to+\iy$ sufficiently slowly that $r_{0,n}=o(r_{n,0})$. The asymptotic behavior of \cite[(6.42)]{ChenLiPartI} at infinity gives \eqref{eq:integer-initial-data} on this circle. Steps~4 and~5 then apply without change. By \cite[Lemma~6.8]{ChenLiPartI} there cannot be a second singular bubble at the origin.
\end{proof}

\subsection{The separation radii for arbitrary exponents}

We now remove the assumption $p_0<2$. In particular, the proof must allow $2-p_n$ to vanish identically. The main difficulty is to compare the heights before a common normalization can be used in the Pohozaev identity.

\begin{lemma}\label{lem:integer-early-configuration}
Let $p_n\in[1,2]$. Up to a subsequence, if there is no singular bubble and some regular radius fails to satisfy \eqref{eq:integer-good-radius}, then there exist a unique set $C$ of $s_0$ regular indices and sequences $d_n\to0$, $H_n\to+\iy$ such that
\be\label{eq:integer-early-geometry}
\begin{gathered}
 |x_{n,j}|\asymp r_{n,j}\asymp d_n,\qquad |x_{n,j}-x_{n,k}|\asymp d_n\quad(j,k\in C,\ j\ne k),\\
 \ga_{n,j}=H_n+O(H_n^{1-p_n})\quad(j\in C).
\end{gathered}
\ee
All the other regular radii satisfy \eqref{eq:integer-good-radius}. For a sufficiently large constant $C_0$, we can choose $r_{0,n}=C_0d_n$ and $T_{0,n}$ so that \eqref{eq:integer-initial-data} holds. Moreover, the exterior radius
\[ D_n=c\min\left\{\kappa,\min_{j\notin C}|x_{n,j}|\right\} \]
with a sufficiently small fixed $c>0$ satisfies
\be\label{eq:integer-early-exterior} \liminf_n\frac{2T_n(D_n)}{p_nH_n^{p_n}}\ge1. \ee
If a singular bubble is selected, the same conclusions hold with $C=\varnothing$ and $H_n=\ga_{n,0}$. In this case every regular radius satisfies \eqref{eq:integer-good-radius}. In both cases we have \eqref{eq:integer-scalar-source} and \eqref{eq:integer-scalar-matching}. For any fixed $\eta_*<1$ sufficiently close to one, put
\be\label{eq:integer-positive-level-core} \rho_{n,*}=r_{0,n}\exp \frac{\eta_*p_nH_n^{p_n}/2-T_{0,n}}{2s_0}, \qquad D_{n,*}=B_{\rho_{n,*}}(0). \ee
Then $\rho_{n,*}/D_n\le e^{-cH_n^{p_n}}$ for some $c>0$, and the following estimates hold on $D_{n,*}$,
\be\label{eq:integer-positive-level-masses}
\begin{gathered}
 \int_{D_{n,*}}\SR_n =\frac{8\pi s_0}{p_nH_n^{p_n-1}}(1+O(H_n^{-p_n})),\\
 \int_{D_{n,*}}\PR_n =\frac{8\pi s_0}{p_n^2H_n^{2(p_n-1)}} (1+O(H_n^{-p_n})).
\end{gathered}
\ee
\end{lemma}

\begin{proof}
Passing to a subsequence, we may suppose that $p_n\to p_0\in[1,2]$. If $p_0<2$, Lemma~\ref{lem:integer-subcritical-radii} gives \eqref{eq:integer-early-geometry} and \eqref{eq:integer-early-exterior}. The proof of \eqref{eq:integer-positive-level-masses} at the end of this argument applies to all $p_0$. Hence it suffices to prove the assertions on the radii when $p_n\to2$. We may assume $p_n\ge3/2$.

\emph{Step 1. Comparison with a higher bubble.} Suppose first that no singular bubble has been selected and let $i$ be the first exception to \eqref{eq:integer-good-radius}, in the ordering of the preceding proof. Put $d_n=r_{n,i}$ and $\Ga_n=\ga_{n,i}$. After passing to a subsequence we may assume that the level at $d_n$ is bounded above by a fixed $\eta<1$. Arguing as in \eqref{eq:rd-platform}, we get $u_n=A_n+O(\Ga_n^{1-p_n})$ on fixed rescaled circles avoiding the centers and the origin, with $A_n\asymp\Ga_n$, and $u_n\ge c\Ga_n$ inside such a circle. Hence by \cite[(6.45)]{ChenLiPartI}, $d_n=o(\Ga_n^{-A})$ for every $A>0$.

Recall the function introduced in \eqref{eq:integer-subcritical-matching-function},
\be\label{eq:integer-radius-function} \Phi_{n,D}(s)=-\frac{2-p_n}{p_n}s+ \frac{2}{p_ns^{p_n-1}} \bigl(\La_n-2s_0\log D-2(p_n-1)\log s\bigr). \ee
At the reference center, regular matching gives $A_n=\Phi_{n,d_n}(\Ga_n)+O(\Ga_n^{1-p_n})$ when $|x_{n,i}|\asymp d_n$. If $d_n=o(|x_{n,i}|)$ the factor $D^{2s_0}$ is replaced by $D^2|x_{n,i}|^{2m}$, and the regular argument below has no singular spatial logarithm.

Consider $j\ne i$ such that $|x_{n,j}-x_{n,i}|=O(d_n)$ and $r_{n,j}\ge d_n$. Suppose by contradiction that $\ga_{n,j}\gg\Ga_n$. Since $r_{n,j}\asymp d_n$ and $|x_{n,j}|\asymp|x_{n,i}|$, the regular scale identity gives
\[ t_{n,j}(r_{n,j}) =\ga_{n,j}^{p_n}+O(\Ga_n^{p_n}+\log \ga_{n,j}), \]
so that we may compare up to any fixed level below one. As in the preceding proof, keeping the contribution from a fixed level in the Dirichlet Green representation yields $A_n\le\Phi_{n,d_n}(\ga_{n,j})+o(1)$. Indeed, the relative error $O(\ga_{n,j}^{-p_n})$ is integrated over a logarithmic interval of length $O(\ga_{n,j}^{p_n})$, giving an error $O(\ga_{n,j}^{1-p_n})=o(1)$ for the mean. Combining the two estimates for $A_n$ and putting $z_n=\Ga_n/\ga_{n,j}$, we find
\be\label{eq:integer-high-subtraction} A_n\le z_n^{p_n-1}A_n- \frac{2-p_n}{p_n}\ga_{n,j}(1-z_n^{p_n}) +\frac{4(p_n-1)}{p_n\ga_{n,j}^{p_n-1}}\log z_n+o(1). \ee
As $z_n^{p_n-1}\le\sqrt{z_n}\to0$, the right-hand side is at most $o(A_n)$, which is impossible.

It remains to exclude an index $j<i$ with $\ga_{n,j}\gg\Ga_n$. Such an index satisfies \eqref{eq:integer-good-radius}. If $|x_{n,j}|\asymp |x_{n,i}|$, the same Green comparison again gives \eqref{eq:integer-high-subtraction}. Thus we need only consider the case $|x_{n,j}|=o(d_n)$. We claim that
\be\label{eq:integer-high-inner-distance} \log\frac{d_n}{|x_{n,j}|} \ge c\left(\Ga_n\ga_{n,j}^{p_n-1}+(2-p_n)\ga_{n,j}^{p_n}\right). \ee
To see the spatial term, use the good core about $x_{n,j}$ in a disk of radius comparable to $d_n$ with boundary mean $A_n+O(\Ga_n^{1-p_n})$. Its logarithmic interval has length $O(\ga_{n,j}^{p_n})$ by its regular scale identity and $\la_n\le C$. The error of relative order $\ga_{n,j}^{-p_n}$ in the source therefore gives an error $O(1)$ after normalization. Subtract the matching identity on the larger circle to obtain
\[
\begin{aligned}
 2m\log\frac{d_n}{|x_{n,j}|} &\ge\frac{p_n}{2}A_n(\ga_{n,j}^{p_n-1}-\Ga_n^{p_n-1}) +\frac{2-p_n}{2}(\ga_{n,j}^{p_n}-\Ga_n^{p_n})\\
 &\quad+2(p_n-1)\log(\ga_{n,j}/\Ga_n) -C\bigl(1+(\ga_{n,j}/\Ga_n)^{p_n-1}\bigr).
\end{aligned}
\]
This is the comparison in \eqref{eq:rd-high-comparison} with $\al=m$. Since $p_n-1\ge1/2$, the first term is at least $c\Ga_n\ga_{n,j}^{p_n-1}$. It absorbs the error, whose ratio to $\Ga_n\ga_{n,j}^{p_n-1}$ tends to zero. The second term is at least $c(2-p_n)\ga_{n,j}^{p_n}$. This proves \eqref{eq:integer-high-inner-distance}, and $\log(d_n/|x_{n,j}|)/\log \ga_{n,j}\to\iy$ follows.

\emph{Step 2. Choice of an inner group.} Among the inner bubbles choose one of maximal height $H_n^*$. Let $a_n^*$ be the distance from its center to the nearest other center or to the origin, whichever is smaller. By \eqref{eq:integer-high-inner-distance}, $a_n^*(H_n^*)^A=o(d_n)$ for each fixed $A$. After passing to limits of the finitely many logarithmic distance ratios, join two positions if their distance is $O(a_n^*(H_n^*)^A)$ for some fixed $A$. The resulting equivalence class contains the highest member and its nearest neighbor. Its diameter is at most $Ca_n^*(H_n^*)^B$ for some fixed $B$, and its distance to every exterior node exceeds this diameter times every fixed power of $H_n^*$. If its minimum separation is smaller than its diameter divided by every fixed power of $H_n^*$, take a nontrivial class of positions at such smaller distances. For that class repeat the construction using a closest pair and its own maximal height. The old exterior gap remains sufficient because the maximal height has only decreased. The class is strictly smaller since it cannot contain both endpoints of a diameter. Finiteness gives a terminal set $I$, with regular part $I_{\mathrm{reg}}=I\setminus\{0\}$, diameter $R_n$, maximal regular height $H_n$, minimum separation $\rho_n$, and exterior gap $D_n^*$ satisfying
\be\label{eq:integer-inner-polynomial-geometry} \rho_n\ge R_nH_n^{-B},\qquad D_n^*/(R_nH_n^A)\to\iy,\qquad R_nH_n^A=o(d_n)\quad\hbox{for every fixed }A>0. \ee
There are at least two positions. Every regular member is earlier, good, and much higher than $\Ga_n$, by the lower bound on the larger disk and its fixed levels as $\eta\uparrow1$.

\emph{Step 3. Comparison of the heights in $I$.} We shall use the estimate at the full separation radius in \eqref{eq:rd-full-tail-upper}--\eqref{eq:rd-full-tail}. For $j\in I_{\mathrm{reg}}$, write $p=p_n$, $\ga=\ga_{n,j}$, $t=\log(r^2/\mu_{n,j}^2)$ and $T=t(r_{n,j})$. To estimate the first logarithmic moment of the source as well as its mass, put
\[ b(t)=\ga-\frac{2t}{p\ga^{p-1}}+C\ga^{1-p},\qquad E(t)=t-\ga^p+b(t)^p. \]
Take the initial tail level above $7/8$. Then $b(t)\le \ga/8+o(\ga)$ and
\[ E'(t)=1-2(b(t)/\ga)^{p-1}\ge c>0. \]
The lower bound on the larger disk and \eqref{eq:rd-full-tail-upper} give $b(T)\ge c\Ga_n$. Goodness gives $T\ge\eta p\ga^p/2+o(1)$ for every fixed $\eta<1$. Hence $b(T)/\ga\le1-\eta+o(1)$, and letting $\eta\uparrow1$ gives $b(T)=o(\ga)$. It follows that
\[ E(T)=-\frac{2-p}{2}\ga^p-\frac p2 b(T)\ga^{p-1}+b(T)^p+O(1) \le-c\bigl((2-p)\ga^p+\Ga_n\ga^{p-1}\bigr). \]
Consequently, with $t_0$ the initial tail level,
\[ \int_{t_0}^{T}(1+T-t)e^{E(t)}\,\rd t \le e^{E(T)}\int_0^\iy(1+s)e^{-cs}\,\rd s. \]
The regular radial Jacobian converts this into the normalized source bound and its logarithmic moment. The linear potential on this disk is $O(M_nr_{n,j}^{3/2})$, hence is smaller than every inverse power of $\ga$ by \eqref{eq:integer-high-inner-distance}. Integrating the signed flux from $t_0$ to $T$ gives $\bar u_{n,j}(r_{n,j})=\ga-2T/(p\ga^{p-1})+O(\ga^{1-p})$. Thus, with $A_{n,j}=\bar u_{n,j}(r_{n,j})$,
\be\label{eq:integer-inner-ordinary-matching} \frac{p_n}{2}A_{n,j}\ga_{n,j}^{p_n-1}+\frac{2-p_n}{2}\ga_{n,j}^{p_n} +2(p_n-1)\log\ga_{n,j} =L_{n,j}(r_{n,j})+O(1), \ee
where $L_{n,j}$ is given by \eqref{eq:rd-logarithms} with $\al=m$.

Set $b_n=0$ if $0\in I$ and otherwise choose $b_n$ among the regular centers of $I$. In the buffer $B_{R_nH_n^6}(b_n)$, use paths from the highest member's complete comparison circle. Remove the isolation disks and, when $0\in I$, a hole of radius a small fixed fraction of its nearest regular distance. All these radii lie between $cR_nH_n^{-B}$ and $CR_n$. A path $\gamma$ with detours around the removed disks satisfies
\[ \int_\gamma\frac{|\rd x|}{\dist(x,\{0\}\cup\{x_{n,j}:j\in I_{\mathrm{reg}}\})} \le C\left(1+\log\frac{R_nH_n^6}{\rho_n}\right) \le C\log H_n. \]
By \cite[(6.43)]{ChenLiPartI}, $u_n^{p_n}$ changes by $O(\log H_n)$ along the path. At the starting circle the estimate for $E(T)$ bounds the density normalized by $H_n$. The coefficient ratios and the buffer area contribute only powers of $H_n$. Thus outside the isolation disks the source, primitive, and their logarithmic moments with this normalization are bounded by $H_n^C e^{-c\Ga_nH_n^{p_n-1}}$. For the origin hole, \cite[(6.44)]{ChenLiPartI} bounds the interior exponent by its boundary maximum plus $C$. The factor $|x|^{2m}$ is bounded there by its boundary scale. This yields the same pointwise estimate throughout the buffer and its boundary. Circular Green averaging then gives
\[ |A_{n,j}-A_{n,k}|K_n^{p_n-1}\le C\log H_n+o(1), \qquad K_n=\min_{j\in I_{\mathrm{reg}}}\ga_{n,j}. \]
Indeed the difference of circular logarithmic kernels is $O(\log H_n)$ for sources in the buffer and $O(H_n^{-6})$ outside. The latter is multiplied by a bounded total source, and the local linear part is smaller than every inverse power. Subtract the two identities in \eqref{eq:integer-inner-ordinary-matching} at the largest and smallest heights to obtain
\[
\begin{aligned}
 &\frac{p_n}{2}A_{n,H}(H_n^{p_n-1}-K_n^{p_n-1}) +\frac{2-p_n}{2}(H_n^{p_n}-K_n^{p_n})\\
 &\qquad+2(p_n-1)\log(H_n/K_n)\le C\log H_n+o(1).
\end{aligned}
\]
All terms on the left are nonnegative and $A_{n,H}\ge c\Ga_n$. Thus
\[ 1-(K_n/H_n)^{p_n-1}\le \frac{C\log H_n}{\Ga_nH_n^{p_n-1}}+o(1)\to0. \]
Hence $\ga_{n,j}/H_n\to1$ for every $j\in I_{\mathrm{reg}}$.

\emph{Step 4. Application of the Pohozaev identity to $I$.} Now normalize by $c_n=p_nH_n^{p_n-1}/2$ and set $s_n=R_nH_n$. The complete regular cores give normalized source $4\pi$ and primitive $2\pi$ per member. Let $k=\# I_{\mathrm{reg}}$. On $\pa B_{s_n}(b_n)$ the core field is $-2k\nu/s_n+o(s_n^{-1})$ in this normalization, since the error after multiplication by $s_n$ is $O(R_n/s_n)=O(H_n^{-1})$. The exterior field is bounded by $CH_n^{p_n-1}s_n/(R_nH_n^6)=o(1)$. The diffuse field tends to zero by the exponential density bound, using $\int_{B_{Cs_n}}|x-y|^{-1}\,\rd y\le Cs_n$ on the near part of the kernel. The normalized linear bulk and boundary terms vanish by the superpolynomial radius bound and $u_n=O(H_n)$ on the relevant annuli. The coefficient error tends to zero by the regular factors at a visible origin, or by $s_n/\min_{j\in I_{\mathrm{reg}}}|x_{n,j}|=o(1)$ if the origin is exterior. The boundary stress in \eqref{eq:rd-dilation} consequently has magnitude $4\pi k^2$. Its primitive volume has magnitude $4\pi k$ if $0\notin I$ and $4\pi s_0 k$ if $0\in I$. For $0\notin I$ the result is impossible since $k=|I_{\mathrm{reg}}|\ge2$. For $0\in I$ it gives $k=s_0$.

We now show that even this last case is impossible. Integrating the equation on a circle enclosing $I$ of radius $s_n=R_nH_n$ and using the individual estimates on the regular disks, we get
\be\label{eq:integer-inner-flux} \sum_{j\in I_{\mathrm{reg}}}\frac{8\pi}{p_n\ga_{n,j}^{p_n-1}} (1-C\ga_{n,j}^{-p_n})-o(H_n^{1-2p_n}) \ge\frac{8\pi s_0}{p_nH_n^{p_n-1}}-CH_n^{1-2p_n}. \ee
The sum contains only regular indices. The largest member's matching, the polynomial distance ratios, and the common mean bound give $\bar u_n(s_n)=\Phi_{n,s_n}(H_n) +O(\log H_n/H_n^{p_n-1})$. The available logarithmic interval from $s_n$ to $d_n$ is $O(H_n^{p_n})$ by the regular scale identity, since we have $\mu_{n,j}<r_{n,j}$, $\la_n\le C$, and the polynomial geometry. The flux error in \eqref{eq:integer-inner-flux} costs $O(H_n^{1-p_n})=o(1)$ over this interval. The linear potential is estimated absolutely by \cite[(6.9)]{ChenLiPartI}. Positivity of the additional nonlinear source then yields $A_n\le\Phi_{n,d_n}(H_n)+o(1)$. This is again \eqref{eq:integer-high-subtraction}, with $\Ga_n/H_n\to0$, a contradiction. Hence the first failing configuration has no member with unbounded height ratio.

\emph{Step 5. The group at scale $d_n$.} All heights in this group are now comparable to $\Ga_n$. If any member had a good radius, comparison at level $\eta$ would imply $c\Ga_n\le (1-\eta)\ga_{n,j}+O(\ga_{n,j}^{1-p_n})$ for every $\eta<1$, a contradiction as $\eta\uparrow1$. Therefore all the radii in this group are comparable to $d_n$ and their levels are bounded away from one. The means on the corresponding circles differ by $O(\Ga_n^{1-p_n})$ and the spatial logarithms differ by $O(1)$. As $p_n\ge3/2$ and $A_n\asymp\Ga_n$, we have
\[ \frac{\rd}{\rd s} \left(\frac{p_n}{2}A_ns^{p_n-1} +\frac{2-p_n}{2}s^{p_n}+2(p_n-1)\log s\right) \ge c\Ga_n^{p_n-1}\quad(s\asymp\Ga_n). \]
Hence $\ga_{n,j}=H_n+O(H_n^{1-p_n})$. The logarithmic limit and the Pohozaev identity in Step~3 of the proof of Lemma~\ref{lem:integer-subcritical-radii} now give $k^2=k$ if $d_n=o(|x_{n,i}|)$, and $k^2=s_0 k$ otherwise. The first case is impossible since $k\ge2$ there. Thus $|x_{n,i}|\asymp d_n$ and $k=s_0$. This proves \eqref{eq:integer-early-geometry}. As before, \cite[(6.44)]{ChenLiPartI} controls the disk about the origin. Choosing $r_{0,n}$ to be a sufficiently large fixed multiple of $d_n$ gives \eqref{eq:integer-initial-data} with $T_{0,n}\to\iy$, since $\mu_{n,j}=o(d_n)$. The comparison on the regular disks and the estimate near $0$ give $u_n\le CH_n$ in $B_{r_{0,n}}$.

\emph{Step 6. Proof of \eqref{eq:integer-early-exterior}.} Suppose that the asserted inequality fails. Applying Lemma~\ref{lem:integer-scalar-continuation} up to the first exterior radius $D_n$, we obtain on $\pa B_{D_n}$ a common value
\[ A_n=\Phi_{n,D_n}(H_n)+o(H_n),\qquad A_n\asymp H_n. \]
The neck value extends, up to $o(H_n)$, to each fixed rescaled comparison circle away from the selected centers. A comparison as in Lemma~\ref{lem:integer-scalar-continuation} gives $u_n\ge cH_n$ inside. Any radius $o(D_n)$ among the encountered regular profiles is good by the argument for the first exceptional radius at a regular point in the proof of Lemma~\ref{lem:integer-subcritical-radii}. For a comparable radius, a height $\ga_{n,j}\gg H_n$ would fit every fixed comparison level by the scale identity. In either case the core lower bound in the positive Green representation gives $A_n\le\Phi_{n,D_n}(\ga_{n,j})+o(H_n)+O(\ga_{n,j}^{1-p_n})$. Put $z_n=H_n/\ga_{n,j}$ and subtract the initial matching. The calculation in \eqref{eq:integer-high-subtraction} gives
\[
\begin{aligned}
 A_n\le{}&z_n^{p_n-1}A_n -\frac{2-p_n}{p_n}\ga_{n,j}(1-z_n^{p_n}) +\frac{4(p_n-1)}{p_n\ga_{n,j}^{p_n-1}}\log z_n+o(H_n).
\end{aligned}
\]
The last two displayed terms are nonpositive. Division by $A_n\asymp H_n$ excludes $z_n\to0$. Thus the heights are comparable. A smaller good radius would give the mean $(1-\eta)\ga_{n,j}+O(\ga_{n,j}^{1-p_n})$ at every fixed level $\eta<1$, contrary to this lower bound as $\eta\uparrow1$. Hence all encountered radii are comparable to $D_n$ and the comparison holds at a level uniformly below one. The positive mean for $H_n$ gives $\La_n+2s_0\log(1/D_n)\ge cH_n^{p_n}$. The derivative of $\Phi_{n,D_n}$, computed in the proof of Lemma~\ref{lem:integer-subcritical-radii}, is then at most $-c$ on these comparable heights since $p_n-1\ge1/2$. Subtracting the two mean identities up to $o(H_n)$ gives $\ga_{n,j}/H_n\to1$. The inner disk gives normalized source $4\pi s_0$ and logarithmic coefficient $2s_0$, while each of the $k\ge1$ additional regular bubbles contributes $4\pi$ and $2$, respectively. Continuation, regular comparison, and the filled hole make the remaining normalized source and primitive vanish. The same harmonic limit and \eqref{eq:rd-dilation} give $(s_0+k)^2=s_0(s_0+k)$, a contradiction. This proves \eqref{eq:integer-early-exterior} before scalar precision is used. A completed level above the initial one is now available, so Lemma~\ref{lem:integer-scalar-precision} applies.

To finish the argument, suppose that there is a further exception to \eqref{eq:integer-good-radius}. By Steps~1--5, it must correspond to a scale enclosing the preceding group. Denote this scale by $D_n$ and the corresponding height by $\Ga_n$. As in Step~5 of the preceding proof, $\Ga_n/H_n\to0$. We can take $H_n$ to be the actual maximum on $E_n$. Indeed, the local convergence on each regular disk, the radial comparison away from the maximum and \cite[(6.44)]{ChenLiPartI} show that this changes the height by at most $O(H_n^{1-p_n})$. On the intervening annulus this follows from $T_{0,n}\to+\iy$. The last assertion of \eqref{eq:integer-scalar-pohozaev} now gives
\[ Q_n(R_n)\ge\frac{8\pi s_0}{p_nH_n^{p_n-1}} -o(H_n^{1-3p_n}). \]
The corresponding mean differs from $\Phi_{n,R_n}(H_n)$ by $O(H_n^{1-p_n})=o(1)$. As above, the logarithmic interval up to $D_n$ has length $O(H_n^{p_n})$, so that the error in the flux contributes $o(1)$ and the linear logarithmic potential also tends to zero. Hence $A_n\le\Phi_{n,D_n}(H_n)+o(1)$, whereas the matching at $D_n$ gives $A_n=\Phi_{n,D_n}(\Ga_n)+o(1)$ and $A_n\asymp\Ga_n$. Equation \eqref{eq:integer-high-subtraction} is again a contradiction. All regular indices outside the retained set are therefore good.

If a singular profile with bounded parameter $c$ is selected initially, put $H_n=\ga_{n,0}$ and $r_{0,n}=a_n\mu_{n,0}$. Choose $a_n\to+\iy$ sufficiently slowly that $\log a_n=o(H_n^{p_n/2})$, $r_{0,n}=o(r_{n,0})$ and the normalized error on $B_{a_n}$ is at most one. Its far field $-2s_0\log|y|+O(1)$ and source $4\pi s_0$ give \eqref{eq:integer-initial-data}, with $T_{0,n}\to\iy$ and $T_{0,n}=o(H_n^{p_n})$. By \eqref{eq:rd-radii}, $r_{0,n}=o(|x_{n,j}|)$ for every regular index $j$. We use this initial value to continue the estimate for the mean up to the next separation radius. Lemma~\ref{lem:integer-scalar-precision} gives the same estimates for the source and its primitive. Repeating the argument at each larger separation radius excludes a second such group.

\emph{Step 7. Proof of \eqref{eq:integer-positive-level-masses}.} Finally choose $\eta_*$ strictly between the initial upper fraction and one, and choose a further fixed fraction between $\eta_*$ and one. Equation \eqref{eq:integer-early-exterior} and Lemma \ref{lem:integer-scalar-continuation} reach both fractions. Their logarithmic radial difference is $cH_n^{p_n}$, which proves $\rho_{n,*}/D_n\le e^{-cH_n^{p_n}}$. Apply \eqref{eq:integer-annular-estimates} between the auxiliary $R_n=r_{0,n}H_n^K$ and $\rho_{n,*}$. Its source and primitive are respectively bounded by
\[ CH_n^{1-p_n}e^{-cT_n(R_n)},\qquad CH_n^{2-2p_n}e^{-cT_n(R_n)}. \]
We can take $K$ sufficiently large that $e^{-cT_n(R_n)}=o(H_n^{-p_n})$, in view of $R_n/\rho_{n,*}\le H_n^Ke^{-cH_n^{p_n}}$. Thus \eqref{eq:integer-scalar-source} extends to the physical disk with the relative precision stated in \eqref{eq:integer-positive-level-masses}. The linear source and the subtraction of one in the primitive are smaller than every fixed power of $H_n^{-1}$ there, by the lower bound for $u_n$ and \cite[(6.45)]{ChenLiPartI}.
\end{proof}

\subsection{Multiplier decay at the critical exponent}

In particular we can prove the decay of $\la_n$ before comparing the heights at different blow-up points. We give the details, since in the case of an integer order the Pohozaev identity by itself no longer leads to a contradiction.

\begin{lemma}\label{lem:integer-multiplier-decay}
Assume that $m\ge1$ and $p_n\to2$. If $0$ is a blow-up point of \eqref{eq:introduction-local-problem}, then
\be\label{eq:integer-multiplier-decay} \la_n\to0. \ee
Here the orders at the other conical points on $\Sigma$ are arbitrary subject to \eqref{eq:orders}.
\end{lemma}

\begin{proof}
Suppose first that we have a singular bubble or a group of $s_0$ regular bubbles as in Lemma~\ref{lem:integer-early-configuration}. We choose two fixed levels above the initial one. Averaging the Green representation on the outer circle and retaining the integral over the inner disk, we obtain from \eqref{eq:integer-positive-level-masses} that
\[ \bar u_n(r)\ge cM_n+ \frac{4s_0}{p_nH_n^{p_n-1}}\log(1/r)-CH_n^{1-p_n}. \]
The relative $O(H_n^{-p_n})$ source error costs $O(H_n^{1-p_n})$, since the scale identity and $\la_n\le C$ give $\log(1/r)=O(H_n^{p_n})$. Subtracting \eqref{eq:integer-scalar-matching} gives
\be\label{eq:integer-central-positive-green} cM_nH_n^{p_n-1}+\frac{2-p_n}{2}H_n^{p_n} +2(p_n-1)\log H_n\le\La_n+C. \ee
Since $p_n-1\ge1/2$, this proves $\La_n\to\iy$.

Suppose now that all the radii satisfy \eqref{eq:integer-good-radius} and there is no singular bubble. For a contradiction, we may assume $\la_n\ge\la_*>0$ and hence $\La_n=O(1)$. The proof of \eqref{eq:multiplier-green-ordinary} for a regular bubble applies without change at $\al=m$. Combining it with \eqref{eq:integer-good-radius} and the scale identity as in \eqref{eq:integer-subcritical-good-inequality}, we get
\[ \log(1/r_{n,j})=o(\ga_{n,j}^{p_n}),\qquad M_n\ga_{n,j}^{p_n-1}\le C\log(1/r_{n,j}),\qquad \la_n\ga_{n,j}^{2(p_n-1)}|x_{n,j}|^{2m}\le C. \]

Choose a closest logarithmically isolated component of the regular centers and the origin. Let its diameter be $R_n$, put $L_n=\log(1/R_n)$, and let $J$ be its regular indices. Its internal distances are at least $R_nL_n^{-C}$, and its distance from every other local node, divided by $R_nL_n^B$, tends to infinity for every fixed $B$. This is the finite geometric construction in \eqref{eq:multiplier-group-geometry}. For $j\in J$, $\log(1/r_{n,j})=L_n+O(\log L_n)$.

We next repeat the argument of \eqref{eq:multiplier-tail-upper}--\eqref{eq:multiplier-complete-matching}. For the reader's convenience we indicate why the estimates remain uniform. Writing $p=p_n$, $\ga=\ga_{n,j}$ and $t=\log(r^2/\mu_{n,j}^2)$, we find
\[ \bar u_{n,j}(r)\le b(t):=\ga-\frac{2t}{p\ga^{p-1}}+C\ga^{1-p}, \qquad M_n\ga^{p-1}r_{n,j}^{3/2}\le CL_nr_{n,j}^{3/2}=o(1). \]
On a tail starting at a fixed level sufficiently close to one, $E_n'(t)=1-2(b(t)/\ga)^{p-1}\ge c$. For $T=\log(r_{n,j}^2/\mu_{n,j}^2)$ the regular scale identity gives $b(T)\ga^{p-1}\le CL_n$, hence $b(T)^p\le CL_n(L_n/\ga^p)^{p-1}=o(L_n)$. By the positive Green inequality,
\[ E_n(T)=\log(\la_n\ga^{2(p-1)}|x_{n,j}|^{2m}) -2\log(1/r_{n,j})+b(T)^p+O(1) \le-2L_n+o(L_n). \]
Integration of $(1+T-t)e^{E_n(t)}$ as in \eqref{eq:multiplier-tail-two-integrals} controls the source and its logarithmic moment without a length factor.

In applying \eqref{eq:multiplier-neck-path}--\eqref{eq:multiplier-boundary-remainders} we need two observations. First, \cite[Lemma~6.8]{ChenLiPartI} controls the remaining small disk about $0$, since another singular profile, even a nonradial one, is excluded by the selection. Second, choose $j_{\max}\in J$ such that $\Ga_n=\ga_{n,j_{\max}}=\max_{j\in J}\ga_{n,j}$. Then $M_n\Ga_n^{p_n-1}\le CL_n$, independently of the heights at all other blow-up points. The mean $A_{n,\Ga}=\bar u_{n,j_{\max}}(r_{n,j_{\max}})$ satisfies
\[ A_{n,\Ga}^{p_n}\le C L_n(L_n/\Ga_n^{p_n})^{p_n-1}=o(L_n). \]
As in \eqref{eq:multiplier-neck-path}, one can join the separation circles by paths in $B_{R_nL_n^6}$ about the group satisfying $\int|\rd x|/\dist(x,Z_n)=O(\log L_n)$, where $Z_n$ is the finite set of nodes. The gradient estimate and \cite[(6.44)]{ChenLiPartI} give $u_n^{p_n}=o(L_n)$ outside the selected disks in this region. The weight ratios are polynomial in $L_n$, so its normalized source and primitive, with one logarithmic kernel, are bounded by $L_n^Ce^{-2L_n+o(L_n)}$. Set $k_n=\ga_{n,j_{\min}}=\min_{j\in J}\ga_{n,j}$ and $A_{n,k}=\bar u_{n,j_{\min}}(r_{n,j_{\min}})$. The exact circular Green average gives
\[ |A_{n,\Ga}-A_{n,k}|k_n^{p_n-1} \le C\log L_n+CM_nk_n^{p_n-1}L_n^{-6}+o(1). \]
The right-hand sides of the two matching identities differ by $O(\log L_n)$, and the contribution of the disk centered at the highest bubble gives $A_{n,\Ga}\Ga_n^{p_n-1}\ge cL_n$. Subtracting as in \eqref{eq:multiplier-synchronization-inequality} yields $1-(k_n/\Ga_n)^{p_n-1}\le C\log L_n/L_n$. Thus the heights synchronize before the common normalization.

On radius $s_n=R_nL_n$, normalize by $p_n\Ga_n^{p_n-1}/2$. The $k=|J|$ cores give total source $4\pi k$ and total primitive $2\pi k$ in the two normalizations. The relative multipole error is $O(L_n^{-1})$, the exterior field after multiplication by $s_n$ is at most $CL_n^{2-B}$ for each fixed $B$, and the diffuse field is exponentially small. The normalized quadratic bulk term is $O(L_n^2s_n)=o(1)$ by H\"older's inequality with exponent four. On the circle the quadratic boundary term is $O(L_n^C e^{\La_n-2L_n+o(L_n)})=o(1)$ by the pointwise buffer estimate and $\la_n \Ga_n^{2(p_n-1)}|x_{n,j_{\max}}|^{2m}\le C$. The weight derivative in the primitive volume is $2m+o(1)$ at a visible origin and $o(1)$ away from it. Thus \eqref{eq:rd-dilation} gives $4\pi k^2=4\pi k$ away from the origin and $4\pi k^2=4\pi s_0 k$ at it. The component has at least two nodes, so the first alternative is impossible. The second gives $k=s_0$.

We claim that all mutual distances in this group, including those to the origin, are comparable to $R_n$. Otherwise there would be a proper subgroup of diameter $s_n'=o(R_n)$ with distance $D_n'\gg s_n'$ from its complement. Applying the same identity at a radius $s_n'\ll\tau_n\ll D_n'$, the errors due to the other members of the group and to the exterior field are
\[ O(\tau_n/D_n')+\frac{CL_n\tau_n}{R_nL_n^6}=o(1). \]
The diffuse and linear errors have the preceding bounds. Thus \eqref{eq:rd-dilation} gives $k'^2=k'$, $k'\ge2$, away from the origin, or $k'^2=s_0 k'$, $1\le k'<s_0$, at it. Both are impossible, so finite refinement excludes smaller distance scales.

Put $A_n=A_{n,\Ga}$. We now use the positivity of the global Green function a second time, retaining the contributions of all $s_0$ bubbles in $J$. By the comparability just proved, each averaged logarithmic kernel is bounded below by $L_n/(2\pi)-C$. After multiplication by $p_n\Ga_n^{p_n-1}/2$, the errors in the individual masses contribute $O(L_n\Ga_n^{-p_n})=o(1)$. Since $\ga_{n,j}\le \Ga_n$, we obtain
\be\label{eq:integer-all-good-green} \frac{p_n}{2}A_n\Ga_n^{p_n-1} \ge2L_n\sum_{j\in J} \left(\frac{\Ga_n}{\ga_{n,j}}\right)^{p_n-1}-C \ge2s_0 L_n-C. \ee
The comparable distances improve the complete matching equation at $j_{\max}$ to
\be\label{eq:integer-all-good-matching} \frac{p_n}{2}A_n\Ga_n^{p_n-1} +\frac{2-p_n}{2}\Ga_n^{p_n}+2(p_n-1)\log \Ga_n =\La_n+2s_0 L_n+O(1). \ee
Subtracting \eqref{eq:integer-all-good-green} yields $2(p_n-1)\log \Ga_n\le\La_n+C$, which contradicts $\La_n=O(1)$ and $\Ga_n\to\iy$.

Notice that this proof uses only \cite[Lemma~6.1]{ChenLiPartI} and the properties of the Green function on the fixed coordinate disk to estimate the contribution from the rest of $\Sigma$.
\end{proof}

\subsection{Integer orders at logarithmic scales}

From now on $p_n\to2$. By Lemma~\ref{lem:integer-multiplier-decay} we have $\La_n=\log(1/\la_n)\to+\iy$. We first consider a group of regular bubble centers which are much closer to $0$ than any power of $\la_n$. At this stage we have no estimate for the ratio of the heights at different blow-up points.

\begin{lemma}\label{lem:integer-endpoint-preliminary}
Suppose that $0$ is a conical point of order $m\ge1$ and that neither a singular bubble nor the group in Lemma~\ref{lem:integer-early-configuration} has been selected at $0$. Let $J$ be a nonempty set of regular centers satisfying \eqref{eq:integer-good-radius}, and put
\[ d_n=\operatorname{diam}\bigl(\{0\}\cup\{x_{n,j}:j\in J\}\bigr),\qquad L_n=\log(1/d_n). \]

Denote by $D_n^{\rm ext}$ the distance from this set to the remaining centers, taking it equal to a fixed chart radius if there are no such centers. Assume that, for some $C>0$,
\be\label{eq:integer-endpoint-hypotheses}
\begin{gathered}
 \La_n=o(L_n),\qquad \min\left\{\min_{j\in J}|x_{n,j}|,\min_{\substack{i,j\in J\\i\ne j}}|x_{n,i}-x_{n,j}|\right\}\ge d_nL_n^{-C},\\
 \frac{D_n^{\rm ext}}{d_nL_n^B}\to\iy \quad\hbox{for each fixed }B>0.
\end{gathered}
\ee
Then $\#J=s_0$ and
\be\label{eq:integer-endpoint-comparable} |x_{n,j}|\asymp|x_{n,i}-x_{n,j}|\asymp r_{n,j}\asymp d_n \quad(i,j\in J,\ i\ne j). \ee
Moreover, if we set
\be\label{eq:integer-endpoint-height} H_n^{1-p_n}=\frac{1}{s_0}\sum_{j\in J}\ga_{n,j}^{1-p_n},\qquad E_n=\bigcup_{j\in J}D_{n,j},\qquad \rho_n=C_0d_n,\qquad a_n=\bar u_n(\rho_n), \ee
where $D_{n,j}$ is given by \eqref{eq:physical-core-disks} and $C_0$ is a sufficiently large fixed constant, then
\be\label{eq:integer-endpoint-inner-anchor} \frac{p_n}{2}a_nH_n^{p_n-1} +\frac{2-p_n}{2}H_n^{p_n} +2(p_n-1)\log H_n =\La_n+2s_0 L_n+O(1), \ee
\be\label{eq:integer-endpoint-green} cM_nH_n^{p_n-1} +\frac{2-p_n}{2}H_n^{p_n}+2(p_n-1)\log H_n \le\La_n+C, \ee
and, with $Q_n$ as in \eqref{eq:integer-local-integrals},
\be\label{eq:integer-endpoint-sharp-source}
\begin{gathered}
 Q_n(\rho_n)=\frac{8\pi s_0}{p_nH_n^{p_n-1}} +O(H_n^{1-2p_n}),\\
 \int_{E_n}\SR_n =\frac{8\pi s_0}{p_nH_n^{p_n-1}} +O(H_n^{1-2p_n}),\qquad \int_{B_{\rho_n}}\PR_n =\frac{8\pi s_0}{p_n^2H_n^{2(p_n-1)}}(1+o(1)).
\end{gathered}
\ee
In particular, $\log H_n=O(\La_n)=o(L_n)$ and $L_n=o(H_n^{p_n})$.
\end{lemma}

\begin{proof}
\emph{Step 1. Estimates on each regular disk.} We claim that, for every $j\in J$,
\be\label{eq:integer-endpoint-ordinary-bounds}
\begin{gathered}
 L_n=o(\ga_{n,j}^{p_n}),\qquad M_n\ga_{n,j}^{p_n-1}\le CL_n,\qquad (2-p_n)\ga_{n,j}^{p_n}+\log\ga_{n,j}\le CL_n,\\
 \la_n\ga_{n,j}^{p_n}|x_{n,j}|^{2m}\le C.
\end{gathered}
\ee
Indeed, since $0$ enters the definition of every $r_{n,j}$, \eqref{eq:integer-endpoint-hypotheses} implies that $\log(1/r_{n,j})$ and $\log(1/|x_{n,j}|)$ are both equal to $L_n+O(\log L_n)$. Using \eqref{eq:integer-good-radius} in the definition of the scale and applying the Green representation with the contribution of the $j$-th bubble retained, we get, respectively,
\[
\begin{aligned}
 \La_n+2m\log(1/|x_{n,j}|)+2\log(1/r_{n,j}) &\le \frac{2-p_n}{2}\ga_{n,j}^{p_n} +2(p_n-1)\log\ga_{n,j}+o(\ga_{n,j}^{p_n}),\\
 \frac{2-p_n}{2}\ga_{n,j}^{p_n} +2(p_n-1)\log\ga_{n,j}+cM_n\ga_{n,j}^{p_n-1} &\le\La_n+2m\log(1/|x_{n,j}|)+C .
\end{aligned}
\]
Subtracting, we obtain $2\log(1/r_{n,j})=o(\ga_{n,j}^{p_n})$. On the other hand, the second inequality, together with $\La_n=o(L_n)$ and $p_n-1\ge1/2$, gives
\[ M_n\ga_{n,j}^{p_n-1}+(2-p_n)\ga_{n,j}^{p_n}+\log\ga_{n,j} \le CL_n . \]
Finally
\[ p_n\log\ga_{n,j} \le2(p_n-1)\log\ga_{n,j}+\frac{2-p_n}{2}\ga_{n,j}^{p_n} \le\La_n+2m\log(1/|x_{n,j}|)+C. \]
This proves \eqref{eq:integer-endpoint-ordinary-bounds}.

We next apply the argument of \eqref{eq:multiplier-tail-upper}--\eqref{eq:multiplier-tail-two-integrals}. For clarity, write $\ga=\ga_{n,j}$, $p=p_n$, $t=\log(r^2/\mu_{n,j}^2)$ and $T=\log(r_{n,j}^2/\mu_{n,j}^2)$. By \eqref{eq:integer-endpoint-ordinary-bounds} the contribution of the linear term to the mean, multiplied by $\ga^{p-1}$, is bounded by $CM_n\ga^{p-1}r_{n,j}^{3/2}=o(1)$. The error $O(\ga^{1-2p})$ in the initial flux gives an error of order $\ga^{1-p}$ in the mean, since $T=O(\ga^p)$. Consequently, beyond a fixed level sufficiently close to one, $u_n^p\le b(t)^p+C$, where
\[ b(t)=\ga-\frac{2t}{p\ga^{p-1}}+C\ga^{1-p},\qquad E(t)=t-\ga^p+b(t)^p. \]

By the two inequalities above,
\[ b(T)\ga^{p-1}\le CL_n,\qquad E(T)\le-2\log(1/r_{n,j})+b(T)^p+C. \]
Since $L_n=o(\ga^p)$, we have $b(T)^p=O(L_n(L_n/\ga^p)^{p-1})=o(L_n)$. Also $E'(t)=1-2(b(t)/\ga)^{p-1}\ge c>0$ on the interval under consideration. Thus, denoting its left endpoint by $t_0$, we obtain
\be\label{eq:integer-endpoint-ordinary-tail} \int_{t_0}^{T}(1+T-t)e^{E(t)}\,\rd t \le Ce^{-2L_n+o(L_n)}. \ee
This bounds the integrals of the source and of the primitive as well as the logarithmic moment of the source, with the normalizations in \eqref{eq:multiplier-tail-two-integrals}. Integrating the mean equation up to $r_{n,j}$ and writing $A_{n,j}=\bar u_{n,j}(r_{n,j})$, we deduce that
\be\label{eq:integer-endpoint-ordinary-matching}
\begin{aligned}
 &\frac{p_n}{2}A_{n,j}\ga_{n,j}^{p_n-1} +\frac{2-p_n}{2}\ga_{n,j}^{p_n} +2(p_n-1)\log\ga_{n,j}\\
 &\quad=\La_n+2\log(1/r_{n,j}) +2m\log(1/|x_{n,j}|)+O(1).
\end{aligned}
\ee

\emph{Step 2. Comparison of the heights.} Put $\Ga_n=\max_{j\in J}\ga_{n,j}$ and $k_n=\min_{j\in J}\ga_{n,j}$, and denote the corresponding means by $A_{n,\Ga}$ and $A_{n,k}$. For the first of these means, the contribution of its own bubble in the Green representation gives the lower bound below, while \eqref{eq:integer-endpoint-ordinary-matching} and $L_n=o(\Ga_n^{p_n})$ give the upper bounds,
\[ cL_n\le A_{n,\Ga}\Ga_n^{p_n-1}\le CL_n,\qquad A_{n,\Ga}^{p_n}=o(L_n). \]
Fix $B>3$. By \eqref{eq:integer-endpoint-hypotheses}, we can join the separation circles in $B_{d_nL_n^B}$ by paths along which the integral of the reciprocal of the distance to the nearest center or to $0$ is $O(\log L_n)$. It follows from \cite[(6.43)]{ChenLiPartI} that the variation of $u_n^{p_n}$ on these paths is $O(\log L_n)$. Near $0$ we use \cite[Lemma~6.8]{ChenLiPartI}, since an additional profile, possibly nonradial, would contradict the hypothesis at $0$. Hence $u_n^{p_n}=o(L_n)$ outside the regular disks in $B_{d_nL_n^B}$. By \eqref{eq:integer-endpoint-ordinary-bounds} the normalized density there is bounded by $L_n^Ce^{o(L_n)}$. Its integral and logarithmic moments are exponentially small in view of the area bound $Cd_n^2L_n^{2B}$.

We claim that
\[ |A_{n,\Ga}-A_{n,k}|k_n^{p_n-1}\le C\log L_n. \]
Indeed, the total source on the regular disks is $O(k_n^{1-p_n})$ by Step~1, and the logarithmic kernels averaged on the two circles differ by $O(\log L_n)$ there. Outside $B_{d_nL_n^B}$ the difference contributes at most $CM_nk_n^{p_n-1}L_n^{-B}=o(1)$ after normalization. Subtracting the two identities in \eqref{eq:integer-endpoint-ordinary-matching}, we therefore obtain
\be\label{eq:integer-endpoint-synchronization}
\begin{aligned}
 &\frac{p_n}{2}A_{n,\Ga} (\Ga_n^{p_n-1}-k_n^{p_n-1}) +\frac{2-p_n}{2}(\Ga_n^{p_n}-k_n^{p_n})\\
 &\hspace{35mm}+2(p_n-1)\log(\Ga_n/k_n)\le C\log L_n.
\end{aligned}
\ee
Since all three terms on the left hand side are nonnegative and $A_{n,\Ga}\Ga_n^{p_n-1}\ge cL_n$, it follows that
\[ 1-(k_n/\Ga_n)^{p_n-1}\le C\frac{\log L_n}{L_n}, \qquad (2-p_n)(\Ga_n^{p_n}-k_n^{p_n})\le C\log L_n. \]
In particular, $\ga_{n,j}/\Ga_n\to1$ uniformly for $j\in J$.

\emph{Step 3. Proof of \eqref{eq:integer-endpoint-comparable}.} We apply \eqref{eq:neck-pohozaev-identity} on $B_{d_nL_n}$ with $c_n=(p_n/2)\Ga_n^{p_n-1}$. By Steps~1 and~2, the integrals of the normalized source and primitive tend to $4\pi k$ and $2\pi k$, respectively, where $k=\#J$. On the boundary, replacing the interior bubbles by their total mass at the origin gives an error of order $L_n^{-1}$ in the rescaled gradient. The contribution from outside $B_{d_nL_n^B}$ is bounded by $CM_n\Ga_n^{p_n-1}L_n^{1-B}=o(1)$. The contribution from the intervening region is exponentially small by Step~2. Finally the volume and boundary terms involving the linear coefficient are bounded by $CL_n^3d_n$ and $L_n^Ce^{\La_n-2L_n+o(L_n)}$, respectively. Passing to the limit we get $k^2=s_0 k$, whence $k=s_0$.

Suppose now that some distance in \eqref{eq:integer-endpoint-comparable} is $o(d_n)$. By passing to a subsequence and grouping together points at distance $o(d_n)$, we find a proper subgroup with at least two points, of diameter $s_n'=o(d_n)$ and distance $D_n'\gg s_n'$ from its complement. Choose $s_n'\ll\tau_n\ll D_n'$, and apply the same identity on a disk of radius $\tau_n$, centered at $0$ if the subgroup contains $0$, and at one of its members otherwise. The errors in the rescaled gradient due to the other bubbles of $J$ and to the exterior of $B_{d_nL_n^B}$ are bounded by $C\tau_n/D_n'$ and $CL_n\tau_n/(d_nL_n^B)$, respectively. The other errors tend to zero as above. Thus the number $k'$ of regular bubbles in this subgroup satisfies either $(k')^2=k'$ with $k'\ge2$, or $(k')^2=s_0 k'$ with $1\le k'<s_0$. This contradiction proves \eqref{eq:integer-endpoint-comparable}.

The logarithms of the distances now differ by $O(1)$, and the same holds for the averaged kernels in Step~2. Repeating the proof of \eqref{eq:integer-endpoint-synchronization} with $C$ in place of $C\log L_n$ gives $1-(k_n/\Ga_n)^{p_n-1}=O(L_n^{-1})$. Since $k_n\le H_n\le \Ga_n$, we obtain, in view of \eqref{eq:integer-endpoint-ordinary-bounds},
\be\label{eq:integer-endpoint-strong-synchronization} \ga_{n,j}/H_n=1+O(L_n^{-1}),\qquad (2-p_n)H_n^{p_n}\le CL_n. \ee

\emph{Step 4. Proof of \eqref{eq:integer-endpoint-inner-anchor}.} In order to add the identities in \eqref{eq:integer-endpoint-ordinary-matching} with the correct coefficients, let
\[ \omega_{n,j}=\frac{\ga_{n,j}^{1-p_n}}{\sum_{i\in J}\ga_{n,i}^{1-p_n}},\qquad \mathcal D_n=\sum_{j\in J}\omega_{n,j}\log(s_0\omega_{n,j}). \]

By the definition of $H_n$ and the power mean inequality,
\[ \sum_{j\in J}\omega_{n,j}\log\ga_{n,j} =\log H_n-\frac{\mathcal D_n}{p_n-1},\qquad \frac{1}{s_0}\sum_{j\in J}\ga_{n,j}\ge H_n. \]
Applying the comparison of the means in Step~2 to $\pa B_{\rho_n}$, we also have $|A_{n,j}-a_n|=O(H_n^{1-p_n})$. Multiplying \eqref{eq:integer-endpoint-ordinary-matching} by $\omega_{n,j}$ and summing over $J$, we obtain
\be\label{eq:integer-endpoint-entropy-anchor}
\begin{aligned}
 \frac{p_n}{2}a_nH_n^{p_n-1} +\frac{2-p_n}{2}H_n^{p_n-1} \frac{1}{s_0}\sum_{j\in J}\ga_{n,j} +2(p_n-1)\log H_n-2\mathcal D_n =\La_n+2s_0 L_n+O(1).
\end{aligned}
\ee
To estimate the difference between the two means, put $e_j=\ga_{n,j}/H_n-1$. By \eqref{eq:integer-endpoint-strong-synchronization}, $|e_j|\le C/L_n$. Expanding $s_0^{-1}\sum_j(1+e_j)^{1-p_n}=1$ gives
\[ \frac{p_n-1}{s_0}\sum_j e_j=O(L_n^{-2}). \]
Likewise $\omega_{n,j}=s_0^{-1}+O(L_n^{-1})$, and the first order terms in the expansion of $\mathcal D_n$ sum to zero since $\sum_j\omega_{n,j}=1$. Consequently,
\[ \mathcal D_n=O(L_n^{-2}),\qquad s_0^{-1}\sum_{j\in J}\ga_{n,j}-H_n=O(H_nL_n^{-2}). \]
Thus replacing the arithmetic mean in \eqref{eq:integer-endpoint-entropy-anchor} by $H_n$ produces an error of order $(2-p_n)H_n^{p_n}L_n^{-2}=o(1)$, as desired.

\emph{Step 5. Proof of \eqref{eq:integer-endpoint-green} and \eqref{eq:integer-endpoint-sharp-source}.} By Step~3 the sum of the errors in the masses of the $s_0$ cores is $O(H_n^{1-2p_n})$. Averaging the Green representation over $\pa B_{\rho_n}$, retaining these cores in the logarithmic part and using the positive lower bound of the Green function, we get
\[ \frac{p_n}{2}a_nH_n^{p_n-1} \ge 2s_0 L_n+cM_nH_n^{p_n-1}-C. \]
Here the error due to the logarithmic kernel is $O(L_nH_n^{-p_n})=o(1)$. Combining this inequality with \eqref{eq:integer-endpoint-inner-anchor} yields \eqref{eq:integer-endpoint-green}. In particular, $\log H_n=O(\La_n)=o(L_n)$ and $\la_nH_n^{p_n}\le C$. Thus the remainder in \eqref{eq:integer-endpoint-ordinary-tail} is smaller than every fixed inverse power of $H_n$. Moreover,
\[ H_n^{2p_n-1}\int_{B_{\rho_n}}|x|^{2m}h_nu_n \le C(M_nH_n^{p_n-1})H_n^{p_n}d_n^{2m+3/2} \le C L_ne^{\La_n}d_n^{3/2}=o(1). \]
Adding the contributions of the cores and recalling the definition of $H_n$ gives the two source estimates in \eqref{eq:integer-endpoint-sharp-source}. For the primitive it suffices to use
\[ \sum_{j\in J}\ga_{n,j}^{-2(p_n-1)} =s_0 H_n^{-2(p_n-1)}(1+O(L_n^{-2})), \]
which follows by expanding $\sum_{j\in J}\omega_{n,j}^2$ as in Step~4.
\end{proof}

\begin{lemma}\label{lem:integer-endpoint-exterior}
Under the assumptions of Lemma~\ref{lem:integer-endpoint-preliminary}, let $R_n\ge\rho_n$ be such that $B_{2R_n}$ contains no regular center outside $J$ and that $\ell_n=\log(1/R_n)\ge c_0\La_n$ for some fixed $c_0>0$. Then
\be\label{eq:integer-endpoint-exterior-matching} \frac{p_n}{2}\bar u_n(R_n)H_n^{p_n-1} +\frac{2-p_n}{2}H_n^{p_n}+2(p_n-1)\log H_n =\La_n+2s_0\ell_n+O(1). \ee
Moreover, on $A_n=B_{R_n}\setminus B_{\rho_n}$ we have
\[ H_n^{p_n-1}\int_{A_n}\left(1+\log\frac{R_n}{|x|}\right)\SR_n +H_n^{2(p_n-1)}\int_{A_n}\PR_n\le Ce^{-2s_0\ell_n+o(\ell_n)}. \]

If $R_n\le\la_n$, then $Q_n(R_n)=8\pi s_0/(p_nH_n^{p_n-1})+O(H_n^{1-2p_n})$.
\end{lemma}

\begin{proof}
Integrating \eqref{eq:integer-local-integrals} from $\rho_n$ to $r\le R_n$, we first discard the nonnegative source in the annulus. In view of \eqref{eq:integer-endpoint-inner-anchor} and \eqref{eq:integer-endpoint-sharp-source}, we obtain
\[
\begin{aligned}
 0<\bar u_n(r)\le b_n(r) :=\frac{2}{p_nH_n^{p_n-1}} \Bigl(&\La_n-\frac{2-p_n}{2}H_n^{p_n} -2(p_n-1)\log H_n\\
       &+2s_0\log(1/r)+C\Bigr).
\end{aligned}
\]
Indeed, after multiplication by $H_n^{p_n-1}$, the error due to the linear term is at most $CM_nH_n^{p_n-1}R_n^{2m+3/2}=o(1)$, and that due to the initial flux is $O(L_nH_n^{-p_n})=o(1)$. By Lemma~\ref{lem:integer-endpoint-preliminary}, $b_n/H_n=o(1)$ uniformly. Moreover, \cite[(6.43)]{ChenLiPartI} gives $u_n^{p_n}\le b_n^{p_n}+C$ on $\pa B_r$. Setting
\[ T=\log(\la_nH_n^{2(p_n-1)}e^{H_n^{p_n}}r^{2s_0}),\qquad E(T)=T-H_n^{p_n}+b_n(r(T))^{p_n}, \]
we see that $\rd b_n/\rd T=-2/(p_nH_n^{p_n-1})$ and hence
\[ E'(T)=1-2(b_n/H_n)^{p_n-1}\ge\tfrac12,\qquad E(T(R_n))\le-2s_0\ell_n+o(\ell_n). \]
For the second inequality we have used $\log(\la_nH_n^{2(p_n-1)})\le C$ and $b_n(R_n)^{p_n}/\ell_n\le C(\ell_n/H_n^{p_n})^{p_n-1}=o(1)$. Integrating, we get
\[ \int_{T(\rho_n)}^{T(R_n)}(1+T(R_n)-T)e^{E(T)}\,\rd T \le Ce^{-2s_0\ell_n+o(\ell_n)}. \]
Since $\rd T=2s_0\,\rd r/r$ and $u_n/H_n=o(1)$, it follows that
\[
\begin{aligned}
 &H_n^{p_n-1}\int_{A_n}\left(1+\log\frac{R_n}{|x|}\right)\SR_n +H_n^{2(p_n-1)}\int_{A_n}\PR_n\\
 &\qquad\le C\int_{T(\rho_n)}^{T(R_n)} (1+T(R_n)-T)e^{E(T)}\,\rd T \le Ce^{-2s_0\ell_n+o(\ell_n)}.
\end{aligned}
\]
Returning to the equation for the circular mean, we may now estimate the nonlinear term over the annulus by the first integral on the left hand side. Therefore
\[ \bar u_n(R_n)=a_n-\frac{4s_0}{p_nH_n^{p_n-1}}\log(R_n/\rho_n) +O(H_n^{1-p_n}). \]
Inserting \eqref{eq:integer-endpoint-inner-anchor} and using $\log(1/\rho_n)=L_n+O(1)$, we obtain \eqref{eq:integer-endpoint-exterior-matching}. Finally, if $R_n\le\la_n$, then $e^{-2s_0\ell_n+o(\ell_n)}=O(H_n^{-p_n})$ since $\la_nH_n^{p_n}\le C$. In addition,
\[ H_n^{2p_n-1}\int_{B_{R_n}}|x|^{2m}h_nu_n \le C\La_n e^{\La_n}R_n^{2m+3/2}=o(1). \]
Together with \eqref{eq:integer-endpoint-sharp-source}, these estimates imply the last assertion.
\end{proof}

\begin{lemma}\label{lem:integer-effective-separation}
After replacing, if necessary, $s_0$ regular bubbles by a single center at $0$, let $s_n$ denote the least distance between distinct remaining centers, including $0$ even if no bubble is centered there. We take $s_n$ equal to a fixed chart radius if there is only one center. The replacement can be made so that
\be\label{eq:integer-effective-geometric-rate} \log(1/s_n)\le C\La_n. \ee
In the case of a replacement the height $H_n$ and the union $E_n$ of the original disks are given by \eqref{eq:integer-endpoint-height}, and \eqref{eq:integer-endpoint-inner-anchor} and \eqref{eq:integer-endpoint-sharp-source} hold.
\end{lemma}

\begin{proof}
Suppose by contradiction that $\La_n=o(\log(1/s_n))$. Starting with two centers realizing $s_n$, we choose a group as in \eqref{eq:neck-contrary-group}. We first observe that it must contain $0$. In fact, otherwise $|x_{n,j}|$ is much larger than the diameter of the group and varies by a factor $1+o(1)$ within it. In Step~1 of the proof of Lemma~\ref{lem:integer-endpoint-preliminary} we then keep $2m\log(1/|x_{n,j}|)$ in the matching formula. This term is $O(\log(1/s_n))$ and cancels up to $o(1)$ in comparing the heights. The Green inequality for each bubble gives $M_n\ga_{n,j}^{p_n-1}\le C\log(1/s_n)$. Thus Steps~2 and~3 of the same proof apply, with the weight having vanishing relative oscillation on the disk used for the Pohozaev identity. We obtain $k^2=k$ for $k\ge2$, a contradiction.

If there is as yet no bubble assigned to $0$, this group satisfies \eqref{eq:integer-endpoint-hypotheses}. By Lemma~\ref{lem:integer-endpoint-preliminary} we may replace its $s_0$ regular centers by $0$, keeping $E_n$ and assigning to $0$ the height $H_n$.

We are left to show that a group as above cannot contain $0$ once it has been assigned weight $s_0$. Let $H_n$ be the corresponding height. In the case of Lemma~\ref{lem:integer-early-configuration} we use \eqref{eq:integer-scalar-source} and \eqref{eq:integer-scalar-matching}. For the group just considered we use \eqref{eq:integer-endpoint-green}, \eqref{eq:integer-endpoint-sharp-source} and \eqref{eq:integer-endpoint-exterior-matching}. In either case, up to a fixed fraction of the distance to the nearest remaining regular center, the Green representation and the mean equation give
\be\label{eq:integer-central-mean-upper}
\begin{aligned}
 &cM_nH_n^{p_n-1}+\frac{2-p_n}{2}H_n^{p_n} +2(p_n-1)\log H_n\le\La_n+C,\\
 &\bar u_n(R)\le -\frac{2-p_n}{p_n}H_n+CM_nR^{3/2}\\
 &\qquad+\frac{2}{p_nH_n^{p_n-1}} \bigl(\La_n+2s_0\log(1/R)-2(p_n-1)\log H_n +O(1+\log H_n)\bigr).
\end{aligned}
\ee
In particular $\log H_n=O(\La_n)$. Denote by $R$ one fourth of the distance to the nearest remaining regular center. Starting at a fixed level sufficiently close to one in the first case, and at $C_0d_n$ of Lemma~\ref{lem:integer-endpoint-preliminary} in the second case, the proof of Lemma~\ref{lem:integer-endpoint-exterior} gives
\be\label{eq:integer-central-full-mass} \int_{B_R}\SR_n\le CH_n^{1-p_n},\qquad \int_{B_R}\PR_n\le CH_n^{-2(p_n-1)} \quad\hbox{if }\La_n=o(\log(1/R)). \ee
Indeed, $\log(1/R)=o(H_n^{p_n})$ by the exterior radius estimate in the first case and by $L_n=o(H_n^{p_n})$ at the time of replacement in the second. The extra $O(\log H_n)$ in \eqref{eq:integer-central-mean-upper} is $o(\log(1/R))$, and the derivative of $E$ in the preceding proof is still bounded below by a positive constant by our choice of the initial level.

For simplicity, we omit the index $n$. Let $d$ be the diameter of the group now under consideration and $L=\log(1/d)$. Thus $\log(1/R)=L+O(\log L)$. Let $k$ be the smallest of the regular heights in this group, and let $a$ be the mean on the corresponding separation circle. By \eqref{eq:integer-endpoint-ordinary-matching},
\[ \frac p2ak^{p-1}+\frac{2-p}{2}k^p+2(p-1)\log k =\La+2s_0 L+O(\log L). \]
The contribution of this bubble to the Green representation gives $ak^{p-1}\ge cL$. Retaining also the source at $0$ yields
\[ \frac p2ak^{p-1} \ge2L\bigl(1+s_0(k/H)^{p-1}(1-o(1))\bigr)-o(L). \]
Comparing with the preceding identity, we first get $(k/H)^{p-1}=O(1)$. Since $\La=o(L)$ and both remaining terms on the left hand side of that identity are nonnegative, we deduce that
\be\label{eq:integer-central-height-gap} \vartheta=(k/H)^{p-1}\le(s_0-1)/s_0+o(1). \ee

On the other hand, the source in $B_R$ is $O(H^{1-p})=O(k^{1-p})$ by \eqref{eq:integer-central-full-mass}. We compare $a$ and $\bar u_n(R)$ as in Step~2 of the proof of Lemma~\ref{lem:integer-endpoint-preliminary}. Indeed, at the largest regular height $\Ga$ the mean satisfies $A_{\Ga}^p=o(L)$. Thus $u_n^p=o(L)$ away from the regular disks and $B_R$ in the disk of radius $dL^B$. Since $\la \Ga^{2(p-1)}|x|^{2m}\le L^C$ there, the normalized contribution of this part to both means is exponentially small. Averaging the logarithmic kernels, we obtain
\[ |a-\bar u_n(R)|k^{p-1}\le C\log L. \]
Substituting \eqref{eq:integer-central-mean-upper} and eliminating $\La+2s_0 L$ by the matching identity for $k$, we obtain, with $z=k/H$,
\[ a\le \vartheta a-\frac{2-p}{p}H(1-z^p) +\frac{4(p-1)}{pH^{p-1}}\log z +o(L/k^{p-1}). \]
Here we have used $\log H=O(\La)=o(L)$ and the boundedness of $\vartheta$. By \eqref{eq:integer-central-height-gap}, $z$ is bounded away from one on the left. Hence the second and third terms on the right hand side are nonpositive. This implies $(1-\vartheta)ak^{p-1}\le o(L)$, contradicting $ak^{p-1}\ge cL$.

Applying the argument to the remaining centers after a replacement, we see that no further group containing $0$ is possible. Since a group away from $0$ has already been excluded, \eqref{eq:integer-effective-geometric-rate} follows.
\end{proof}

Our next aim is to control the exponential outside the disks on which we have computed the masses. A group as in Lemma~\ref{lem:integer-endpoint-preliminary} requires some care, since the disk used for comparison of the means is larger than the union of the original disks.

\begin{lemma}\label{lem:integer-weighted-cover}
Let $I$ index the centers obtained in Lemma~\ref{lem:integer-effective-separation}. For a single bubble we retain $x_{n,j}$ and $\ga_{n,j}$ and put $w_j=s_j$. For a group of $s_0$ regular bubbles represented by one center at $0$, we use the index $*$ and put $x_{n,*}=0$, $\ga_{n,*}=H_n$ and $w_*=s_0$. Denote the disks belonging to $j$ by $D_{n,\ell}=B_{\rho_{n,\ell}}(\zeta_{n,\ell})$, $\ell\in P_j$, where the $P_j$ are pairwise disjoint, and set
\[ E_{n,j}=\bigcup_{\ell\in P_j}D_{n,\ell},\qquad \mathcal C_n=\bigcup_{j\in I}E_{n,j},\qquad P=\bigcup_{j\in I}P_j, \]
For each individual regular disk we have $\zeta_{n,\ell}=x_{n,\ell}$ and $\rho_{n,\ell}=r_{n,\ell}^{(\eta_0)}$. For a singular bubble or a group given by Lemma~\ref{lem:integer-early-configuration} we use the single disk of \eqref{eq:integer-positive-level-core} with $\zeta_{n,\ell}=0$, $\rho_{n,\ell}=\rho_{n,*}$ and masses given by \eqref{eq:integer-positive-level-masses}. For a group as in Lemma~\ref{lem:integer-endpoint-preliminary} we keep the individual regular disks. Then, for every $\tau>0$, we can choose the fixed levels sufficiently close to one so that
\be\label{eq:integer-physical-kernel-cover} 1_{B_\kappa\setminus\mathcal C_n}e^{u_n(x)^{p_n}} \le e^{o(\La_n)} \prod_{\ell\in P} \max\left\{1,\frac{C}{|x-\zeta_{n,\ell}|}\right\}^{\tau}. \ee
\end{lemma}

\begin{proof}
For a group as in Lemma~\ref{lem:integer-endpoint-preliminary} of diameter $d_{n,j}$, put $\widehat D_{n,j}=B_{C_0d_{n,j}}(0)$. In all other cases put $\widehat D_{n,j}=E_{n,j}$. These disks are pairwise disjoint for large $n$. We first work outside $\widehat{\mathcal C}_n=\bigcup_j\widehat D_{n,j}$ and then estimate $u_n$ on $\widehat{\mathcal C}_n\setminus\mathcal C_n$. We may assume $I\ne\varnothing$, since otherwise \cite[(6.44)]{ChenLiPartI} give a uniform bound on $u_n$.

\emph{Step 1. Estimates on $\widehat D_{n,j}$.} Let $a_{n,j}$ denote its radius. We claim that, for $x\notin\widehat D_{n,j}$ and $|x-x_{n,j}|\le Ct$,
\be\label{eq:integer-cover-core-potential} \frac1{2\pi}\int_{\widehat D_{n,j}} \log\frac{Ct}{|x-y|}\SR_n(y)\,\rd y \le\left(\frac{4w_j}{p_n}+o(1)\right) \ga_{n,j}^{1-p_n}\log\frac{Ct}{|x-x_{n,j}|} +C\ga_{n,j}^{1-p_n}. \ee
In fact, if $|x-x_{n,j}|\ge2a_{n,j}$ we can replace $|x-y|$ by $|x-x_{n,j}|$ in the logarithm with an error of order one. Otherwise this remains true in the concentric disk of half the radius. In the remaining annulus the comparison estimates give $\SR_n\le C\ga_{n,j}^{1-p_n}a_{n,j}^{-2}$. For the group of Lemma~\ref{lem:integer-endpoint-preliminary} we use Step~2 of its proof, taking $C_0$ so large that all the individual disks lie in the inner half. Hence, by rescaling,
\[ \int_{\widehat D_{n,j}\setminus B_{a_{n,j}/2}(x_{n,j})} \log^+\!\left(\frac{|x-x_{n,j}|}{|x-y|}\right) \SR_n(y)\,\rd y\le C\ga_{n,j}^{1-p_n}, \]
since the logarithmic singularity is integrable. Now \eqref{eq:integer-cover-core-potential} follows from $\int_{\widehat D_{n,j}}\SR_n=(8\pi w_j/p_n+o(1))\ga_{n,j}^{1-p_n}$.

We next observe that for any $\varepsilon>0$ the level $\eta_0$ can be fixed sufficiently close to one so that
\be\label{eq:integer-cover-scale-budget} \frac{w_j}{\ga_{n,j}^{p_n}}\log\frac1{a_{n,j}}\le\varepsilon+o(1). \ee
Indeed, if $\widehat D_{n,j}=E_{n,j}$ the definition of the scale gives
\[ \frac{w_j}{\ga_{n,j}^{p_n}}\log(1/a_{n,j}) \le\frac{1-\eta_0 p_n/2}{2} +C\frac{\log\ga_{n,j}}{\ga_{n,j}^{p_n}}. \]
Here we have dropped the nonpositive terms due to $-\La_n$ and, for a regular bubble, $2m\log|x_{n,j}|$. In the remaining case the left hand side is already $o(1)$ by Lemma~\ref{lem:integer-endpoint-preliminary}. We also have $(2-p_n)\ga_{n,j}^{p_n}\le C\La_n$ by the Green inequalities and \eqref{eq:integer-effective-geometric-rate}, and $\La_n=o(\ga_{n,j}^{p_n})$ for every $j$. For the latter assertion, the estimate for the separation radius gives
\[ \La_n\le\frac{2-p_n}{2}\ga_{n,j}^{p_n}+2(p_n-1)\log\ga_{n,j}+o(\ga_{n,j}^{p_n}) \]
when $\widehat D_{n,j}=E_{n,j}$. Otherwise we use $\La_n=o(L_n)$ and $L_n=o(\ga_{n,j}^{p_n})$ at the time of the replacement.

\emph{Step 2. Continuation from the initial disks.} We follow the proof of Lemma~\ref{lem:neck-covering}. Fix $B>8$ and then $A$ sufficiently large, both independent of $\eta_0$. Starting at $t=a_{n,i}$, we consider the largest interval of radii on which
\be\label{eq:integer-cover-continuation} |u_n(x)-\bar u_{n,i}(t)| \le A\bar u_{n,i}(t)^{1-p_n} +B\sum_{\substack{j\in I\\|x_{n,j}-x_{n,i}|<3t/2}} w_j\ga_{n,j}^{1-p_n} \log\frac{6t}{|x-x_{n,j}|} \ee
holds for all $x\in B_t(x_{n,i})\setminus\widehat{\mathcal C}_n$. We restrict $t$ to be at most $3\kappa/2$. For a regular bubble the comparison estimate gives this inequality up to every fixed level $\eta>\eta_0$. In the case of Lemma~\ref{lem:integer-early-configuration} we start with the disk in \eqref{eq:integer-positive-level-core}. By \eqref{eq:integer-positive-level-masses}, the coefficient of the logarithm obtained by integrating the mean equation is $(4w_i/p_n+o(1))\ga_{n,i}^{1-p_n}$. The angular oscillation is estimated as in Lemma~\ref{lem:integer-scalar-continuation}. Finally, for the group of Lemma~\ref{lem:integer-endpoint-preliminary} we have
\[ u_n(x)-\bar u_n(t) =-k_n\log(|x|/t)+O(H_n^{1-p_n}),\qquad k_n=\frac{4s_0}{p_nH_n^{p_n-1}}(1+o(1)), \]
for $C_0d_n\le|x|\le t\le d_nL_n^2$. Here we take $k_n=Q_n(C_0d_n)/(2\pi)$ without replacing it by its limit inside the logarithmic term. Indeed, by \eqref{eq:integer-endpoint-hypotheses}, the normalized contribution from outside $B_{d_nL_n^6}$ is $O(M_nH_n^{p_n-1}L_n^{-4})=o(1)$ and the source in the intervening annulus is exponentially small. Since $\bar u_n(t)=a_n+O(H_n^{1-p_n}\log L_n)=o(H_n)$, \eqref{eq:integer-cover-continuation} holds strictly up to $d_nL_n^2$, even if $a_n$ stays bounded.

We shall repeatedly use the following consequence of the positivity of the source and \cite[(6.9)]{ChenLiPartI},
\be\label{eq:integer-mean-monotonicity}
\begin{gathered}
 -2\pi r\bar u_{n,i}'(r) =\int_{B_r(x_{n,i})}(\SR_n-|x|^{2m}h_nu_n) \ge-CM_nr^\sigma,\\
 \bar u_{n,i}(r)\le\bar u_{n,i}(s)+CM_nr^\sigma, \qquad 0<s\le r,\qquad \sigma=2-2/s_*>0,
\end{gathered}
\ee
for each fixed $s_*>1$. These inequalities hold as long as the disks are contained in the chart, even if they contain other centers.

\emph{Step 3. Boundedness of the means at the last radii.} Suppose by contradiction that at one of these radii the mean tends to infinity. After passing to a subsequence, choose the smallest such radius $\nu_n$ and write $x_{n,i}$ for its center. As in the proof of Lemma~\ref{lem:neck-covering}, \cite[(6.43)]{ChenLiPartI} gives $u_n=\Ga_n+O(\Ga_n^{1-p_n})$, with $\Ga_n\to\iy$, on compact sets away from the limiting centers in the coordinates $(x-x_{n,i})/\nu_n$. Comparison on a disk where $u_n$ is large and the exponential moment estimate imply that the linear potential is $o(\Ga_n^{1-p_n})$. For each $j$ with $|x_{n,j}-x_{n,i}|=O(\nu_n)$ we have $a_{n,j}=o(\nu_n)$ by Step~2 and the separation of the disks. We claim that
\be\label{eq:integer-cover-high-background} \Ga_n/\ga_{n,j}\to0,\qquad (\Ga_n/\ga_{n,j})^{p_n-1}\to0. \ee
Indeed, if $\widehat D_{n,j}=E_{n,j}$, use any fixed level $\eta>\eta_0$. Its radius is $o(\nu_n)$ by separation if $j\ne i$, and by Step~2 applied at a still higher level if $j=i$. Choose a circle centered at $x_{n,j}$ of radius comparable to $\nu_n$ which stays away from all the limiting centers after rescaling. By \eqref{eq:integer-mean-monotonicity},
\[ \Ga_n+O(\Ga_n^{1-p_n})\le(1-\eta+o(1))\ga_{n,j}+CM_n\nu_n^\sigma. \]

Letting $\eta\uparrow1$ proves the first limit. For the group in Lemma~\ref{lem:integer-endpoint-preliminary} the same argument applies with $a_n=o(H_n)$ on the right hand side. The second limit follows from $p_n-1\ge1/2$.

We may also assume that \eqref{eq:integer-cover-continuation} holds up to $c\nu_n$ at every such $j$, for some fixed $c>0$. Otherwise, by minimality of $\nu_n$, the mean at a last radius $o(\nu_n)$ would remain bounded. Applying \eqref{eq:integer-mean-monotonicity} to the circle just chosen contradicts $\Ga_n\to\iy$. Using these inequalities in the small disks and \cite[(6.43)]{ChenLiPartI} outside them, we deduce that
\[ u_n(x)\le\Ga_n+C\Ga_n^{1-p_n} +B\sum_{j\in I_n'}w_j\ga_{n,j}^{1-p_n} \log\frac{C\nu_n}{|x-x_{n,j}|}, \]
on $B_{R\nu_n}(x_{n,i})\setminus\widehat{\mathcal C}_n$, for any fixed $R>2$, where $I_n'=\{j:|x_{n,j}-x_{n,i}|\le C\nu_n\}$ with $C$ sufficiently large. If $0$ is not among the centers we also use \cite[(6.44)]{ChenLiPartI} near $0$.

We next prove that
\be\label{eq:integer-cover-remainder} \la_n\Ga_n^{2(p_n-1)}e^{\Ga_n^{p_n}} \nu_n^2(\nu_n+|x_{n,i}|)^{2m}=o(1). \ee
Otherwise, taking logarithms along a subsequence, we would have
\[ \La_n+2\log(1/\nu_n) +2m\log\frac1{\nu_n+|x_{n,i}|} \le\Ga_n^{p_n}+O(\log\Ga_n). \]
If $i$ is regular, the upper bound for the mean obtained by retaining its own source gives
\[
\begin{aligned}
 &\frac{p_n}{2}\Ga_n\ga_{n,i}^{p_n-1}+\frac{2-p_n}{2}\ga_{n,i}^{p_n}+2(p_n-1)\log\ga_{n,i}\\
 &\qquad\le\La_n+2\log(1/\nu_n)+2m\log(1/|x_{n,i}|)+O(1+\log\ga_{n,i})+o(\Ga_n\ga_{n,i}^{p_n-1}).
\end{aligned}
\]

Here one may use a circle of radius comparable to $\nu_n$ away from the limiting centers. If $\nu_n=o(|x_{n,i}|)$ the two spatial logarithms agree with those above up to $O(1)$. Otherwise we use \eqref{eq:integer-effective-geometric-rate} and $\La_n\le\Ga_n^{p_n}+O(\log\Ga_n)$. At $0$ the corresponding bound directly involves $\La_n+2s_0\log(1/\nu_n)$. In all cases
\[ \Ga_n\ga_{n,i}^{p_n-1} \le C\Ga_n^{p_n}+C\log \ga_{n,i} +o(\Ga_n\ga_{n,i}^{p_n-1}), \]
contradicting \eqref{eq:integer-cover-high-background}. This proves \eqref{eq:integer-cover-remainder}.

Put $\ell_{n,j}(x)=\log(C\nu_n/|x-x_{n,j}|)\ge0$, increasing $C$ in the logarithm if necessary. By \eqref{eq:integer-cover-scale-budget},
\[ \bigl(w_j\ga_{n,j}^{1-p_n}\ell_{n,j}\bigr)^{p_n} \le w_j(\varepsilon+o(1))^{p_n-1}\ell_{n,j}. \]
In the inequality
\[ (a+b)^{p_n}\le a^{p_n}+Ca^{p_n-1}b+Cb^{p_n}, \]
the coefficient of each $\ell_{n,j}$ coming from the mixed term tends to zero by \eqref{eq:integer-cover-high-background}. Thus, choosing $\varepsilon$ small, we get for some $\delta_*>0$,
\[ u_n^{p_n}\le\Ga_n^{p_n}+C +\delta_*\sum_{j\in I_n'}w_j\ell_{n,j}, \qquad \delta_*\sum_{j\in I_n'}w_j<1. \]
Put $W'=\sum_{j\in I_n'}w_j$. In the rescaled disk, H\"older's inequality with exponents $W'/w_j$ bounds the product of the powers of the distance functions in $L^r$ for $1<r<2/(\delta_*W')$. The quotient $u_n^{p_n-1}/\Ga_n^{p_n-1}$ is bounded by $C(1+\sum_j \ell_{n,j})$, which is absorbed by slightly increasing $\delta_*$ while keeping $\delta_*W'<1$. Since the logarithmic kernel is uniformly bounded in every finite $L^s$ norm on the rescaled disk, we have
\[ \left\|\int_{B_{R\nu_n}(x_{n,i})\setminus\widehat{\mathcal C}_n} G_{B_{R\nu_n}(x_{n,i})}(\cdot,y)\,\SR_n(y)\,\rd y \right\|_\iy \le C\la_n\Ga_n^{p_n-1}e^{\Ga_n^{p_n}} \nu_n^2(\nu_n+|x_{n,i}|)^{2m} =o(\Ga_n^{1-p_n}) \]
by \eqref{eq:integer-cover-remainder}.

Choose $R>2$ so that the outer circle stays a fixed relative distance from every center. By \cite[(6.43)]{ChenLiPartI} the oscillation of the harmonic extension of the boundary values is at most $K\Ga_n^{1-p_n}$, and its circular mean is constant. The mean of $\log|x-y|$ on $\pa B_r(x_{n,i})$ is $\log\max\{r,|x_{n,i}-y|\}$. The difference between its means at $\nu_n$ and $R\nu_n$ is thus bounded independently of $n$. By \eqref{eq:integer-cover-high-background} the corresponding contribution of the disks $\widehat D_{n,j}$ is $O(\sum_{j\in I_n'}\ga_{n,j}^{1-p_n})=o(\Ga_n^{1-p_n})$. The same estimate applies to the oscillation of the potentials of the disks with $|x_{n,j}-x_{n,i}|\ge3\nu_n/2$ on $B_{\nu_n}(x_{n,i})$. For the remaining disks we use \eqref{eq:integer-cover-core-potential}. Thus the Green representation first gives $\bar u_{n,i}(\nu_n)=\Ga_n+O(\Ga_n^{1-p_n})$, and then \eqref{eq:integer-cover-continuation} with $K+o(1)<A$ and $4/p_n+o(1)<B$ in place of $A$ and $B$. This contradicts the choice of $\nu_n$, by continuity.

\emph{Step 4. The estimate outside $\widehat{\mathcal C}_n$.} Fix $A_0$ larger than all the means at the last radii, including the means at $3\kappa/2$ when this radius is reached. For each $i$ choose the first radius $\nu_{n,i}$ at which the mean is $A_0$, starting at $a_{n,i}$, and put $\nu_{n,i}=a_{n,i}$ if the initial mean is already below $A_0$. Thus \eqref{eq:integer-cover-continuation} holds up to $\nu_{n,i}$ and
\[ \bar u_{n,i}(\nu_{n,i})\le A_0,\qquad \mathcal U_n=\bigcup_{i\in I}B_{\nu_{n,i}}(x_{n,i}). \]
For $x\in\mathcal U_n\setminus\widehat{\mathcal C}_n$ we therefore have, with $B_0$ independent of $\eta_0$,
\be\label{eq:integer-bounded-stop-cover} u_n(x)\le C_{\eta_0}+B_0\sum_{j\in I}w_j\ga_{n,j}^{1-p_n} \log\frac C{|x-x_{n,j}|}. \ee
Indeed, if the initial mean is less than $A_0$, the corresponding disk is contained in $\widehat{\mathcal C}_n$.

For $r\ge\nu_{n,i}$ in the chart, \eqref{eq:integer-mean-monotonicity} gives
\be\label{eq:integer-bounded-stop-means} \bar u_{n,i}(r)\le A_0+CM_nr^\sigma\le C, \ee
even when the circle encloses other centers. Let $x\notin\mathcal U_n\cup\widehat{\mathcal C}_n$ and choose $x_{n,i}$ nearest to $x$. Write $r=|x-x_{n,i}|$ and $Z_n=\{0\}\cup\{\zeta_{n,\ell}:\ell\in P\}$. Suppose first that $\dist(x,Z_n)\ge r/C_0$. Writing $x=x_{n,i}+re^{it_x}$, we get for $|t-t_x|\le1/(4C_0)$,
\[ \dist(x_{n,i}+re^{it},Z_n)\ge r/(2C_0). \]
By \cite[(6.43)]{ChenLiPartI} the oscillation of $u_n^{p_n}$ on this arc is bounded. As the arc occupies a fixed fraction of the circle, \eqref{eq:integer-bounded-stop-means} implies $u_n(x)\le C$. Note that outside $B_{C_0d_n}(0)$ the centers of the group in Lemma~\ref{lem:integer-endpoint-preliminary} satisfy
\[ (1-1/C_0)|x|\le |x-\zeta_{n,\ell}|\le(1+1/C_0)|x|. \]
Thus we may take the same $C_0$ sufficiently large for the preceding distance comparison.

It remains to consider the case in which $0$ is not among the centers. Write $d_n=\min_i|x_{n,i}|$ and $\rho_n=d_n/4$. For $|x|\ge\rho_n$ we have $r\le|x|+d_n\le5|x|$, so the argument above applies. In particular, \eqref{eq:integer-bounded-stop-cover} holds on $\pa B_{\rho_n}$. For $x,y\in\overline{B}_{\rho_n}$ and every $j$,
\[ \left|\log\frac{|x-x_{n,j}|}{|y-x_{n,j}|}\right|\le C, \qquad \sum_{j\in I}w_j\ga_{n,j}^{1-p_n}\le C. \]
Hence the logarithmic upper bound on the boundary changes by at most $O(1)$ when evaluated at an interior point. If $V_n=\max_{\overline{B}_{\rho_n}}u_n\to\iy$, we use \cite[(6.44)]{ChenLiPartI} to get $V_n\le\max_{\pa B_{\rho_n}}u_n+CV_n^{1-p_n}$. This proves \eqref{eq:integer-bounded-stop-cover} throughout the disk.

We have proved \eqref{eq:integer-bounded-stop-cover} outside $\widehat{\mathcal C}_n$. Setting $\widehat\ell_{n,j}(x)=\log(C/|x-x_{n,j}|)$, we obtain as in Step~3, by \eqref{eq:integer-cover-scale-budget},
\be\label{eq:integer-small-kernel-exponents} u_n^{p_n}\le C_{\eta_0} +\left(o(1)+CB_0^{p_n}\varepsilon^{p_n-1}\right) \sum_{j\in I}w_j \widehat\ell_{n,j}(x). \ee
The mixed terms have coefficients tending to zero because $\min_j\ga_{n,j}^{p_n-1}\to\iy$. First choose $\eta_0$ so close to one that $\varepsilon$ is sufficiently small, and then take $n$ large. The factor $e^{C_{\eta_0}}$ is $e^{o(\La_n)}$ for this fixed choice.

\emph{Step 5. The estimate on $\widehat{\mathcal C}_n\setminus\mathcal C_n$.} For each group in Lemma~\ref{lem:integer-endpoint-preliminary}, \eqref{eq:integer-endpoint-inner-anchor} gives $u_n=a_n+O(H_n^{1-p_n})\le CL_nH_n^{1-p_n}$ on $\pa B_{C_0d_n}$. Using the Dirichlet Green representation on this disk and the estimates of Steps~1 and~2 in the proof of that lemma, we get
\be\label{eq:integer-internal-gap-cover} u_n(x)\le C_{\eta_0}+ B_0\sum_{\ell\in P_j}\ga_{n,\ell}^{1-p_n} \log\frac C{|x-\zeta_{n,\ell}|} \quad(x\in\widehat D_{n,j}\setminus E_{n,j}). \ee
Indeed the logarithms on the right hand side are at least $L_n-O(1)$, and all the heights are asymptotic to $H_n$. Thus they absorb the boundary term, after increasing $B_0$ independently of the level. The logarithmic singularity near each constituent disk is estimated as in Step~1, using the regular comparison up to the separation radius, and \cite[(6.44)]{ChenLiPartI} applies at the origin. For these disks we have $\ga_{n,\ell}^{-p_n}\log(1/\rho_{n,\ell})\le C(1-\eta_0)+o(1)$. Repeating the proof of \eqref{eq:integer-small-kernel-exponents} therefore gives the required powers inside $\widehat D_{n,j}\setminus E_{n,j}$. Outside $\widehat D_{n,j}$ we use $s_0\ga_{n,j}^{1-p_n}=\sum_{\ell\in P_j}\ga_{n,\ell}^{1-p_n}$ and $|x-\zeta_{n,\ell}|\asymp|x|$ to replace the term at $0$ in \eqref{eq:integer-bounded-stop-cover} by the sum of the terms for its constituents, up to $O(1)$. Since there are finitely many weights, choosing the coefficient in \eqref{eq:integer-small-kernel-exponents} smaller than $\tau/\max_jw_j$ proves \eqref{eq:integer-physical-kernel-cover}.
\end{proof}

\subsection{Contraction of a group of regular bubbles at a conical point of integer order}

We now consider a group $J$ as in \eqref{eq:log-group}. We use the notation of \eqref{eq:mixed-physical-domains} and \eqref{eq:mixed-group-domain} and the balance identity of Lemma~\ref{lem:group-pohozaev} below. Its proof uses only the estimates already established. In contrast to Lemma~\ref{lem:integer-endpoint-preliminary}, we no longer assume that $\La_n=o(L_n)$.

\begin{lemma}
\label{lem:integer-contraction}
Suppose that $p_n\to2$ and that $J$ contains a conical point of order $m\ge1$ at which no bubble has yet been assigned. Put $s_0=m+1$. Then $J$ contains exactly $s_0$ regular bubbles, and their distances to the conical point and to one another are comparable to $R_n$. With the height given by \eqref{eq:effective-height} and the union of their disks as integration region, the group satisfies the source estimate, the primitive asymptotic, the Green inequality and \eqref{eq:complete-matching} with weight $s_0$.
\end{lemma}

\begin{proof}
Since every member of $I(J)$ is regular, $W=\#I(J)>0$. By \eqref{eq:group-balance}, $W^2=s_0 W$ and hence $W=s_0$. We take the conical point to be $0$. Suppose that two of the $s_0+1$ points are at distance $o(R_n)$. Passing to a subsequence, we partition the points into classes according as their mutual distances are $o(R_n)$ or not. There is a proper class with at least two points, of diameter $R'_n=o(R_n)$ and distance at least $cR_n$ from the remaining points. Set $T'_n=(R'_nR_n)^{1/2}$. By \eqref{eq:log-group},
\[ R'_n/T'_n\to0,\qquad T'_n/R_n\to0,\qquad L_nT'_n/D_n^{\rm ext}\to0 . \]
We apply the argument of Lemma~\ref{lem:group-pohozaev} to this class with the same normalization $v_n=(p_n/2)\Ga_n^{p_n-1}u_n$. By \eqref{eq:quantitative-sync}, the normalized masses of the other bubbles in $J$ are bounded. On circles of radius between $T'_n$ and $2T'_n$, the rescaled gradient due to these bubbles is $O(T'_n/R_n)$, and the contribution from outside $J$ is $O(L_nT'_n/D_n^{\rm ext})$. The estimates in \eqref{eq:critical-coarea-input} for the regular part, the primitive and the linear term remain valid on the smaller annulus. By the coarea formula we may therefore choose a circle satisfying \eqref{eq:critical-common-circle}. If the class contains $k$ regular bubbles, the boundary term is $4\pi k^2+o(1)$. The coefficient of the primitive in the volume integral tends to $2$ away from $0$ and to $2s_0$ for the disk centered at $0$. Thus \eqref{eq:exact-pohozaev} gives
\[
 \begin{cases}
   k^2=k,\quad k\ge2,&\text{off the origin},\\
   k^2=s_0 k,\quad 1\le k<s_0,&\text{at the origin}.
 \end{cases}
\]
This is impossible in either case. Hence
\[ |x_{n,i}|\asymp|x_{n,i}-x_{n,j}|\asymp R_n \qquad(i,j\in I(J),\ i\ne j). \]
Write $I_a=I(J)$ and put
\[ E_{n,*}=\bigcup_{j\in I_a}E_{n,j} =\bigcup_{\ell\in\bigcup_{j\in I_a}P_j}D_{n,\ell}. \]
The choice of height is dictated by the leading term in the integral of the source. We set
\be\label{eq:effective-height} \ga_{n,*}^{-(p_n-1)} =\frac{1}{s_0}\sum_{j\in I_a}\ga_{n,j}^{-(p_n-1)}. \ee
Since $\ga_{n,j}/\ga_{n,*}\to1$ for every $j\in I_a$, summing the individual estimates gives
\[ \int_{E_{n,*}}\SR_n =\frac{8\pi s_0}{p_n\ga_{n,*}^{p_n-1}} +O(\ga_{n,*}^{1-2p_n}),\qquad \int_{E_{n,*}}\PR_n =\frac{8\pi s_0}{p_n^2\ga_{n,*}^{2(p_n-1)}}(1+o(1)). \]
In the first identity the sum of the leading terms is exact by \eqref{eq:effective-height}. For the second identity the convergence of the height ratios suffices.

It remains to check the matching formula. Take $\rho_n=C_0R_n$, with $C_0$ large enough that $B_{\rho_n}$ contains all the disks of $I_a$. By the comparability of distances, averaging the Green representation gives a difference of order $\ga_{n,*}^{1-p_n}$ between each separation mean and $\bar u_n(\rho_n)$. Let
\[ \omega_{n,j}=\frac{1}{s_0} \left(\frac{\ga_{n,*}}{\ga_{n,j}}\right)^{p_n-1}, \qquad \sum_{j\in I_a}\omega_{n,j}=1,\qquad \eta_n=\max_{j\in I_a}|\ga_{n,j}/\ga_{n,*}-1|. \]
Multiplying the individual identities in \eqref{eq:complete-matching} by $\omega_{n,j}$ and summing, we find that the logarithmic terms satisfy
\be\label{eq:integer-logarithmic-average} 2(p_n-1)\sum_{j\in I_a}\omega_{n,j}\log\ga_{n,j} =2(p_n-1)\log\ga_{n,*} -2\sum_{j\in I_a}\omega_{n,j}\log(s_0\omega_{n,j}). \ee
As in Step~4 of the proof of Lemma~\ref{lem:integer-endpoint-preliminary}, we have
\be\label{eq:integer-mean-errors} 0\le\sum_{j\in I_a}\omega_{n,j}\log(s_0\omega_{n,j})\le C\eta_n^2, \qquad \left|\frac{1}{s_0}\sum_{j\in I_a} \frac{\ga_{n,j}}{\ga_{n,*}}-1\right| \le C\eta_n^2. \ee
Indeed, the linear terms in the first sum cancel since $\sum_j\omega_{n,j}=1$, and convexity gives its nonnegativity. For the second assertion we expand $s_0^{-1}\sum_j(1+e_{n,j})^{1-p_n}=1$, where $e_{n,j}=\ga_{n,j}/\ga_{n,*}-1$, and use $p_n-1\ge1/2$. The important point here is that \eqref{eq:quantitative-sync} gives both
\[ \eta_n\le C\frac{\log L_n}{L_n},\qquad (2-p_n)\ga_{n,*}^{p_n}\eta_n\le C\log L_n . \]
Combining these inequalities, we obtain
\be\label{eq:entropy-upgrade} (2-p_n)\ga_{n,*}^{p_n}\eta_n^2 \le C\frac{(\log L_n)^2}{L_n}\to0. \ee
Now the weighted sum of the matching formulas reads
\be\label{eq:integer-averaged-anchor}
\begin{aligned}
 &\frac{p_n}{2}\bar u_n(\rho_n)\ga_{n,*}^{p_n-1} +F_n(\ga_{n,*})\\
 &\quad=2s_0\log(1/\rho_n) +2\sum_{j\in I_a}\omega_{n,j}\log(s_0\omega_{n,j})\\
 &\qquad\quad-\frac{2-p_n}{2}\ga_{n,*}^{p_n} \left(\frac{1}{s_0}\sum_{j\in I_a} \frac{\ga_{n,j}}{\ga_{n,*}}-1\right)+O(1).
\end{aligned}
\ee
Using \eqref{eq:integer-mean-errors} and \eqref{eq:entropy-upgrade}, we conclude that
\be\label{eq:integer-contracted-anchor} \frac{p_n}{2}\bar u_n(\rho_n)\ga_{n,*}^{p_n-1} +F_n(\ga_{n,*}) =2s_0\log(1/\rho_n)+O(1). \ee
In particular the error remains bounded even if $L_n\lesssim\La_n$.

The complement of the union of the original disks is unchanged by the replacement, so \eqref{eq:relative-source} continues to hold there. Integrating the mean equation from $\rho_n$ to the next separation radius $R$, the error coming from the source on $E_{n,*}$ is bounded, after multiplication by $\ga_{n,*}^{p_n-1}$, by
\[ C\ga_{n,*}^{-p_n}\log(R/\rho_n)=O(1) \]
since $\log(R/\rho_n)=O(\ga_{n,*}^{p_n})$. The remaining terms are estimated as in \eqref{eq:complete-matching}. Finally, retaining the contribution of $E_{n,*}$ and a positive constant in the Green representation on $\pa B_{\rho_n}$ gives the Green inequality with weight $s_0$ by \eqref{eq:integer-contracted-anchor}. Thus Lemma~\ref{lem:minimum-anchor} applies again to the new family.
\end{proof}

\subsection{Local classification and quantization}
\label{sec:integer-proof}

We can now complete the proof of Theorem~\ref{thm:integer}. We first treat the regular case, which also gives the argument for estimating the energy outside the concentration disks when $p_n\to p_0<2$.

\subsubsection{The order-zero case}
\label{subsec:regular-proof}

\begin{proof}[\bf Proof of Theorem~\ref{thm:integer} for $m=0$]
All the bubbles are regular. We use the centers $x_{n,i}$, heights $\ga_{n,i}$ and separation radii $r_{n,i}$ of Section~\ref{sec:preliminaries} for $\al=0$, with $1\le i\le N$ (see \cite[Section~6.3.1]{ChenLiPartI}). Put
\[ H_n=\max_i\ga_{n,i}, \]
and suppose, up to a subsequence, that $p_n\to p_0\in[1,2]$.

\emph{Case 1. $p_0<2$.} For every $1\le i\le N$, the proof of \cite[Theorem~4.1, Step~4.1, (4.30)]{DMMT22} gives
\be\label{eq:regular-good-radii} \liminf_n\frac{2t_{n,i}(r_{n,i})} {p_n\ga_{n,i}^{p_n}}\ge1. \ee
Indeed, the profiles and the gradient estimate follow from \cite[Section~6.3.1 and Lemma~6.6]{ChenLiPartI}. The moment and comparison estimates are given by \cite[Lemmas~6.1 and~8.2]{ChenLiPartI}. The local argument applies to the coefficients $h_n$ and $\la_np_nf_n$, since only the local $C^1$ estimates for $h_n$ and $f_n$ are needed. In particular, the distance to the origin does not enter the definition of the separation radii in \cite[(6.36)]{ChenLiPartI}. The argument is uniform as $p_n\to1$.

For fixed $0<\eta<1$, write $\ga=\ga_{n,i}$ and $r_\eta=r_{n,i}^{(\eta)}$. Averaging the Green representation over this circle and keeping the mass of a disk corresponding to a smaller fixed level, we obtain, by the definition of the scale,
\[
\begin{aligned}
 (1-\eta)\ga+O(\ga^{1-p_n}) &\ge cM_n+\frac4{p_n\ga^{p_n-1}}\log(1/r_\eta) -C\ga^{1-p_n},\\
 2\log(1/r_\eta) &=\left(1-\frac{\eta p_n}{2}\right)\ga^{p_n} -\La_n+2(p_n-1)\log\ga+O(1).
\end{aligned}
\]
Here $\log(1/r_\eta)=O(\ga^{p_n})$ since $\la_n\le C$, so the error in the mass of the smaller disk contributes only $O(\ga^{1-p_n})$. Substituting the second identity into the first and using \eqref{eq:regular-good-radii} at $r_{n,i}$, we deduce that
\be\label{eq:regular-subcritical-pair}
\begin{aligned}
 &\left(1-\frac{p_n}{2}\right)\ga_{n,i}^{p_n} +2(p_n-1)\log\ga_{n,i}+cM_n\ga_{n,i}^{p_n-1} \le\La_n+C,\\
 &\La_n+2\log(1/r_{n,i}) \le\left(1-\frac{p_n}{2}\right)\ga_{n,i}^{p_n} +2(p_n-1)\log\ga_{n,i}+o(\ga_{n,i}^{p_n}).
\end{aligned}
\ee
Comparing the two inequalities and recalling that $1-p_n/2$ is bounded away from zero, we obtain
\be\label{eq:regular-subcritical-rates} \La_n=\left(1-\frac{p_n}{2}+o(1)\right)\ga_{n,i}^{p_n}\to\iy, \qquad \ga_{n,i}/H_n\to1,\qquad \log(1/r_{n,i})=o(\La_n). \ee
To bound $M_n$ we split its defining integral according as $u_n^{p_n}\le\La_n/2$ or $u_n^{p_n}>\La_n/2$. The first part is bounded by $C(1+\La_n)e^{-\La_n/2}$. In the second part we use $u_n^{p_n-1}\le(\La_n/2)^{-(p_n-1)/p_n}u_n^{2(p_n-1)}$ and \cite[(6.8)]{ChenLiPartI}, whence
\[ M_n\le C\La_n^{-(p_n-1)/p_n}, \qquad M_nH_n^{p_n-1}\le C. \]

Take $\eta$ sufficiently close to one, choose $\eta<\eta_1<1$, and set $D_{n,i}=B_{r_{n,i}^{(\eta)}}(x_{n,i})$. Applying the comparison up to level $\eta_1$ and integrating as in Lemma~\ref{lem:core-integrals}, with the regular density, we have
\be\label{eq:regular-subcritical-core-moments}
\begin{gathered}
 \int_{D_{n,i}}\SR_n =\frac{8\pi}{p_n\ga_{n,i}^{p_n-1}} (1+O(\ga_{n,i}^{-p_n})),\\
 \int_{D_{n,i}}\PR_n =\frac{8\pi}{p_n^2}\ga_{n,i}^{2-2p_n}(1+o(1)),\qquad \frac1{p_n}\int_{D_{n,i}}u_n\SR_n =\frac{8\pi}{p_n^2}\ga_{n,i}^{2-p_n}(1+o(1)).
\end{gathered}
\ee
We claim that the integrals over the complement of these disks are exponentially small. In fact, set $\sigma_n=\min\{\min_i r_{n,i}/100,e^{-\sqrt{\La_n}}\}$. By \eqref{eq:regular-subcritical-rates}, $\log(1/\sigma_n)=o(\La_n)$, whereas
\[ \log\frac1{r_{n,i}^{(\eta)}} =\frac{p_n(1-\eta)}4H_n^{p_n}+o(H_n^{p_n}). \]
Thus $r_{n,i}^{(\eta)}=o(\sigma_n)$. Integrating the mean equation and discarding the nonnegative nonlinear source, we obtain
\[ \bar u_{n,i}(r)\le\bar u_{n,i}(r_{n,i}^{(\eta)}) +CM_nr^{3/2} \le(1-\eta+o(1))H_n \qquad (r_{n,i}^{(\eta)}\le r\le\sigma_n). \]
Here the error is bounded by H\"older's inequality and $\|u_n\|_{L^4}\le CM_n$. The gradient estimate bounds the oscillation of $u_n^{p_n}$ on each circle. Outside the disks of radius $\sigma_n$ we join any point to one of their boundaries along a path for which the integral of $1/\dist(x,\{x_{n,i}\})$ is at most $C(1+\log(1/\sigma_n))$. Such paths are obtained by detouring around the finitely many centers. Hence the variation of $u_n^{p_n}$ is $o(H_n^{p_n})$ there. We conclude that
\be\label{eq:regular-subcritical-noncore-height} \sup_{B_\kappa\setminus\bigcup_iD_{n,i}}u_n \le(1-\eta+o(1))H_n. \ee
Taking $(1-\eta)^{p_0}<(1-p_0/2)/4$, we get from \eqref{eq:regular-subcritical-rates} and \eqref{eq:regular-subcritical-noncore-height} that
\[ \la_n(1+u_n^{p_n})e^{u_n^{p_n}} \le C(1+H_n^{p_n})e^{-cH_n^{p_n}} \quad\hbox{on }B_\kappa\setminus\bigcup_i D_{n,i}. \]
The same exponential decay holds for the source, the two moment densities and their logarithmic potentials, even after multiplication by any fixed power of $H_n$.

Put $c_n=(p_n/2)H_n^{p_n-1}$ and $v_n=c_nu_n$. By \eqref{eq:regular-subcritical-core-moments} and the preceding estimate, we have
\[ c_n\SR_n\rightharpoonup4\pi N\delta_0,\qquad c_n^2\PR_n\rightharpoonup2\pi N\delta_0 . \]
By $c_nM_n\le C$ the Green representation bounds $v_n$ in every finite $L^s$ space. Passing to a subsequence, we have $v_n\to v=-2N\log|x|+R$ in $C^1$ on compact subsets of the punctured disk. Indeed, away from the disks we may differentiate the logarithmic kernels of their sources, and the remaining nonlinear density tends to zero exponentially. The potential of $h_nv_n$ is locally bounded in $W^{2,s}$ for every finite $s$, whence $\nabla R$ is bounded near $0$. In particular on $\pa B_r$,
\[ \pa_\nu v=-2N/r+O(1),\qquad \pa_\tau v=O(1). \]
Applying \eqref{eq:exact-pohozaev} on $B_r$ and letting $n\to\iy$ with $r$ fixed, the boundary integral of the primitive vanishes. The corresponding volume integral is $4\pi N+O(r)$ since $2+x\cdot\nabla\log f_n=2+O(r)$. The quadratic terms are $O(r^2(1+|\log r|^2))$. Thus, letting $r\downarrow0$ and using the last two derivative estimates, we obtain
\be\label{eq:regular-subcritical-whole-balance} 4\pi N^2=4\pi N. \ee
Since $N\ge1$, this yields $N=1$.

\emph{Case 2. $p_0=2$.} We have $\la_n\to0$ by Lemma~\ref{lem:global-multiplier-decay}. We argue as in the critical case of Theorem~\ref{thm:positive}, using Lemmas~\ref{lem:mixed-prelim}--\ref{lem:group-pohozaev}. Since points of order zero do not occur in \eqref{eq:mixed-geometric-indices}, any group in this chart would consist of $k\ge2$ regular bubbles. By \eqref{eq:group-balance} we would have $k^2=k$, a contradiction. The replacements in other charts given by Lemma~\ref{lem:integer-contraction} leave these bubbles unchanged and terminate after finitely many steps. Hence again $N=1$, and we apply Lemma~\ref{lem:critical-positive-energy} with weight one.

Combining \eqref{eq:regular-subcritical-core-moments} and the estimate on the complement in Case~1, or \eqref{eq:critical-positive-raw-moments} and \eqref{eq:critical-positive-tail-moments} in Case~2, we get
\be\label{eq:regular-final-moments}
\begin{aligned}
 \frac{p_n^2}{2}\int_{B_\kappa}\PR_n &=(4\pi+o(1))H_n^{-2(p_n-1)},\\
 \frac{p_n}{2}\int_{B_\kappa}u_n\SR_n &=(4\pi+o(1))H_n^{2-p_n}.
\end{aligned}
\ee
The two exponents in \eqref{eq:recalled-energy} add up to one, and the exponent of $H_n$ in the product is
\[ -2(p_n-1)\frac{2-p_n}{p_n} +(2-p_n)\frac{2(p_n-1)}{p_n}=0. \]
This proves $\beta_n(B_\kappa)\to4\pi$ for every $p_0\in[1,2]$.
\end{proof}

\subsubsection{Subcritical exponents at positive integer orders}

Suppose now that $m\ge1$ and $p_n\to p_0\in[1,2)$. We keep $s_0=m+1$. Throughout this part of the proof, Type~I and Type~II refer to the original selection of bubbles, before any replacement.

\begin{lemma}\label{lem:integer-subcritical-rates}
Let $J$ index the regions given by Lemma~\ref{lem:integer-subcritical-radii}, let $H_{n,j}$ denote their heights and set $H_n=\max_{j\in J}H_{n,j}$. For a single bubble we have $H_{n,j}=\ga_{n,j}$ and $w_j=s_j$. For a group of $s_0$ regular bubbles represented by a single center at $0$, we use the index $*$, the height $H_{n,*}$ of \eqref{eq:integer-subcritical-configuration} and the weight $w_*=s_0$. Then, for every $j\in J$,
\be\label{eq:integer-subcritical-rates} \La_n=\left(1-\frac{p_n}{2}+o(1)\right)H_{n,j}^{p_n}\to\iy, \qquad H_{n,j}/H_n\to1,\qquad M_nH_n^{p_n-1}\le C. \ee
Moreover, the logarithm of the reciprocal of every separation distance between these regions is $o(\La_n)$. This includes the distance to $0$ if no region is centered there. The assertion concerns only the distances between the regions, with any group at $0$ taken as a single region.
\end{lemma}

\begin{proof}
For a regular bubble this follows from \eqref{eq:integer-subcritical-good-height} and the two inequalities preceding it. For a region centered at $0$, set $H=H_{n,j}$ and choose two fixed levels larger than its initial level. Let $r_\eta$ denote the larger radius. Averaging the Green representation over $\pa B_{r_\eta}$ and retaining the contribution of the smaller disk, we get from Lemma~\ref{lem:integer-scalar-continuation} and the definition of $r_\eta$,
\[
\begin{aligned}
 \bar u_n(r_\eta)&=(1-\eta+o(1))H,\\
 \bar u_n(r_\eta)&\ge \frac{4s_0}{p_n H^{p_n-1}}(1+o(1))\log(1/r_\eta) -CH^{1-p_n},\\
 2s_0\log(1/r_\eta)&=(1-\eta p_n/2)H^{p_n} -\La_n+2(p_n-1)\log H+O(1).
\end{aligned}
\]
By the last identity $\log(1/r_\eta)=O(H^{p_n})$. Thus, multiplying the second inequality by $p_nH^{p_n-1}/2$ and using the other two identities, we obtain
\[ \left(1-\frac{p_n}{2}\right)H_{n,j}^{p_n} +2(p_n-1)\log H_{n,j}\le\La_n+o(H_{n,j}^{p_n}). \]
On the other hand, by \eqref{eq:integer-subcritical-exterior-radius},
\[ \La_n+2s_0\log(1/D_n)\le \left(1-\frac{p_n}{2}\right)H_{n,j}^{p_n} +2(p_n-1)\log H_{n,j}+o(H_{n,j}^{p_n}). \]
Comparing the two inequalities gives $\log(1/D_n)=o(H_{n,j}^{p_n})$ and $\La_n=(1-p_n/2+o(1))H_{n,j}^{p_n}$. Since
\[ 1-p_n/2\ge(2-p_0)/4>0 \]
for all large $n$, it follows that $\La_n\to\iy$ and that $H_{n,j}/H_n\to1$ for every $j\in J$.

Finally, we split the integral defining $M_n$ as in the regular case. The part on which $u_n^{p_n}\le\La_n/2$ is at most $Ce^{-\La_n/2}(1+\La_n)$. On the remaining part we have
\[ u_n^{p_n-1}\le(\La_n/2)^{-(p_n-1)/p_n}u_n^{2(p_n-1)}. \]
By \cite[(6.8)]{ChenLiPartI} we conclude that $M_n\le C\La_n^{-(p_n-1)/p_n}$, which proves the last assertion of \eqref{eq:integer-subcritical-rates}, also for $p_n=1$.
\end{proof}

\begin{lemma}\label{lem:integer-subcritical-balance}
Under the assumptions of Lemma~\ref{lem:integer-subcritical-rates}, we have
\[ \sum_{j\in J}w_j=s_0,\qquad \lim_{n\to\iy}\beta_n(B_\kappa)=4\pi s_0. \]

In Type~I exactly $s_0$ regular bubbles concentrate at $0$. In Type~II there is precisely one singular bubble given by \cite[(6.42)]{ChenLiPartI} and there are no regular bubbles.
\end{lemma}

\begin{proof}
We follow the proof for $m=0$ and give the changes due to the conical point. Choose $\eta<1$ sufficiently close to one and larger than every initial level in Lemma~\ref{lem:integer-subcritical-radii}. On the corresponding disks $D_{n,j}^{(\eta)}$, we claim that
\be\label{eq:integer-subcritical-core-moments}
\begin{gathered}
 \int_{D_{n,j}^{(\eta)}}\SR_n =\frac{8\pi w_j}{p_nH_{n,j}^{p_n-1}}(1+o(1)),\\
 \int_{D_{n,j}^{(\eta)}}\PR_n =\frac{8\pi w_j}{p_n^2}H_{n,j}^{2-2p_n}(1+o(1)),\\
 \frac1{p_n}\int_{D_{n,j}^{(\eta)}}u_n\SR_n =\frac{8\pi w_j}{p_n^2}H_{n,j}^{2-p_n}(1+o(1)).
\end{gathered}
\ee
For a regular bubble this is the same calculation as in \eqref{eq:regular-subcritical-core-moments}. For the disk centered at $0$ we apply \eqref{eq:integer-deficit-moments} on the auxiliary disk of radius $R_n$. On the annulus from $R_n$ to the chosen level, \eqref{eq:integer-annular-estimates} bounds the exponential density by $CH_{n,j}^{2-2p_n}e^{-cT}\,\rd T\,\rd\theta$ and gives $u_n^{p_n}\le CH_{n,j}^{p_n}$. Since $T(R_n)\to\iy$, the annular contributions to the last two integrals are $o(H_{n,j}^{2-2p_n})$ and $o(H_{n,j}^{2-p_n})$, respectively. Multiplication of the same density by $p_nu_n^{p_n-1}$ yields the first estimate.

Let $s_n$ be the minimum separation between the regions, including $0$ and taking a fixed chart radius as an upper bound. Set $\sigma_n=\min\{s_n/100,e^{-\sqrt{\La_n}}\}$. By Lemma~\ref{lem:integer-subcritical-rates}, $\log(1/\sigma_n)=o(\La_n)$. Let $\rho_{n,j}^{(\eta)}$ be the radius of $D_{n,j}^{(\eta)}$. For a regular bubble it is $r_{n,j}^{(\eta)}$, while for the region centered at $0$ it is determined by $T_n(\rho_{n,j}^{(\eta)})=\eta p_nH_{n,j}^{p_n}/2$. We obtain from the scale identity and \eqref{eq:integer-subcritical-rates} that
\[ \log\frac1{\rho_{n,j}^{(\eta)}}= \frac{p_n(1-\eta)}{4w_j}H_n^{p_n}+o(H_n^{p_n}). \]
In particular, $\rho_{n,j}^{(\eta)}=o(\sigma_n)$. For a region centered at $0$ we write $\bar u_{n,j}=\bar u_n$. As in the regular case, the equation for the mean and $\|u_n\|_{L^4}\le CM_n$ yield
\[ \bar u_{n,j}(r)\le (1-\eta+o(1))H_n+CM_nr^{3/2} \quad(\rho_{n,j}^{(\eta)}\le r\le\sigma_n). \]
The distance to the original centers is comparable to $r$ on these circles, since in the central case all constituents lie well inside the chosen disk. Thus \cite[(6.43)]{ChenLiPartI} gives the corresponding pointwise estimate. Outside the disks of radius $\sigma_n$ the paths used in the proof of \eqref{eq:regular-subcritical-noncore-height} can be chosen so that the integral of the reciprocal distance to the original centers and $0$ is at most $C(1+\log(1/\sigma_n))=o(H_n^{p_n})$. If there is no region centered at $0$, we also remove $B_{\sigma_n}(0)$ in this argument and then use \cite[(6.44)]{ChenLiPartI} to bound its maximum by the boundary maximum plus $O(1)$. It follows that
\be\label{eq:integer-subcritical-noncore-height} \sup_{B_\kappa\setminus\bigcup_{j\in J}D_{n,j}^{(\eta)}}u_n \le(1-\eta+o(1))H_n. \ee
Taking $(1-\eta)^{p_0}<(1-p_0/2)/4$, we deduce from \eqref{eq:integer-subcritical-rates} that on this complement,
\[ \la_n(1+u_n^{p_n})e^{u_n^{p_n}} \le C(1+H_n^{p_n})e^{-cH_n^{p_n}}. \]
Since $|x|^{2m}f_n$ is bounded, all three densities in \eqref{eq:integer-subcritical-core-moments} and their logarithmic potentials are exponentially small there.

Set $W=\sum_{j\in J}w_j$, $c_n=p_nH_n^{p_n-1}/2$ and $v_n=c_nu_n$. By \eqref{eq:integer-subcritical-core-moments}, the preceding estimate and $H_{n,j}/H_n\to1$, we have
\[ c_n\SR_n\rightharpoonup4\pi W\delta_0,\qquad c_n^2\PR_n\rightharpoonup2\pi W\delta_0. \]
By $c_nM_n\le C$ and \cite[(6.9)]{ChenLiPartI} the linear term $|x|^{2m}h_nv_n$ is bounded in every finite $L^s$. Arguing as in the proof of \eqref{eq:regular-subcritical-whole-balance}, we obtain $v_n\to-2W\log|x|+R$ in $C^1$ on compact subsets of the punctured disk, with $\nabla R$ bounded near $0$. In \eqref{eq:exact-pohozaev} the coefficient of the primitive in the volume integral is now
\[ 2+x\cdot\nabla\log(|x|^{2m}f_n)=2s_0+O(r)\qquad\text{in }B_r\setminus\{0\}. \]

For fixed $r$ the boundary integral of the primitive tends to zero. The quadratic terms are $O(r^{2s_0}(1+|\log r|^2))$ in the limit. Letting first $n\to\iy$ and then $r\downarrow0$, we obtain
\be\label{eq:integer-subcritical-whole-balance} 4\pi W^2=4\pi s_0 W. \ee
Since $W>0$, we get $W=s_0$. In Type~I each constituent has weight one, including the $s_0$ constituents of a group at $0$ if such a group occurs. In Type~II the singular bubble already has weight $s_0$, so there is no other bubble.

Finally, adding the last two identities of \eqref{eq:integer-subcritical-core-moments} over $J$ and using the estimate on the complement, we get
\[ \frac{p_n^2}{2}\int_{B_\kappa}\PR_n =(4\pi s_0+o(1))H_n^{-2(p_n-1)},\qquad \frac{p_n}{2}\int_{B_\kappa}u_n\SR_n =(4\pi s_0+o(1))H_n^{2-p_n}. \]
The cancellation of the powers of $H_n$ in \eqref{eq:recalled-energy} is exactly the same as for \eqref{eq:regular-final-moments}. Hence $\beta_n(B_\kappa)\to4\pi s_0$.
\end{proof}

\subsubsection{Completion of the proof}

\begin{proof}[\bf Proof of Theorem~\ref{thm:integer} for $m\ge1$]
Up to a subsequence we may suppose that $p_n\to p_0\in[1,2]$. In view of Lemmas~\ref{lem:integer-subcritical-radii}, \ref{lem:integer-subcritical-rates} and \ref{lem:integer-subcritical-balance}, it suffices to treat $p_0=2$. By Lemma~\ref{lem:integer-multiplier-decay}, $\la_n\to0$. We may therefore apply Corollary~\ref{cor:critical-separation}.

If a singular bubble was selected, the origin already carries weight $s_0$ and cannot enter a further contraction. Thus no regular center can converge to $0$. If only regular bubbles were selected, either $s_0$ of them have already been grouped at $0$ by Lemma~\ref{lem:integer-early-configuration}, or the origin is still unrepresented. In the latter case the corollary forces exactly $s_0$ regular centers to be grouped at $0$, since the final family has distinct limits. In both cases a further regular center converging to $0$ is impossible.

Returning to the original selection, we find exactly $s_0=m+1$ regular bubbles in Type~I. In Type~II the only bubble is the singular one. With the height $\ga_{n,0}$ and scale $\mu_{n,0}$ of Section~\ref{sec:preliminaries}, the normalization in \cite[(6.46)]{ChenLiPartI} gives the profile $-\log(1+|z^{s_0}-c|^2)$ for some $c\in\C$, as in \cite[(6.42)]{ChenLiPartI}. When $c\ne0$ this profile has several maxima. They belong to the same singular bubble, since the conical point remains at a bounded distance on the rescaled chart. The exhaustiveness of the selection rules out any further profile.

Let $H_n$ be the height corresponding to the final weight $s_0$, so that $H_n=\ga_{n,0}$ in Type~II. Let $E_n$ be the associated region, namely the union of the constituent disks in the case of a replacement. By \eqref{eq:critical-positive-raw-moments} and \eqref{eq:critical-positive-tail-moments},
\[
\begin{aligned}
 \frac{p_n^2}{2}\int_{E_n}\PR_n &=(4\pi s_0+o(1))H_n^{-2(p_n-1)},\\
 \frac{p_n}{2}\int_{E_n}u_n\SR_n &=(4\pi s_0+o(1))H_n^{2-p_n},\\
 \int_{B_\kappa\setminus E_n}(\PR_n+u_n\SR_n) &\le C\epsilon_n M_n^2 .
\end{aligned}
\]
By \eqref{eq:all-height-control}, $\epsilon_nM_n^2H_n^{2(p_n-1)}\le C\epsilon_nL_n^2=o(1)$. Moreover $\epsilon_nM_n^2=o(H_n^{2-p_n})$, since $M_n$ is bounded and $H_n^{2-p_n}\ge1$. Thus the first two identities hold with $B_\kappa$ in place of $E_n$. Substituting them into \eqref{eq:recalled-energy}, we obtain $\beta_n(B_\kappa)\to4\pi s_0$.

This proves Theorem~\ref{thm:integer}, since every subsequence has a further subsequence for which one of the two cases applies.
\end{proof}

\section{Quantization and compactness on the closed surface}
\label{sec:compactness}

We prove Theorems~\ref{thm:global-quantization} and~\ref{thm:compactness}. As in \cite[Section~5]{ChenLiPartII}, we shall estimate the two integrals in \eqref{eq:global-energy} separately. When $p_n\to2$, we first have to compare the heights of bubbles approaching the same point. The comparison below uses only the preliminary local estimates and thus applies before the conclusions of Theorems~\ref{thm:positive} and~\ref{thm:integer} are known. For noninteger orders we use the estimates of Section~\ref{sec:positive-estimates} with the observation following Theorem~\ref{thm:positive}.

\subsection{Decay of the multiplier}
\label{sec:global-critical}

\begin{lemma}\label{lem:global-multiplier-decay}
Let $(u_n)_n$ satisfy \eqref{eq:global-pde} and \eqref{eq:global-assumptions}. Then
\be\label{eq:global-multiplier-decay} \la_n\to0. \ee
\end{lemma}

\begin{proof}
Passing to a subsequence, we may assume $p_n\to p_0\in[1,2]$. By \cite[Proposition~6.2]{ChenLiPartI} there is at least one blow-up point. At a point of noninteger order the conclusion follows from Lemma~\ref{lem:multiplier-decay}. At a point of positive integer order we use Lemma~\ref{lem:integer-subcritical-rates} if $p_0<2$ and Lemma~\ref{lem:integer-multiplier-decay} if $p_0=2$.

It remains to consider a regular blow-up point. Fix a regular bubble with center $x_{n,i}$ and height $\ga_{n,i}$. The argument of \cite[Theorem~4.1, Step~4.1]{DMMT22} gives \eqref{eq:regular-good-radii} also for $p_n\to2$, since it uses only the local comparison, the gradient estimate and the moment bounds. Indeed, one can repeat the induction in the proof of Lemma~\ref{lem:rd-away}, omitting the conical point. If the estimate failed, the first radius at which it failed would tend to zero by \cite[Lemma~8.2]{ChenLiPartI}. The corresponding group would contain at least two regular centers, contradicting the first identity in \eqref{eq:rd-counting}. For fixed $0<\eta'<\eta<1$, let $r_n'=r_{n,i}^{(\eta')}$ and $r_n=r_{n,i}^{(\eta)}$, so that $r_n'=o(r_n)$. Keeping the mass of $B_{r_n'}(x_{n,i})$ in the Green representation on $\pa B_{r_n}(x_{n,i})$ and using \eqref{eq:rd-mean} and \cite[(6.35)]{ChenLiPartI}, we get
\[
\begin{aligned}
 \bar u_{n,i}(r_n)&\ge cM_n+ \frac{\log(1/r_n)-C}{2\pi} \frac{8\pi}{p_n\ga_{n,i}^{p_n-1}}(1+O(\ga_{n,i}^{-p_n})),\\
 \frac{p_n}{2}\bar u_{n,i}(r_n)\ga_{n,i}^{p_n-1} &=\La_n+2\log(1/r_n) -\frac{2-p_n}{2}\ga_{n,i}^{p_n}-2(p_n-1)\log \ga_{n,i}+O(1).
\end{aligned}
\]
By \eqref{eq:recalled-scales} and the upper bound for $\la_n$, $\log(1/r_n)=O(\ga_{n,i}^{p_n})$. It follows that
\be\label{eq:regular-own-green} cM_n\ga_{n,i}^{p_n-1} +\frac{2-p_n}{2}\ga_{n,i}^{p_n} +2(p_n-1)\log \ga_{n,i}\le\La_n+C. \ee
Since $\ga_{n,i}\to\iy$, the power term tends to infinity when $p_0<2$, and the logarithmic term does so when $p_0=2$. Thus $\La_n=\log(1/\la_n)\to\iy$ on every such subsequence.
\end{proof}

\subsection{Critical source and matching estimates}

Until the proof of global quantization we assume $p_n\to2$. We associate one center to each ungrouped regular bubble, to each singular bubble and to each group of $m+1$ regular bubbles already combined at a conical point of order $m\in\N$.

Let $I$ index these centers and denote their heights and weights by $\ga_{n,j}$ and $w_j$, respectively. For a single bubble with local index $i$ as in Section~\ref{sec:preliminaries}, these are $\ga_{n,i}$ and $s_i$, with $i=0$ only for a singular bubble. For a group at a point of order $m$, $w_j=s_0=m+1$ and $\ga_{n,j}$ denotes the height in the scalar matching formula. Let $P_j$ index the disks belonging to $j\in I$ and put $P=\coprod_{j\in I}P_j$. Denote by $\zeta_{n,\ell}$ the center of the $\ell$-th disk in the fixed chart $\chi_\ell$ at its limit point and write
\be\label{eq:mixed-physical-domains}
\begin{gathered}
 D_{n,\ell}=\chi_\ell^{-1} \bigl(B_{\rho_{n,\ell}}(\zeta_{n,\ell})\bigr), \qquad E_{n,j}=\bigcup_{\ell\in P_j}D_{n,\ell},\\
 \mathcal C_n=\bigcup_{j\in I}E_{n,j} =\bigcup_{\ell\in P}D_{n,\ell}.
\end{gathered}
\ee
For a regular bubble or a singular bubble of noninteger order with local index $i$, take $\zeta_{n,\ell}=x_{n,i}$ and $\rho_{n,\ell}=r_{n,i}^{(\eta_0)}$ as in \eqref{eq:physical-core-disks}. For the configuration in Lemma~\ref{lem:integer-early-configuration} we take $\zeta_{n,\ell}=0$ and $\rho_{n,\ell}=\rho_{n,*}$ as in \eqref{eq:integer-positive-level-core}. When regular bubbles are contracted at their separation scale, we retain the union of their original disks and write $\ga_{n,\ell}=u_n(\zeta_{n,\ell})$ for the height of each constituent.

Let $I_{\mathrm{reg}}$ index the remaining regular bubbles. For $v\in I_{\mathrm{reg}}$, let $\chi_v$ be the chart at the corresponding limit point and $x_{n,v}$ the center in these coordinates. For the comparison of distances we use
\be\label{eq:mixed-geometric-indices}
 V=I_{\mathrm{reg}}\sqcup D,\qquad y_{n,v}=\begin{cases}
    \chi_v^{-1}(x_{n,v}),&v\in I_{\mathrm{reg}},\\
    a,&v=a\in D.
 \end{cases}
\ee
Put $\iota(j)=j$ for $j\in I_{\mathrm{reg}}$ and $\iota(j)=a$ for a singular bubble or a group centered at $a$. For $J\subset V$ let
\be\label{eq:mixed-group-domain} I(J)=\{j\in I:\iota(j)\in J\},\qquad E_n(J)=\bigcup_{j\in I(J)}E_{n,j},\qquad W(J)=\sum_{j\in I(J)}w_j. \ee
In particular, a conical point in $D\setminus\iota(I)$ enters the distance estimates but contributes no mass.

Let $s_n$ be the minimum of the pairwise distances in \eqref{eq:mixed-geometric-indices} and a fixed small constant, the latter being used also for a single node. Set
\[ L_n=1+\log(1/s_n),\qquad K_n=\min_{j\in I}\ga_{n,j}. \]

\begin{lemma}\label{lem:mixed-prelim}
Suppose $p_n\to2$. Up to a subsequence we can choose a finite family as in \eqref{eq:mixed-physical-domains} with pairwise disjoint $E_{n,j}$ such that
\be\label{eq:mixed-core-masses}
\begin{aligned}
 \int_{E_{n,j}}\SR_n &=\frac{8\pi w_j}{p_n\ga_{n,j}^{p_n-1}} (1+O(\ga_{n,j}^{-p_n})),\\
 \int_{E_{n,j}}\PR_n &=\frac{8\pi w_j}{p_n^2\ga_{n,j}^{2(p_n-1)}}(1+o(1)), \qquad j\in I.
\end{aligned}
\ee
Moreover, we have
\be\label{eq:mixed-rates} L_n\le C\La_n,\qquad (2-p_n)\ga_{n,j}^{p_n}\le C\La_n,\qquad \La_n=o(\ga_{n,j}^{p_n}). \ee
There exist $r>1$ and $\epsilon_n=e^{-\La_n+o(\La_n)}$ such that
\be\label{eq:relative-source}
\begin{gathered}
  \nm{\SR_n1_{\Sigma\setminus\mathcal C_n}}_{L^r} \le\epsilon_nM_n,\qquad \nm{\PR_n1_{\Sigma\setminus\mathcal C_n}}_{L^r} \le\epsilon_nM_n^2,\\
  M_n=\frac{8\pi}{p_n}\sum_{j\in I}w_j\ga_{n,j}^{1-p_n}(1+o(1)), \qquad M_nK_n^{p_n-1}\le C.
\end{gathered}
\ee
\end{lemma}

\begin{proof}
We first select all bubbles. For regular bubbles and singular bubbles of noninteger order, \eqref{eq:mixed-core-masses} follows from \eqref{eq:core-masses}. At a conical point of positive integer order we use \cite[Lemma~6.8]{ChenLiPartI} and Lemma~\ref{lem:integer-early-configuration}. For the latter configuration, \eqref{eq:integer-positive-level-masses} gives \eqref{eq:mixed-core-masses} and \eqref{eq:integer-scalar-matching} gives, at each subsequent fixed level,
\be\label{eq:packet-anchor} \frac{p_n}{2}\bar u_n(r)\ga_{n,j}^{p_n-1} +\frac{2-p_n}{2}\ga_{n,j}^{p_n} +2(p_n-1)\log\ga_{n,j} =\La_n+2w_j\log(1/r)+O(1). \ee

We next prove \eqref{eq:mixed-rates}. In the integer charts we first make the contractions of Lemma~\ref{lem:integer-effective-separation}. Equations \eqref{eq:integer-endpoint-height}--\eqref{eq:integer-endpoint-sharp-source} give the height and source estimate on the union of the regular disks, and Lemma~\ref{lem:integer-endpoint-exterior} gives the exterior comparison. The argument for \eqref{eq:integer-effective-geometric-rate} and the estimates following \eqref{eq:integer-cover-scale-budget} give all three bounds in \eqref{eq:mixed-rates}. At a conical point of noninteger order they are precisely Lemmas~\ref{lem:neck-geometric-separation} and~\ref{lem:neck-critical-rates}.

For clarity, we indicate how the proof of Lemma~\ref{lem:neck-geometric-separation} applies at a regular point. There is no distinguished origin and \eqref{eq:regular-own-green} gives
\[ (2-p_n)\ga_{n,i}^{p_n}+\log \ga_{n,i}+M_n\ga_{n,i}^{p_n-1}\le C\La_n \]
for every local height $\ga_{n,i}$. The scale equation at any fixed level $\eta<1$ gives $\La_n\le(1-\eta p_n/2+o(1))\ga_{n,i}^{p_n}$, whence $\La_n=o(\ga_{n,i}^{p_n})$. If the closest pair violated the distance bound, take the component of Lemma~\ref{lem:finite-logarithmic-group} below, with $\La_n=o(L_n)$. By \eqref{eq:regular-good-radii}, $L_n=o(\ga_{n,i}^{p_n})$ on this component. The proof of \eqref{eq:neck-tail-endpoint} applies with coefficient $f_n$ and no distance term. In fact the logarithmic endpoint is $T-\ga_{n,i}^{p_n}\le-2L_n+o(L_n)$ and the mean is $O(L_n\ga_{n,i}^{1-p_n})$, whose $p_n$-th power is $o(L_n)$. Thus the normalized tail and its logarithmic moment are $O(e^{-2L_n+o(L_n)})$. The path estimate outside the complete disks gives the same bound for the normalized mass in the intervening region of radius $R_nL_n^6$, since its area is $e^{-2L_n+O(\log L_n)}$ and $\log \ga_{n,i}=O(\La_n)$. The comparison of circular means and the dilation identity in that proof now give $W^2=W$ for a group of $W\ge2$ regular bubbles, a contradiction. This proves \eqref{eq:mixed-rates}, since different limit points are a fixed distance apart.

We finally estimate the source off $\mathcal C_n$. By Lemmas~\ref{lem:neck-covering} and~\ref{lem:integer-weighted-cover}, and the corresponding regular estimate in \cite[(4.76)--(4.111)]{DMMT22}, for any fixed $\tau>0$ we may take $\eta_0$ sufficiently close to $1$ that
\[ 1_{\Sigma\setminus\mathcal C_n}e^{u_n^{p_n}} \le e^{o(\La_n)} \prod_{\ell\in P}\max\left\{1, \frac{C}{d_{g_0}(x,\chi_\ell^{-1}(\zeta_{n,\ell}))}\right\}^{\tau}. \]
Indeed, take $\widetilde\Ga_n\to\iy$ so slowly that $\widetilde\Ga_n^{p_n}=o(\La_n)$ in \eqref{eq:neck-logarithmic-cover}. The logarithms in that estimate are bounded by $(C(1-\eta_0)+o(1))\ga_{n,j}^{p_n}$ outside the corresponding disks by the scale equations and \eqref{eq:mixed-rates}. Raising the estimate to the power $p_n$, the coefficient of each logarithm is at most $C(1-\eta_0)^{p_n-1}+o(1)$. For a contracted collection, \eqref{eq:integer-internal-gap-cover} gives the estimate also between its constituent disks. Since $h\in L^{r_0}$ for some $r_0>1$, H\"older's inequality with $\tau$ small gives $r_1>1$ such that
\[ \nm{1_{\Sigma\setminus\mathcal C_n} hf e^{u_n^{p_n}}}_{L^{r_1}}\le e^{o(\La_n)}. \]
By \eqref{eq:mixed-core-masses}, $M_n\ge cK_n^{1-p_n}$. Also $(2-p_n)\log K_n=o(\La_n)$ by \eqref{eq:mixed-rates}. Hence
\[ \la_nM_n^{p_n-2}\le e^{-\La_n+o(\La_n)}. \]
Using $u_n\ge cM_n$ and $\|u_n\|_{L^s}\le C_sM_n$ for every finite $s$, we get on $\Sigma\setminus\mathcal C_n$, for $1/r=1/r_1+1/s<1$,
\[ \|\SR_n\|_{L^r} \le C\la_nM_n^{p_n-2} \|hf e^{u_n^{p_n}}\|_{L^{r_1}}\|u_n\|_{L^s} \le e^{-\La_n+o(\La_n)}M_n. \]
Since $0\le\PR_n\le u_n\SR_n/p_n$, another application of H\"older's inequality gives the second estimate in \eqref{eq:relative-source}, decreasing $r>1$ if necessary. Integrating $\SR_n$ over the disjoint regions and their complement gives
\[ M_n=\sum_{j\in I}\int_{E_{n,j}}\SR_n+O(\epsilon_n M_n) =\frac{8\pi}{p_n}\sum_{j\in I} w_j\ga_{n,j}^{1-p_n}(1+o(1))+O(\epsilon_n M_n). \]
Absorbing the last term finishes the proof.
\end{proof}

For $t>0$ put
\be\label{eq:matching-function} F_n(t)=\frac{2-p_n}{2}t^{p_n} +2(p_n-1)\log t-\La_n . \ee
Since $p_n\to2$, for all large $n$ we have
\be\label{eq:matching-derivative} F_n'(t)=\frac{p_n(2-p_n)}2t^{p_n-1} +\frac{2(p_n-1)}t>0. \ee

\begin{lemma}\label{lem:minimum-anchor}
Let $\widehat r_{n,j}$ be the separation radius of the node $\iota(j)$, taken to be a fixed small fraction of the distance to its closest neighbor, with a fixed upper bound in the chart. Put $A_{n,j}=\bar u_{n,j}(\widehat r_{n,j})$, where $\bar u_{n,j}$ is the circular mean about the center indexed by $j$, so that $\bar u_{n,j}=\bar u_n$ for a center at a conical point. Then for regular bubbles and for centers at a conical point, respectively, we have
\be\label{eq:complete-matching}
\begin{aligned}
 \frac{p_n}{2}A_{n,j}\ga_{n,j}^{p_n-1}+F_n(\ga_{n,j}) &= 2\log(1/\widehat r_{n,j})+2\al_a\log(1/d_{n,j})\\
  &\quad+O(1) +O\!\left(M_n\ga_{n,j}^{p_n-1} (\widehat r_{n,j}^{\eta}+\epsilon_n)\right),\\
 \frac{p_n}{2}A_{n,j}\ga_{n,j}^{p_n-1}+F_n(\ga_{n,j}) &= 2w_j\log(1/\widehat r_{n,j})+O(1)\\
  &\quad+O\!\left(M_n\ga_{n,j}^{p_n-1} (\widehat r_{n,j}^{\eta}+\epsilon_n)\right).
\end{aligned}
\ee
Here $\eta>0$ is fixed and $d_{n,j}=|x_{n,j}|$ denotes the distance to the nearby conical point $a$. We omit this term at a regular point. Moreover,
\be\label{eq:all-height-control} F_n(K_n)\ge-CL_n,\qquad M_n\ga_{n,j}^{p_n-1}\le CL_n\quad\hbox{for every }j. \ee
\end{lemma}

\begin{proof}
Fix $j$ and write $H_n=\ga_{n,j}$, $w=w_j$, $r=\widehat r_{n,j}$. First take a circle of radius $r_0<r$ enclosing $E_{n,j}$ on which the matching formula is already known. For regular bubbles and singular bubbles of noninteger order we use \eqref{eq:rd-mean} at a fixed level slightly larger than $\eta_0$. For the configuration in Lemma~\ref{lem:integer-early-configuration} we use \eqref{eq:packet-anchor}, and for a collection contracted at its separation scale we use \eqref{eq:integer-endpoint-inner-anchor}. The dependence on $r_0$ in each of these formulas is $2w\log(1/r_0)$.

Since
\[ \frac1{2\pi}\int_0^{2\pi}\log|re^{it}-y|\,\rd t =\log\max\{r,|y|\}, \]
the logarithmic contributions from all other local disks cancel in the difference of the means. By \eqref{eq:mixed-core-masses}, \eqref{eq:relative-source} and \cite[(6.11)]{ChenLiPartI}, we obtain
\[
\begin{aligned}
 \bar u_{n,j}(r)-\bar u_{n,j}(r_0) &=-\frac{\log(r/r_0)}{2\pi} \left(\frac{8\pi w}{p_nH_n^{p_n-1}}+O(H_n^{1-2p_n})\right)\\
  &\quad+O\bigl(M_n(r^\eta+\epsilon_n)\bigr).
\end{aligned}
\]
Indeed, the regular part is uniformly $C^\eta$ and the logarithmic kernels have uniformly bounded $L^{r'}$ norms for every finite $r'$. Since $\log(r/r_0)=O(H_n^{p_n})$, the error in the mass contributes $O(1)$ after multiplication by $H_n^{p_n-1}$. This proves \eqref{eq:complete-matching}.

At an index realizing $K_n$, averaging the global Green representation and using \eqref{eq:relative-source} give
\[ A_{n,j}\le CM_n(1+\log(1/\widehat r_{n,j})),\qquad A_{n,j}K_n^{p_n-1}\le CL_n. \]
All errors in \eqref{eq:complete-matching} are bounded at this index and hence $F_n(K_n)\ge-CL_n$. For any $j$, keeping the constant lower bound of the Green function and the logarithmic contribution of $E_{n,j}$ on the inner circle, we get
\[ cM_n\ga_{n,j}^{p_n-1}+F_n(\ga_{n,j})\le CL_n. \]
In fact the only possible extra term is $2\al_a\log(1/d_{n,j})$, bounded by $CL_n$. Since $F_n(\ga_{n,j})\ge F_n(K_n)$, we obtain \eqref{eq:all-height-control}.
\end{proof}

\subsection{Pohozaev estimates for a logarithmically isolated group}

\begin{lemma}\label{lem:finite-logarithmic-group}
Suppose $s_n\to0$. Up to a subsequence there exists $J\subset V$, $|J|\ge2$, with the following properties. Let $R_n$ be the diameter of $\{y_{n,v}:v\in J\}$ and set
\[ D_n^{\mathrm{ext}}= \min_{\substack{v\in J\\z\in V\setminus J}} d_{g_0}(y_{n,v},y_{n,z}), \]
where the minimum is replaced by a fixed positive constant if $J=V$. Writing $x_{n,v}$ for the coordinates of $y_{n,v}$ in the fixed chart about the common limit, we have
\be\label{eq:log-group}
\begin{gathered}
 s_n\le R_n\le s_nL_n^{C},\qquad \log(1/R_n)=L_n+O(\log L_n),\\
 \min_{\substack{v,z\in J\\v\ne z}}|x_{n,v}-x_{n,z}| \ge c s_n,\\
 \frac{D_n^{\rm ext}}{R_nL_n^B}\to\iy \quad\hbox{for every fixed }B>0.
\end{gathered}
\ee
In particular $J$ contains at most one point of $D$.
\end{lemma}

\begin{proof}
Since $V$ is finite, we may assume that a fixed pair realizes $s_n$ and that for all distinct $v,z$ we have
\be\label{eq:logarithmic-pair-limit} \ell_{vz}=\lim_n\frac{\log(d_{g_0}(y_{n,v},y_{n,z})/s_n)}{\log L_n}\in[0,+\iy],\qquad v\ne z. \ee
Set $\ell_{vv}=0$. By the triangle inequality, $\ell_{vz}<\iy$ defines an equivalence relation on $V$. Take for $J$ the class containing the chosen pair. Thus $s_n\le R_n\le s_nL_n^C$, whereas $D_n^{\rm ext}/(s_nL_n^{B+C})\to\iy$ for every fixed $B>0$. This gives \eqref{eq:log-group}. The last assertion follows since the points of $D$ are fixed and distinct.
\end{proof}

\begin{lemma}\label{lem:group-pohozaev}
Let $p_n\to2$ and let $J$ be as in Lemma~\ref{lem:finite-logarithmic-group}. Then $\ga_{n,i}/\ga_{n,j}\to1$ for all $i,j\in I(J)$. Moreover, for $W=W(J)$ in \eqref{eq:mixed-group-domain} we have
\be\label{eq:group-balance}
  W^2=\begin{cases}
       W,&J\cap D=\varnothing,\\
       (1+\al_a)W,&J\cap D=\{a\} .
      \end{cases}
\ee
\end{lemma}

\begin{proof}
Let
\[ \Ga_n=\max_{j\in I(J)}\ga_{n,j},\qquad k_n=\min_{j\in I(J)}\ga_{n,j}. \]
Denote by $A_{n,\Ga}$ and $A_{n,k}$ the corresponding circular means. For $i\in I(J)$, $cs_n\le \widehat r_{n,i}\le CR_n$. If $a\in J\cap D$, the same bounds hold for the distances of regular centers to $a$. If $a\notin J$, its distance logarithms differ by $O(R_n/D_n^{\rm ext})$. Thus the spatial terms on the right of \eqref{eq:complete-matching} differ by $O(\log L_n)$. The errors are bounded by \eqref{eq:all-height-control}, since $L_n(R_n^\eta+\epsilon_n)=o(1)$.

In the Green representation the averaged logarithmic kernel at $i$ is
\[ \frac{1}{2\pi}\log\frac1{\max\{\widehat r_{n,i},|x_{n,\iota(i)}-y|\}}. \]
On $E_n(J)$ two such kernels differ by at most $C(1+\log(R_n/s_n))$, and $k_n^{p_n-1}\int_{E_n(J)}\SR_n\le C$. For the remaining disks the difference of potentials, multiplied by $k_n^{p_n-1}$, is $O(L_nR_n/D_n^{\rm ext})=o(1)$. The regular part and the source outside $\mathcal C_n$ contribute $O(L_n(R_n^\eta+\epsilon_n))$. Keeping also the contribution of the disk or disks at height $\Ga_n$ in the positive Green representation, we obtain
\[ |A_{n,\Ga}-A_{n,k}|\,k_n^{p_n-1}\le C\log L_n, \qquad A_{n,\Ga}\Ga_n^{p_n-1}\ge cL_n. \]
Subtracting the two equalities for these indices in \eqref{eq:complete-matching}, we get
\be\label{eq:sync-inequality}
\begin{aligned}
 &\frac{p_n}{2}A_{n,\Ga} (\Ga_n^{p_n-1}-k_n^{p_n-1})\\
 &\quad+\frac{2-p_n}{2}(\Ga_n^{p_n}-k_n^{p_n}) +2(p_n-1)\log(\Ga_n/k_n)\le C\log L_n.
\end{aligned}
\ee
All three terms on the left are nonnegative. Since $1-t^{p_n-1}\ge(p_n-1)(1-t)$ for $0<t\le1$, the first two terms give
\be\label{eq:quantitative-sync} 1-\frac{k_n}{\Ga_n}\le C\frac{\log L_n}{L_n}, \qquad (2-p_n)(\Ga_n^{p_n}-k_n^{p_n})\le C\log L_n. \ee

Set
\[ c_n=\frac{p_n}{2}\Ga_n^{p_n-1},\qquad v_n=c_nu_n. \]
Write the local equation as
\[ -\Delta u_n+a_nu_n=\SR_n,\qquad \PR_n=\la_nb_n(e^{u_n^{p_n}}-1). \]
The coefficients are positive and $C^1$ near a regular point. At $a\in D$ they have the form
\[ a_n(x)=|x|^{2\al_a}h_n(x),\qquad b_n(x)=|x|^{2\al_a}f_n(x). \]
Let $\xi_n$ be the conical point if $J\cap D\ne\varnothing$ and a center in the group otherwise. With $X=x-\xi_n$, the Pohozaev identity \eqref{eq:rd-dilation} for $v_n$ reads
\be\label{eq:exact-pohozaev}
\begin{aligned}
 &\int_{\pa B_{T_n}(\xi_n)} \left[(X\cdot\nabla v_n)\pa_\nu v_n -\frac{T_n}{2}|\nabla v_n|^2\right]\\
 &\quad=c_n^2\int_{B_{T_n}(\xi_n)} (2+X\cdot\nabla\log b_n)\PR_n -c_n^2T_n\int_{\pa B_{T_n}(\xi_n)}\PR_n\\
 &\qquad\quad-\frac12\int_{B_{T_n}(\xi_n)} (2a_n+X\cdot\nabla a_n)v_n^2 +\frac{T_n}{2}\int_{\pa B_{T_n}(\xi_n)}a_nv_n^2.
\end{aligned}
\ee
To choose $T_n$, denote by $w_n$ the sum of the regular part of the Green representation of $v_n$ and the logarithmic potential of $c_n\SR_n$ outside $\mathcal C_n$. By \cite[(6.11)]{ChenLiPartI} and \eqref{eq:relative-source}, $\|\nabla w_n\|_{L^t}\le Cc_nM_n$ for some $t>2$. Indeed, the latter potential has a local $W^{2,r}$ bound with $r>1$. Since $c_nM_n\le CL_n$, $\|v_n\|_{L^s}\le C_sL_n$ for each finite $s$ and $a_n$ is bounded in $L^{r_0}$ for some $r_0>1$. Thus for some $\sigma>0$, with balls centered at $\xi_n$, we have
\be\label{eq:critical-coarea-input}
\begin{gathered}
 \|\nabla w_n\|_{L^t}\le CL_n,\\
 \int_{B_{2R_nL_n}\setminus B_{R_nL_n}}|\nabla w_n|^2 \le CL_n^2(R_nL_n)^{2-4/t}=o(1),\\
 \int_{B_{2R_nL_n}}a_nv_n^2\le CL_n^2(R_nL_n)^\sigma=o(1),\\
 c_n^2\int_{B_{2R_nL_n}\setminus B_{R_nL_n}}\PR_n \le C\epsilon_nL_n^2=o(1).
\end{gathered}
\ee
The last line uses that the annulus meets no disk of $\mathcal C_n$. Integrating in the radius, we find one $T_n\in[R_nL_n,2R_nL_n]$ such that
\be\label{eq:critical-common-circle} T_n\int_{\pa B_{T_n}(\xi_n)} \bigl(|\nabla w_n|^2+a_nv_n^2+c_n^2\PR_n\bigr)=o(1). \ee
On the other hand, \eqref{eq:mixed-core-masses} and \eqref{eq:quantitative-sync} give
\[
\begin{aligned}
 c_n\int_{E_n(J)}\SR_n &=4\pi\sum_{j\in I(J)}w_j(\Ga_n/\ga_{n,j})^{p_n-1}+o(1) =4\pi W+o(1),\\
 c_n^2\int_{E_n(J)}\PR_n &=2\pi\sum_{j\in I(J)}w_j(\Ga_n/\ga_{n,j})^{2(p_n-1)}+o(1) =2\pi W+o(1).
\end{aligned}
\]
For $x=\xi_n+T_n\nu$ and $y\in E_n(J)$, we have
\[ \frac{x-y}{|x-y|^2}=\frac{\nu}{T_n}+O(R_n/T_n^2). \]
The gradient due to the other disks is $O(L_n/D_n^{\rm ext})=o(T_n^{-1})$. Therefore
\[ T_n\int_{\pa B_{T_n}(\xi_n)} \left|\nabla v_n+\frac{2W}{T_n}\nu\right|^2 \le CT_n\int_{\pa B_{T_n}(\xi_n)}|\nabla w_n|^2+o(1)=o(1). \]
By the Cauchy--Schwarz inequality the left hand side of \eqref{eq:exact-pohozaev} is $4\pi W^2+o(1)$. On $B_{T_n}(\xi_n)$, $|2a_n+X\cdot\nabla a_n|\le Ca_n$ and
\[
 2+X\cdot\nabla\log b_n= \begin{cases}
 2+o(1),&J\cap D=\varnothing,\\
 2(1+\al_a)+O(T_n),&J\cap D=\{a\}.
 \end{cases}
\]
Indeed, an exterior conical point contributes $O(T_n/D_n^{\rm ext})=o(1)$. By \eqref{eq:relative-source} the normalized primitive mass outside $E_n(J)$ in this ball is $O(\epsilon_nL_n^2)=o(1)$. All the remaining terms vanish by \eqref{eq:critical-coarea-input} and \eqref{eq:critical-common-circle}. Substitution into \eqref{eq:exact-pohozaev} proves \eqref{eq:group-balance}.
\end{proof}

As a consequence, the only possible collision of distinct centers is the one described in the following corollary. Recall that a conical point is included in $V$ even if it carries no bubble.

\begin{corollary}\label{cor:critical-separation}
Suppose $p_n\to2$. If $s_n\to0$, the group $J$ given by Lemma~\ref{lem:finite-logarithmic-group} consists of a point $a\in D\setminus\iota(I)$ of order $\al_a=m\in\N$ and exactly $m+1$ regular centers. After finitely many applications of Lemma~\ref{lem:integer-contraction}, the remaining points in \eqref{eq:mixed-geometric-indices} have distinct limits.
\end{corollary}

\begin{proof}
If $J\cap D=\varnothing$, then $W\ge2$, whereas \eqref{eq:group-balance} gives $W=1$. Otherwise $J\cap D=\{a\}$ and $W=1+\al_a$. If $a\in\iota(I)$, the weight at $a$ alone is $1+\al_a$ and every other member of $J$ is a regular center. This is again impossible. Thus $W$ is precisely the number of regular centers in $J$. Since $\al_a\ne0$, we have $\al_a=m\in\N$ and $W=m+1$.

By Lemma~\ref{lem:integer-contraction} we may replace these centers by a single center at $a$ of weight $m+1$ and height given by \eqref{eq:effective-height}. The union $\mathcal C_n$ of the original disks is unchanged, so \eqref{eq:relative-source} still holds. Moreover, \eqref{eq:integer-contracted-anchor} gives the initial mean required in Lemma~\ref{lem:minimum-anchor}. Hence the preceding argument applies to the new family. Each replacement decreases the number of points of $V$, so the procedure terminates.
\end{proof}

\subsection{Energy of a separated region}

\begin{lemma}\label{lem:critical-positive-energy}
Assume that $p_n\to2$ and that after the preceding contractions there is just one center indexed by $j$ in $B_{2\kappa}$, with limit at the center of the disk. Let $H_n=\ga_{n,j}$ and $w=w_j$. Then
\be\label{eq:critical-positive-raw-moments}
\begin{aligned}
 \frac{p_n^2}{2}\int_{E_{n,j}}\PR_n &=(4\pi w+o(1))H_n^{-2(p_n-1)},\\
 \frac{p_n}{2}\int_{E_{n,j}}u_n\SR_n &=(4\pi w+o(1))H_n^{2-p_n}.
\end{aligned}
\ee
The same estimates hold on $B_\kappa$ in place of $E_{n,j}$. In particular,
\be\label{eq:critical-positive-quantization} \beta_n(B_\kappa)\to4\pi w. \ee
\end{lemma}

\begin{proof}
The first equality follows from \eqref{eq:mixed-core-masses}. For the second, consider first a regular bubble or a singular bubble of noninteger order. Let $i$ be its local index. Write $b_n(x)=|x|^{2\al}f_n(x)$, with $\al=0$ at a regular point. On the fixed level disk the comparisons on a slightly larger level, together with \cite[(7.5) and~(7.6)]{ChenLiPartI}, give, for some $c>0$,
\[
 |u_n^{p_n}-H_n^{p_n}|\le C(1+t),\qquad
 \left(\int_{\pa B_r(x_{n,i})}\la_n b_n e^{u_n^{p_n}}\,\rd\sigma\right)\rd r
 \le CH_n^{2-2p_n}e^{-ct}\,\rd t,
\]
where $t=t_{n,i}(r)$ is given by \eqref{eq:recalled-comparison-radii}. Integrating in $t$ yields
\be\label{eq:noninteger-critical-first-deficit} \int_{E_{n,j}}\la_n|x|^{2\al}f_ne^{u_n^{p_n}} |u_n^{p_n}-H_n^{p_n}|\,\rd x \le CH_n^{-2(p_n-1)}. \ee
Since $u_n\ge cH_n$ on the disk, the subtraction of $1$ in $\PR_n$ is negligible. Thus multiplying the first moment by $H_n^{p_n}$ gives the second up to $O(H_n^{2-2p_n})$. For the configuration in Lemma~\ref{lem:integer-early-configuration} the same conclusion follows from \eqref{eq:integer-first-deficit} and \eqref{eq:integer-annular-estimates}, since $(1+T)e^{-cT}$ is integrable. For a contracted group we sum over its regular constituents of heights $\ga_{n,\ell}$, $\ell\in P_j$. By the comparison of heights and the definition of $H_n$, we have
\[ \sum_{\ell\in P_j}\ga_{n,\ell}^{2-p_n} =(w+o(1))H_n^{2-p_n}. \]

For large $n$ the set $B_\kappa\setminus E_{n,j}$ is contained in $\Sigma\setminus\mathcal C_n$. By \eqref{eq:relative-source} and \cite[(6.9)]{ChenLiPartI},
\be\label{eq:critical-positive-tail-moments} \int_{B_\kappa\setminus E_{n,j}}\PR_n +\int_{B_\kappa\setminus E_{n,j}}u_n\SR_n \le C\epsilon_nM_n^2. \ee
Since $\epsilon_nM_n^2H_n^{2(p_n-1)}\le C\epsilon_n L_n^2=o(1)$ by \eqref{eq:mixed-rates} and \eqref{eq:all-height-control}, this gives both estimates on $B_\kappa$. The powers of $H_n$ cancel in \eqref{eq:recalled-energy}, proving \eqref{eq:critical-positive-quantization}.
\end{proof}

\subsection{Global quantization}

We now allow $p_n\to p_0\in[1,2]$. Following \cite[Section~5, proof of Theorem~1.1]{ChenLiPartII}, set
\[
\begin{aligned}
 A_n(E)&=\frac{p_n^2}{2}\int_E\PR_n,\qquad &a_n&=\frac{2-p_n}{p_n},\\
 B_n(E)&=\frac{p_n}{2}\int_E u_n\SR_n,\qquad &b_n&=\frac{2(p_n-1)}{p_n}.
\end{aligned}
\]
Thus $\beta_n(E)=A_n(E)^{a_n}B_n(E)^{b_n}$, $a_n+b_n=1$ and $2(p_n-1)a_n=(2-p_n)b_n$.

\begin{lemma}\label{lem:global-two-moment-quantization}
Under the assumptions of Theorem~\ref{thm:global-quantization}, passing to a subsequence, we have
\be\label{eq:global-quantization-conclusion} \la_n\to0,\qquad \beta_n\to4\pi W\in\mathcal Q, \ee
where $W$ is the sum of the weights of all selected bubbles. In particular $W=\sum_{q\in S}(1+\al_q)$ with $\al_q=0$ for $q\notin D$.
\end{lemma}

\begin{proof}
Lemma~\ref{lem:global-multiplier-decay} gives $\la_n\to0$. Choose disjoint coordinate disks about the points of $S$. In each of them take the regions $E_{n,j}$ of \eqref{eq:mixed-physical-domains} if $p_0=2$, and the fixed level regions of the subcritical analysis otherwise. Let $\mathcal C_n=\bigcup_jE_{n,j}$, $K_n=\min_j\ga_{n,j}$ and $W=\sum_jw_j$. For $p_0=2$ we use \eqref{eq:critical-positive-raw-moments}. For $p_0<2$ we use \eqref{eq:integer-subcritical-core-moments} and \eqref{eq:regular-subcritical-core-moments} at integer orders, and the radial integration in \eqref{eq:neck-two-core-moments} at noninteger orders, which is valid also for $p_0<2$ by Lemma~\ref{lem:core-integrals}. Thus in both cases
\be\label{eq:global-two-core-moments}
\begin{aligned}
 A_n(E_{n,j})&=(4\pi w_j+o(1))\ga_{n,j}^{-2(p_n-1)},\\
 B_n(E_{n,j})&=(4\pi w_j+o(1))\ga_{n,j}^{2-p_n}.
\end{aligned}
\ee
We normalize the first integral by $K_n^{2(p_n-1)}$ and the second by $K_n^{p_n-2}$. This leaves their powered product unchanged.

Suppose first that $p_0<2$. By Lemmas~\ref{lem:noninteger-subcritical-rates} and~\ref{lem:integer-subcritical-rates} and \eqref{eq:regular-subcritical-rates}, the common multiplier satisfies
\be\label{eq:global-subcritical-height-rate} \La_n=\left(1-\frac{p_n}{2}+o(1)\right)\ga_{n,j}^{p_n}, \qquad \ga_{n,j}/K_n\to1. \ee
By Lemma~\ref{lem:neck-subcritical}, the proof of Lemma~\ref{lem:integer-subcritical-balance} and Subsection~\ref{subsec:regular-proof}, the remainders in these coordinate disks are exponentially small. Outside them $u_n$ is bounded and both integrals are $O(\la_n)$. Summing \eqref{eq:global-two-core-moments} gives
\be\label{eq:global-subcritical-two-moments}
 K_n^{2(p_n-1)}A_n(\Sigma)=4\pi W+o(1),\qquad K_n^{p_n-2}B_n(\Sigma)=4\pi W+o(1).
\ee
Thus $\beta_n\to4\pi W$, also when $p_0=1$.

Suppose now that $p_0=2$. After the finite contractions the nodes have distinct limits, so $L_n=O(1)$. By \eqref{eq:all-height-control} and $M_n\ge cK_n^{1-p_n}$, we obtain
\be\label{eq:global-critical-height-comparability} M_n\ga_{n,j}^{p_n-1}\le C,\qquad 1\le\ga_{n,j}/K_n\le C. \ee
In particular $(\ga_{n,j}/K_n)^{2-p_n}\to1$. On $\Sigma\setminus\mathcal C_n$ the sum of the two integrals is $O(\epsilon_nM_n^2)$ by \eqref{eq:relative-source} and \cite[(6.9)]{ChenLiPartI}. Hence
\be\label{eq:global-critical-two-moments}
\begin{aligned}
 K_n^{2(p_n-1)}A_n(\Sigma)&=4\pi\sum_jw_j(\ga_{n,j}/K_n)^{-2(p_n-1)}+o(1),\\
 K_n^{p_n-2}B_n(\Sigma)&=4\pi W+o(1).
\end{aligned}
\ee
The first quantity is bounded above and away from zero by \eqref{eq:global-critical-height-comparability}. Its $a_n$-th power therefore tends to $1$, while $b_n\to1$. This proves $\beta_n\to4\pi W$ without requiring all the heights to be asymptotically equal.

By the local classifications each point $q\in S$ contributes weight $1+\al_q$. In particular a collection at an integer point contributes its cardinality only once. This gives $4\pi W\in\mathcal Q$ by \eqref{eq:global-resonance-set}.
\end{proof}

\subsection{Strict local energy bounds}

The last step of the proof of \cite[Theorem~1.1]{ChenLiPartII} reduces the strict inequality to disjoint local estimates. Here these estimates must hold uniformly for $p_n$ bounded away from $1$. We derive them from the scalar Pohozaev identity and strict concavity.

\begin{lemma}\label{lem:strict-sharp-disks}
In the setting of Lemma~\ref{lem:global-two-moment-quantization} there exist pairwise disjoint disks $F_{n,j}\subset\mathcal C_n$ with heights $H_{n,j}\to\iy$ and weights $w_j>0$ summing to $W$ such that the following holds. Write the equation in the coordinates of the $j$-th disk as
\[ -\Delta u_n+\widetilde a_nu_n =\la_np_n\widetilde b_nu_n^{p_n-1}e^{u_n^{p_n}}. \]
Set $H_n=H_{n,j}$, $w=w_j$ and
\be\label{eq:strict-local-moments} J_{n,t}=\la_n\int_{F_{n,j}}\widetilde b_nu_n^te^{u_n^{p_n}}\,\rd x, \qquad J_{n,\star}=\la_n\int_{F_{n,j}}\widetilde b_n\,\rd x. \ee
Then, uniformly for $1\le p_n\le2$, we have
\be\label{eq:strict-sharp-bounds} cH_n\le u_n\le CH_n\quad\hbox{on }F_{n,j},\qquad J_{n,0}\asymp H_n^{2-2p_n},\qquad J_{n,\star}/J_{n,0}=o(H_n^{-A}) \ee
for every fixed $A>0$. Moreover
\be\label{eq:strict-sharp-pohozaev} p_n^2J_{n,p_n-1}^{2}=8\pi wJ_{n,0}+o(H_n^{2-4p_n}). \ee
\end{lemma}

\begin{proof}
For a group of $s_0=m+1$ regular bubbles or a singular bubble as in Lemma~\ref{lem:integer-early-configuration}, we take the disk in \eqref{eq:integer-scalar-domain} and put $w=s_0$. In the singular case $H_n=\ga_{n,0}$. The assertions follow from \eqref{eq:integer-scalar-rough-mass}, \eqref{eq:integer-scalar-pohozaev} and the bounds for $u_n/H_n$ on that disk. A collection contracted after the regular comparison has been completed retains separate regular disks, each of weight $1$.

It remains to treat a regular bubble or a singular bubble of noninteger order. Denote its local index by $i$, so that $H_n=\ga_{n,i}$ and $w=s_i$. Fix $0<\eta_2<\eta_3<\eta_0$ and put $\ell_n=r_{n,i}^{(\eta_2)}$ and $\bar r_n=r_{n,i}^{(\eta_3)}$. Since the comparison extends up to level $\eta_0$, we have $\bar r_n=\bar r_{n,i}$ for $\eta=\eta_3$. For $K$ large and fixed, let
\be\label{eq:strict-small-disks} R_n=\mu_{n,i}H_n^K,\qquad F_{n,j}=B_{R_n}(x_{n,i}),\qquad R_n/\ell_n\le H_n^Ke^{-cH_n^{p_n}},\qquad \ell_n/\bar r_n\le Ce^{-cH_n^{p_n}}. \ee
In particular these disks lie in the chosen physical regions. Omitting $n$, we write $a,b$ for the local coefficients and use coordinates centered at $x_{n,i}$. The comparison of \cite[Lemma~8.2]{ChenLiPartI} on $B_{\bar r}$ gives $cH\le u\le CH$ on $B_\ell$, and the error in the rescaled comparison there is smaller than every inverse power of $H$. By \cite[(6.14)]{ChenLiPartI}, $\ell^2e^{cH}\le C$ for some $c>0$. The rescaled profile on a fixed disk gives the lower bound for $J_0$. As in the proof of \eqref{eq:integer-scalar-rough-mass}, the upper bound follows from $\beta_n(F_{n,j})\le C$, $J_p\ge cH^pJ_0$ and $J_\star\le e^{-cH^p}J_0$. This proves \eqref{eq:strict-sharp-bounds}.

We apply the calculation of Lemma~\ref{lem:integer-scalar-precision} and give the error estimates. By \cite[(7.6)]{ChenLiPartI}, for some fixed $\sigma_*>0$ we have
\be\label{eq:strict-annular-density} \la pbu^{p-1}e^{u^p} \le CH^{1-p}\varepsilon_HR^{\sigma_*}r^{-2-\sigma_*}, \qquad \varepsilon_H\le CH^{-\sigma_*K}\quad(R<r<\ell). \ee
We fix $K$ so that $\sigma_*K>4$. Put $S=\la pbu^{p-1}e^{u^p}-au$, $Q=\int_{B_R}S$, and let $\mathcal H_R$ denote the harmonic part after subtracting the logarithmic potential of $S$ on $B_R$. By \eqref{eq:strict-sharp-bounds}, $\int_{B_R}|S|\le CH^{1-p}$. Since the total variation on the chart is at most $2M_n$, the source outside $B_\ell$ and the fixed harmonic part contribute $O(1/\ell)$ to $\nabla\mathcal H_R$. By \eqref{eq:strict-annular-density} the nonlinear part on $B_\ell\setminus B_R$ contributes $O(H^{1-p}\varepsilon_H/R)$.

For a singular bubble write $a=|x|^{2w-2}A$, $b=|x|^{2w-2}B$ with positive $C^1$ factors. Splitting at $|y|=2R$, we get
\be\label{eq:strict-singular-linear-gradient}
 R\sup_{|x|\le R}\int_{R<|y|<\ell}\frac{H|y|^{2w-2}}{|x-y|}\,\rd y
 \le CH\left(R^{2w}+R\int_{2R}^{\ell}t^{2w-2}\,\rd t\right)\le CH\ell^{2w}.
\ee
For a regular bubble at distance $d=|x_{n,i}|$ from a conical point of order $\al_a$, $\ell=o(d)$ and the corresponding bound is $CH\ell^2d^{2\al_a}\le CH\ell^{2\min\{1,1+\al_a\}}$. In a regular chart it is $CH\ell^2$. Thus, for some $\delta>0$,
\[ R\|\nabla\mathcal H_R\|_{L^\iy(B_R)}\le C(R/\ell+H^{1-p}\varepsilon_H+H\ell^\delta). \]
The cancellation in \eqref{eq:integer-exact-cancellation} applies here as well. Indeed, at a singular center, $|S(x)|\le C_n|x|^{2w-2}$ for fixed $n$. The integral of $|S(x)S(y)x\cdot(x-y)|/|x-y|^2$ over $B_R\times B_R$ is bounded by
\[ C_n\int_0^R\bigl(r^{4w-1}+r^{2w}(1+|\log r|)\bigr)\,\rd r<\iy. \]
Multiplying the preceding gradient bound by $\int_{B_R}|S|$ gives
\be\label{eq:strict-harmonic-stress-error} \left|\frac R2\int_{\pa B_R} ((\pa_\nu u)^2-(\pa_\tau u)^2)-\frac{Q^2}{4\pi}\right| =o(H^{2-4p}). \ee
In \eqref{eq:rd-dilation} the primitive volume coefficient is $2w+O(R)$ at a singular center and $2+O(R+R/d)$ at a regular center, omitting $R/d$ in a regular chart. The linear volume and boundary terms are $O(H^2\ell^\delta)$, decreasing $\delta$ if necessary. Moreover \eqref{eq:strict-annular-density} gives
\[ R\int_{\pa B_R}\PR\le CH^{1-p}R\int_{\pa B_R}\SR\le CH^{2-2p}\varepsilon_H. \]
Since $Q=pJ_{p-1}+O(H\ell^\delta)$, the identity and \eqref{eq:strict-harmonic-stress-error} yield
\[ \frac{p^2J_{p-1}^2}{4\pi}=2wJ_0+O\bigl(J_\star+(R/\ell)J_0+H^2\ell^\delta+H^{2-2p}\varepsilon_H\bigr)+o(H^{2-4p}). \]
All these errors are $o(H^{2-4p})$ by \eqref{eq:strict-small-disks} and our choice of $K$. This proves \eqref{eq:strict-sharp-pohozaev}.
\end{proof}

\begin{lemma}\label{lem:strict-local-energy}
Let $\epsilon>0$ and $1+\epsilon\le p_n\le2$. For the disks in Lemma~\ref{lem:strict-sharp-disks} there exists $c>0$, independent of $n$, such that
\be\label{eq:strict-local-energy} \beta_n(F_{n,j})\ge4\pi w_j+cH_{n,j}^{-2p_n}>4\pi w_j \ee
for all $j$ and all sufficiently large $n$.
\end{lemma}

\begin{proof}
Fix $j$, write $b=\widetilde b_n$ and omit the indices $n,j$. On $F_{n,j}$ introduce the probability measure, variable and exponent
\be\label{eq:strict-probability-measure} \rd\nu=J_0^{-1}\la b e^{u^p}\,\rd x,\qquad X=u^p,\qquad \vartheta=\frac{p-1}{p}. \ee
We first show that the variance of $X$ is bounded away from zero. Choose two compact subsets $U_1,U_2$ of the rescaled profile with positive limiting primitive masses and $\inf_{U_1}2V-\sup_{U_2}2V>2d>0$. Such sets exist since $V$ is nonconstant, also for the profile $V(z)=-\log(1+|z^{s_0}-c|^2)$. Write $\ga=\ga_{n,k}$ for the height of the bubble used in the rescaling, where $k$ is its local index. For a group of regular bubbles take both sets in one constituent, for which $\ga/H\to1$ by \eqref{eq:integer-constituent-geometry}. In each case $X=\ga^p+2V+o(1)$ on the two sets in rescaled coordinates. Consequently their images $U_{n,i}$ in the disk satisfy
\[ \nu(U_{n,i})\ge c_i>0,\qquad \inf_{U_{n,1}}X-\sup_{U_{n,2}}X\ge d . \]
Here the first estimate follows by rescaling the primitive and using $J_0\asymp H^{2-2p}$. Thus
\be\label{eq:strict-variance} \operatorname{Var}_\nu(X) =\frac12\int\!\!\int (X(x)-X(y))^2\,\rd\nu(x)\rd\nu(y) \ge d^2 c_1c_2>0. \ee

On the interval $[cH^p,CH^p]$ containing the range of $X$, $-(t^\vartheta)''\ge c_\epsilon H^{p\vartheta-2p}$ since $\epsilon/(1+\epsilon)\le\vartheta\le1/2$. Taylor's formula at $\mathbb E_\nu X$ gives
\be\label{eq:strict-concavity-gap} (\mathbb E_\nu X)^\vartheta-\mathbb E_\nu X^\vartheta \ge c_\epsilon H^{p\vartheta-2p}\operatorname{Var}_\nu(X). \ee
Dividing by $\mathbb E_\nu X^\vartheta\asymp H^{p\vartheta}$, and using \eqref{eq:strict-variance}, we get
\be\label{eq:strict-moment-ratio} \frac{(\mathbb E_\nu X)^{2\vartheta}} {(\mathbb E_\nu X^\vartheta)^2} \ge1+c_\epsilon H^{-2p}. \ee
On the other hand, $J_{p-1}=J_0\mathbb E_\nu X^\vartheta$, so \eqref{eq:strict-sharp-pohozaev} gives
\be\label{eq:strict-pohozaev-probability} \frac{p^2}{2}J_0(\mathbb E_\nu X^\vartheta)^2 =4\pi w+o(H^{-2p}). \ee
Writing \eqref{eq:global-energy} in terms of $\nu$, we obtain
\be\label{eq:strict-energy-factorization} \beta_n(F_{n,j})= \frac{p^2}{2}J_0(\mathbb E_\nu X^\vartheta)^2 \frac{(\mathbb E_\nu X)^{2\vartheta}} {(\mathbb E_\nu X^\vartheta)^2} \left(1-\frac{J_\star}{J_0}\right)^{(2-p)/p}. \ee
The last factor is $1+o(H^{-2p})$ uniformly up to $p=2$ by \eqref{eq:strict-sharp-bounds}. Combining \eqref{eq:strict-moment-ratio} and \eqref{eq:strict-pohozaev-probability} proves \eqref{eq:strict-local-energy}. Since the family is finite we can take a common $c>0$.
\end{proof}

\begin{proof}[\bf Proof of Theorem~\ref{thm:global-quantization}]
By Lemma~\ref{lem:global-two-moment-quantization}, $\la_n\to0$ and $\beta=4\pi W\in\mathcal Q$. Suppose $\liminf_n p_n>1$ and take $\epsilon>0$ so that $p_n\ge1+\epsilon$ for all large $n$. Arguing as at the end of the proof of \cite[Theorem~1.1]{ChenLiPartII}, we use the disjoint disks of Lemma~\ref{lem:strict-sharp-disks}. For $p_n<2$, H\"older's inequality with conjugate exponents $1/a_n,1/b_n$ and Lemma~\ref{lem:strict-local-energy} give
\be\label{eq:energy-superadditivity}
\begin{aligned}
 \beta_n&\ge\left(\sum_jA_n(F_{n,j})\right)^{a_n}\left(\sum_jB_n(F_{n,j})\right)^{b_n}\\
 &\ge\sum_j\beta_n(F_{n,j})>4\pi W=\beta.
\end{aligned}
\ee
For $p_n=2$ the middle inequality follows directly from additivity of $B_n$. If \eqref{eq:intro-strict-energy} failed along a subsequence, the same proof on a further subsequence would give a contradiction. This finishes the proof.
\end{proof}

\subsection{Compactness}

\begin{lemma}\label{lem:bounded-solution-compactness}
Let $(u_n)_n$ be a sequence of solutions of \eqref{eq:global-pde} with $p_n\to p_0\in[1,2]$. Assume that
\[ 0<b_0\le\beta_n\le b_1<\iy,\qquad \sup_n\|u_n\|_{L^\iy(\Sigma)}<\iy. \]
Then, passing to a subsequence, $\la_n\to\la>0$ and $u_n\to u>0$ in the topologies of Theorem~\ref{thm:compactness}. Moreover, $u$ satisfies \eqref{eq:global-pde} with parameters $(p_0,\la)$ and its energy equals $\lim_n\beta_n$ along this subsequence.
\end{lemma}

\begin{proof}
As in the proof of \cite[Theorem~1.2]{ChenLiPartII}, we first use \cite[(6.7)]{ChenLiPartI} and elliptic estimates. Writing $B=\sup_n\|u_n\|_\iy$, we have
\[ 0<b_0\le\beta_n\le C_B\la_n,\qquad c\le\la_n\le C. \]
Since $h\in L^r$ for every admissible $r$, the equation gives a uniform $W^{2,r}$ bound. We may assume $\la_n\to\la>0$ and $u_n\to u\ge0$ uniformly. If $u\equiv0$, then both integrals in \eqref{eq:global-energy} are $O(\|u_n\|_\iy^{p_n})$, contradicting $\beta_n\ge b_0$. By the positive lower bound for the Green function,
\[ u_n\ge cM_n,\qquad M_n\longrightarrow\int_\Sigma hu\,\rd v_0>0. \]
Thus $g_n=\la_np_n f u_n^{p_n-1}e^{u_n^{p_n}}$ converges uniformly to $g=\la p_0 f u^{p_0-1}e^{u^{p_0}}$, including when $p_0=1$. Passing to the limit gives the equation for $u$ and the energy identity. Since
\[ \|\Delta_{g_0}(u_n-u)\|_{L^r}\le \|h\|_{L^r}\bigl(\|u_n-u\|_\iy+\|g_n-g\|_\iy\bigr)\to0, \]
the convergence is strong in $W^{2,r}$ and hence in $H^1$. The $C^2_{\loc}$ convergence off $D$ follows by interior elliptic estimates.
\end{proof}

\begin{proof}[\bf Proof of Theorem~\ref{thm:compactness}]
If the maxima were unbounded, we could choose a subsequence along which they tend to infinity. Theorem~\ref{thm:global-quantization} would give $\beta\in\mathcal Q$ and, for $p_0>1$, $\beta_n>\beta$ for large $n$. In case \emph{(i)} this contradicts $\beta\notin\mathcal Q$, and in case \emph{(ii)} it contradicts $\beta_n\le\beta$. The conclusion now follows from Lemma~\ref{lem:bounded-solution-compactness}.
\end{proof}

\begin{proof}[\bf Proof of Corollary~\ref{cor:uniform-compactness}]
Passing to a subsequence, we may assume that the parameters converge in the indicated compact sets. In \emph{(i)} the energy is fixed and $p_0>1$. In \emph{(ii)} the limiting energy lies outside $\mathcal Q$. In \emph{(iii)} the only possible limit in $\mathcal Q$ is $\rho_{j+1}$, in which case $\beta_n\le\rho_{j+1}$ and $p_0\ge1+\epsilon$. Theorem~\ref{thm:compactness} thus gives convergence to an element of the asserted union in each case.
\end{proof}

\section{The Leray--Schauder degree}\label{sec:degree}
Write $L=-\Delta_{g_0}+h$ and $X=C^0(\Sigma)$. On the open set $\{u\in X:\min_\Sigma u>0\}$, let $\la(p,\beta,u)$ be the multiplier obtained by solving \eqref{eq:global-energy} for $\la_n$ with parameters $(p,\beta,u)$. The compact fixed-point equation is
\be\label{eq:degree-fixed-point} 
    u=T_{p,\beta}(u),\qquad T_{p,\beta}(u) =L^{-1}\!\left(\la(p,\beta,u)p hf\,u^{p-1}e^{u^p}\right). \ee
For every $r>1$ such that $h\in L^r$, the operator $L^{-1}$ is bounded from $L^r$ to $W^{2,r}$. It follows that $T_{p,\beta}$ is continuous and compact, jointly in the parameters on bounded subsets with uniform positive lower bounds for $u$ and $\beta$. Its fixed points are exactly $\mathcal C_{p,\beta}$. For the parameter ranges in Theorem~\ref{thm:degree}, Theorem~\ref{thm:compactness} places all fixed points in $\{u\in X:\min_\Sigma u>\delta,\ \nm{u}_\iy<R\}$ for some $\delta>0$ and $R<\iy$. Define $d_{p,\beta}$ as the Leray--Schauder degree of $I-T_{p,\beta}$ on such a set, at zero. Excision makes the choice of $\delta,R$ immaterial. Corollary~\ref{cor:uniform-compactness} supplies a common set for the homotopies in $p$ and $\beta$ used below.

\subsection{\texorpdfstring{The deformation at \(p=1\)}{The deformation at p=1}}
Fix $\beta\notin\mathcal Q$ and set
\[ \rho=2\beta,\qquad A=\int_\Sigma\rd v_0,\qquad H=\int_\Sigma h\,\rd v_0,\qquad B=\int_\Sigma hf\,\rd v_0. \]
Write $u=c+v$, with $c=H^{-1}\int_\Sigma hu\,\rd v_0$ and $v\in X_h=\{v\in X:\int_\Sigma hv\,\rd v_0=0\}$. For $M(v)=\int_\Sigma hf e^v\,\rd v_0$ and $t\in[0,1]$, let $c_t(v)$ be the unique $c>0$ with $tBe^{-c}<M(v)$ such that
\be\label{eq:degree-scalar} Hc\left(1-\frac{tBe^{-c}}{M(v)}\right)=\rho . \ee
On the admissible interval,
\[ \partial_c\!\left[Hc\left(1-\frac{tBe^{-c}}{M(v)}\right)\right] =H\left(1-\frac{tBe^{-c}}{M(v)} +\frac{ctBe^{-c}}{M(v)}\right)>0 . \]
The endpoint values of the left side of \eqref{eq:degree-scalar} are $0$ and $+\iy$. Jensen's inequality gives
\[ M(v)\ge(\min f)\int_\Sigma h e^v\,\rd v_0 \ge H(\min f)\exp\!\left(H^{-1} \int_\Sigma hv\,\rd v_0\right)=H\min f. \]
Thus $c_t(v)\ge\rho/H$. For $c\ge\log(2B/(H\min f))$ the left side of \eqref{eq:degree-scalar} is at least $Hc/2$, which gives a uniform upper bound. The positive derivative gives continuity of the root in $(t,v)$. Consider the family on $X_h$
\be\label{eq:degree-mean-field-homotopy} (-\Delta_{g_0}+th)v =Hc_t(v)\left(\frac{hf e^v}{M(v)}-t\frac hH-\frac{1-t}{A}\right). \ee
The right side has integral zero. For any fixed $r>1$ with $h\in L^r$, the inverse on integral-zero $L^r$ data takes values in $W^{2,r}\cap X_h$. Indeed, the Dirichlet form is uniformly coercive on the weighted-mean-zero subspace of $H^1$ by Poincar\'e's inequality. In the weak formulation the possible multiple of $h$ vanishes by integration. Elliptic regularity and continuity of the inverses give a compact fixed-point homotopy on $X_h$. Denote its fixed-point map by $S_t$.

To apply the invariance of the degree, we need the following a priori estimate.

\begin{lemma}\label{lem:degree-deformation-compactness}
Let $\rho>0$ and $\rho\notin 2\mathcal Q$. There exists a constant $C=C(\rho,\Sigma,g_0,h,f)>0$ such that, for any $t\in[0,1]$ and any solution $v\in X_h$ of \eqref{eq:degree-mean-field-homotopy},
\[ \nm{v}_{C^0(\Sigma)}\le C. \]
\end{lemma}

\begin{proof}
Suppose by contradiction that there exist $t_n\to t\in[0,1]$ and solutions $v_n\in X_h$ of \eqref{eq:degree-mean-field-homotopy} with $\nm{v_n}_\iy\to+\iy$. Set $c_n=c_{t_n}(v_n)$ and
\[ \rd\mu_n=\frac{Hc_n}{M(v_n)}hf e^{v_n}\,\rd v_0,\qquad d_n=Hc_n\left(t_n\frac hH+\frac{1-t_n}{A}\right). \]
By the estimates following \eqref{eq:degree-scalar}, up to a subsequence we have
\[ c_n\to c>0,\qquad M(v_n)\to M_\iy\in[H\min_\Sigma f,+\iy],\qquad \mu_n\rightharpoonup\mu,\quad \mu(\Sigma)=Hc. \]
We shall prove that $\mu$ is a sum of Dirac masses and compute their coefficients.

\smallskip
\noindent\emph{Step 1.} We first claim that
\[ \nm{v_n}_{W^{1,q}(\Sigma)}\le C_q\qquad\text{for all }1<q<2. \]
Indeed, fix $r>1$ such that $h\in L^r(\Sigma)$ and take $q$ sufficiently close to $2$ that $r/(r-1)<s<2q/(2-q)$ for some $s$. If $a_n=\nm{v_n}_{W^{1,q}}\to+\iy$, then, up to a subsequence, $w_n=v_n/a_n\to w$ in $L^s(\Sigma)$. Since
\[ -\Delta_{g_0}w_n+t_nhw_n=\frac{1}{a_n}\left(\frac{\rd\mu_n}{\rd v_0}-d_n\right),\qquad \int_\Sigma hw_n\,\rd v_0=0, \]
and $hw_n\to hw$ in some $L^{r_1}(\Sigma)$, $r_1>1$, we get $-\Delta_{g_0}w+thw=0$ and $\int_\Sigma hw\,\rd v_0=0$. By elliptic regularity $w\in H^1(\Sigma)$. Testing the equation against $w$ gives $w=0$, also when $t=0$. On the other hand, the gradient of the Green function of $-\Delta_{g_0}$ is bounded in $L^q$ uniformly with respect to the pole. Hence, by the weighted mean condition and Poincar\'e's inequality,
\[ 1=\nm{w_n}_{W^{1,q}}\le C_q\left(\frac{\mu_n(\Sigma)+\nm{d_n}_1}{a_n}+\nm{hw_n}_1\right)=o(1), \]
a contradiction. This proves the claim.

In particular, we may assume that $v_n\to v$ a.e. and in every finite $L^s(\Sigma)$, and $t_nhv_n+d_n$ is bounded in some $L^{r_1}(\Sigma)$ with $r_1>1$. Let $G$ be the Green function of $-\Delta_{g_0}$ with zero average. The above estimates give, uniformly in $x\in\Sigma$,
\[ v_n(x)=\int_\Sigma G(x,y)\,\rd\mu_n(y)+O(1),\qquad G(x,y)=\frac{1}{2\pi}\log\frac{1}{d_{g_0}(x,y)}+O(1). \]
In particular $v_n\ge-C$. Fix $k>r/(r-1)$ and let $S=\{a\in\Sigma:\mu(\{a\})\ge4\pi/k\}$. If $a\notin S$, take a coordinate disk $B_{2R}$ centered at $a$ such that $m_n=\mu_n(B_{2R})\le m_*<4\pi/k$ for all large $n$. As in \cite[Theorem~1]{BrezisMerle91}, Jensen's inequality applied to the restriction of $\mu_n/m_n$ to $B_{2R}$ gives
\[ \int_{B_R}e^{kv_n}\,\rd x\le \frac{C_R}{m_n}\int_{B_{2R}}\int_{B_R}|x-y|^{-km_n/(2\pi)}\,\rd x\,\rd\mu_n(y)\le C_R. \]
By H\"older's inequality, $hf e^{v_n}$ is bounded in some $L^{r_2}(B_R)$, $r_2>1$. The interior elliptic estimates imply that $v_n$ is uniformly bounded on $B_{R/2}$. Thus $S$ is finite and nonempty. Passing to a further subsequence, $v_n\to v$ locally uniformly on $\Sigma\setminus S$ and in $C^1_{\loc}(\Sigma\setminus(S\cup D))$. Consequently
\[ \mu=\sum_{a\in S}m_a\delta_a+\frac{Hc}{M_\iy}hf e^v\,\rd v_0,\qquad m_a=\mu(\{a\}), \]
where the last term vanishes if $M_\iy=+\iy$.

\smallskip
\noindent\emph{Step 2.} Fix $a\in S$. We claim that $m_a=8\pi(1+\al_a)$, with the convention $\al_a=0$ for $a\notin D$. Write $m=m_a$, $\al=\al_a$ and take isothermal coordinates about $a$ in a disk containing no other point of $S\cup D$. The Green representation for $v$ gives $v(x)\ge\frac{m}{2\pi}\log\frac1{|x|}-C$. If $M_\iy<+\iy$, it follows from Fatou's lemma that
\[ M_\iy\ge\int_\Sigma hf e^v\,\rd v_0\ge C^{-1}\int_0^R s^{1+2\al-m/(2\pi)}\,\rd s,\qquad m<4\pi(1+\al). \]
In this case the density of $\mu-m\delta_a$ belongs locally to some $L^b$, $b>1$. Indeed, $|x|^{2\al-m/(2\pi)}$ belongs to some $L^{b_0}$ with $b_0>1$, and the mass of $\mu-m\delta_a$ on $B_R$ tends to zero as $R\to0$. Applying the preceding Jensen estimate to its potential with any fixed $k>b_0/(b_0-1)$ and then taking $R$ small gives the assertion. When $M_\iy=+\iy$ this assertion is immediate. Hence in either case
\be\label{eq:degree-atom-expansion} v(x)=\frac{m}{2\pi}\log\frac1{|x|}+w(x),\qquad w\in W^{2,b}_{\loc}(B_R)\quad\text{for some }b>1. \ee

In the above coordinates write $-\Delta v_n=F_n-b_nv_n-\widetilde d_n$, where $F_n=\frac{Hc_n}{M(v_n)}|x|^{2\al}a_0(x)e^{v_n}$, $a_0$ is positive and of class $C^1$, and $b_n,\widetilde d_n$ are the densities of $t_nh\,\rd v_0,d_n\,\rd v_0$, respectively. Put $P_n(x,z)=b_n(x)z^2/2+\widetilde d_n(x)z$. The local Pohozaev identity gives
\be\label{eq:degree-local-pohozaev}
\begin{aligned}
 r\int_{\pa B_r}\left((\pa_\nu v_n)^2-\tfrac12|\nabla v_n|^2\right)\rd\sigma
 &=\int_{B_r}(2+2\al+x\cdot\nabla\log a_0)F_n\,\rd x-r\int_{\pa B_r}F_n\,\rd\sigma+E_n(r),\\
 E_n(r)&=r\int_{\pa B_r}P_n(x,v_n)\,\rd\sigma-\int_{B_r}(2P_n+x\cdot\nabla_xP_n)(x,v_n)\,\rd x .
\end{aligned}
\ee
Here the identity follows by integrating on $B_r\setminus B_\delta$ and then letting $\delta\to0$ along a sequence with $\delta\int_{\pa B_\delta}|\nabla v_n|^2\,\rd\sigma\to0$ for fixed $n$. The other inner boundary terms are $O_n(\delta^2+\delta^{2+2\al})$.

Since $|P_n(x,z)|+|x\cdot\nabla_xP_n(x,z)|\le C(1+|x|^{2\al})(1+z^2)$, the volume term in $E_n(r)$ is $o(1)$ as $r\to0$, uniformly in $n$, by Step~1. By \eqref{eq:degree-atom-expansion} and the convergence on $\pa B_r$,
\[ \limsup_{n\to\iy}r\int_{\pa B_r}|P_n(x,v_n)|\,\rd\sigma\le C(r^2+r^{2+2\al})(1+|\log r|^2). \]
Likewise the limit of $r\int_{\pa B_r}F_n\,\rd\sigma$ is zero if $M_\iy=+\iy$ and is $O(r^{2+2\al-m/(2\pi)})=o(1)$ otherwise. As $\nabla w\in L^2_{\loc}(B_R)$, we can take $r_j\downarrow0$ such that $r_j\int_{\pa B_{r_j}}|\nabla w|^2\,\rd\sigma\to0$. Letting first $n\to\iy$ and then $j\to\iy$ in \eqref{eq:degree-local-pohozaev} with $r=r_j$, we obtain from \eqref{eq:degree-atom-expansion}
\[ \frac{m^2}{4\pi}=2(1+\al)m. \]
This proves the claim. It also rules out $M_\iy<+\iy$ by the strict inequality obtained above.

Finally, \eqref{eq:degree-scalar} yields $Hc_n\to\rho$ since $M(v_n)\to+\iy$. Therefore
\[ \rho=\mu(\Sigma)=8\pi\left(\#(S\setminus D)+\sum_{a\in S\cap D}(1+\al_a)\right)\in2\mathcal Q, \]
contrary to our assumption.
\end{proof}

\subsection{The degree of the deformation}

At $t=1$ a solution $v$ of \eqref{eq:degree-mean-field-homotopy} gives $u=c_1(v)+v$ and
\[ Lu=\frac{Hc_1(v)}{M(v)}hf e^v =\frac{\rho\,hf e^u}{\int_\Sigma hf(e^u-1)\,\rd v_0}. \]
The first right-hand side and the positive inverse of $L$ give $u>0$. Conversely, integrating this equation for any positive fixed point of $T_{1,\beta}$ gives \eqref{eq:degree-scalar} with $t=1$, and subtracting $c_1(v)$ gives \eqref{eq:degree-mean-field-homotopy}.

We verify the sign of the scalar direction. In coordinates $(c,v)$, $I-T_{1,\beta}$ on the positive domain has the form
\[ \left(c-\frac{\rho}{H(1-Be^{-c}/M(v))},\ v-\frac{\rho}{H(1-Be^{-c}/M(v))} L^{-1}\!\left(\frac{Hhf e^v}{M(v)}-h\right)\right). \]
This uses $L1=h$ and $\int_\Sigma hL^{-1}g\,\rd v_0 =\int_\Sigma g\,\rd v_0$. On the positive domain,
\[
\begin{aligned}
 \operatorname{sgn}\left(c-\frac{\rho}{H(1-Be^{-c}/M(v))}\right) &=\operatorname{sgn}\bigl(Hc(1-Be^{-c}/M(v))-\rho\bigr)\\
   &=\operatorname{sgn}(c-c_1(v)),
\end{aligned}
\]
by the positive denominator and \eqref{eq:degree-scalar}. By excision take a neighborhood of the compact zero set with closure in that domain. In the second component replace the scalar factor by $c_1(v)$ through a linear homotopy. Next deform the first component to $c-c_1(v)$. Both homotopies preserve the zero set. The resulting map $(c-c_1(v),v-S_1(v))$ is defined on $\R\times X_h$. All its zeros belong to the original positive domain by the preceding recovery of $u$. By excision we may compute its degree on a product of a large interval and a large ball in $X_h$. The interval contains all values of $c_1(v)$ and a fixed constant in its interior. Deforming $c_1(v)$ to that constant and using the product property gives
\be\label{eq:degree-reduction} d_{1,\beta}=\deg_{\mathrm{LS}}(I-S_1) =\deg_{\mathrm{LS}}(I-S_0), \ee
where the last equality follows from Lemma~\ref{lem:degree-deformation-compactness} on a common large ball.

At $t=0$, \eqref{eq:degree-scalar} gives $Hc_0=\rho$, and \eqref{eq:degree-mean-field-homotopy} becomes
\be\label{eq:degree-mean-field} -\Delta_{g_0}v=\rho\left(\frac{hf e^v}{\int_\Sigma hf e^v\,\rd v_0} -\frac1A\right). \ee
On $X_h$ set
\[ Jv=v-A^{-1}\int_\Sigma v\,\rd v_0,\qquad J^{-1}w=w-H^{-1}\int_\Sigma hw\,\rd v_0 \quad\left(\int_\Sigma w\,\rd v_0=0\right). \]
The right side of \eqref{eq:degree-mean-field} is invariant under $v\mapsto v+c$. Thus $JS_0J^{-1}$ is the mean-zero fixed-point map. Under $g_0\mapsto A^{-1}g_0$, the area form is $A^{-1}\rd v_0$ and the Laplacian is $A\Delta_{g_0}$. Equation \eqref{eq:degree-mean-field} therefore becomes \cite[(1.4)]{ChenLin15} with parameter $\rho$. The weight has the prescribed local orders and positive $C^1$ regular factors. The degree in $C^0$ agrees with the degree in the mean-zero $H^1$ space used in \cite{ChenLin15}. In fact the fixed-point map on each space factors compactly through their intersection with the sum norm. For the $H^1$ domain this follows from the exponential inequality applied to bounded $H^1$ sets, which bounds $e^v$ in each finite $L^s$, and elliptic estimates. The Leray--Schauder commutativity property with the inclusions gives the same total degree in both spaces.

\begin{proof}[\bf Proof of Theorem~\ref{thm:degree}]
Assume first that $\beta\notin\mathcal Q$. By Corollary~\ref{cor:uniform-compactness}\emph{(ii)}, we may choose a common bounded open set in the positive cone of $X$ for the homotopy \eqref{eq:degree-fixed-point} as $p$ varies in $[1,2]$. Since $\rho=2\beta$, it follows from \eqref{eq:degree-reduction} and the degree formula of Chen and Lin \cite[(1.8) and Theorem~1.1]{ChenLin15} that
\[ d_{p,\beta}=d_{1,\beta}=\deg_{\mathrm{LS}}(I-S_0)=\sum_{\nu<\rho/(8\pi)}b_\nu=\sum_{\nu<\beta/(4\pi)}b_\nu. \]

Suppose next that $\beta=\rho_{j+1}\in\mathcal Q$ and $p\in(1,2]$. Fix $\beta'\in(\rho_j,\rho_{j+1})$. By Corollary~\ref{cor:uniform-compactness}\emph{(iii)}, the homotopy in the energy is admissible on the whole interval $[\beta',\beta]$. Since $4\pi\nu\in\mathcal Q$ whenever $\nu>0$ and $b_\nu\ne0$ in \eqref{eq:degree-series}, we get
\[ d_{p,\beta}=d_{p,\beta'}=\sum_{\nu<\beta'/(4\pi)}b_\nu=\sum_{\nu<\beta/(4\pi)}b_\nu. \]
This proves \eqref{eq:degree-formula}. The existence assertion follows from the existence property of the Leray--Schauder degree.
\end{proof}

\begin{proof}[\bf Proof of Corollary~\ref{cor:degree-examples}]
Let $D=\varnothing$ and $k=\lceil\beta/(4\pi)\rceil-1$. By \eqref{eq:degree-series} and \eqref{eq:degree-formula}, $d_{p,\beta}$ is the coefficient of $x^k$ in $(1-x)^{\chi(\Sigma)-1}$. Hence
\[ d_{p,\beta}=(-1)^k\binom{\chi(\Sigma)-1}{k}=\binom{k-\chi(\Sigma)}{k}, \]
in agreement with \cite[Theorem~1.2]{ChenLin03}. If all the orders are nonnegative integers, the left hand side of \eqref{eq:degree-series} becomes
\[ (1-x)^{\chi(\Sigma)}\prod_{a\in D}(1+x+\cdots+x^{\al_a}). \]
For $\chi(\Sigma)\le0$, all its coefficients are nonnegative and $b_0=1$. Therefore $d_{p,\beta}\ge1$ and the result follows from Theorem~\ref{thm:degree} with $p=2$.
\end{proof}

\vs
\noindent {\bf Acknowledgements} 
The research of Z. Chen is supported by the National Key \text{R\&D} Program of China (Grant 2023YFA1010002) and NSFC (No.1222109).
The research of H. Li is supported by the Beijing Institute of Technology Research Fund Program for Young Scholars and NSFC (No.12601182).

\end{document}